\documentclass[11pt,a4paper]{article}
\usepackage[margin=26mm,headheight=15pt]{geometry}
\usepackage[T1]{fontenc}
\usepackage{lmodern,microtype,amsmath,amssymb,amsthm,mathtools}
\usepackage{xcolor,enumitem,aliascnt,fancyhdr,etoolbox,needspace}
\usepackage{graphicx}

\usepackage{cite}
\usepackage[hidelinks,pdftitle={Covariance systems on Hilbert spaces: Semigroup and Lyapunov conditions for the mean-square stability of stochastic evolution equations},pdfauthor={Corentin Briat}]{hyperref}
\usepackage[capitalise,nameinlink,noabbrev]{cleveref}
\hypersetup{bookmarksdepth=3}

\newtheorem{theorem}{Theorem}[section]
\newcommand{\sharedthm}[2]{%
 \newaliascnt{#1}{theorem}\newtheorem{#1}[#1]{#2}\aliascntresetthe{#1}%
 \crefname{#1}{#2}{#2s}\Crefname{#1}{#2}{#2s}}
\sharedthm{proposition}{Proposition}
\sharedthm{lemma}{Lemma}
\sharedthm{corollary}{Corollary}
\theoremstyle{definition}
\sharedthm{definition}{Definition}
\sharedthm{example}{Example}
\sharedthm{remark}{Remark}
\setlist[enumerate]{label=\textup{(\roman*)},leftmargin=*,itemsep=2pt}
\newcommand{\R}{\mathbb R}
\newcommand{\E}{\mathbb E}
\newcommand{\Sym}{\mathbb S}
\newcommand{\X}{\mathcal X}
\newcommand{\G}{\mathcal G}
\newcommand{\T}{\mathcal T}
\newcommand{\U}{\mathcal U}
\newcommand{\Sc}{\mathcal S}
\newcommand{\J}{\mathcal J}
\newcommand{\B}{\mathcal B}
\newcommand{\K}{\mathcal K}
\newcommand{\Ic}{\mathbf I}
\newcommand{\ind}{\mathbf 1}
\newcommand{\tr}{\operatorname{tr}}
\newcommand{\ip}[2]{\langle #1,#2\rangle}
\newcommand{\norm}[1]{\lVert #1\rVert}
\newcommand{\dd}{\mathop{}\mathrm{d}}
\newcommand{\sone}{\mathfrak S_1^{\mathrm{sa}}(H)}
\newcommand{\ms}{M_2}
\newcommand{\diag}{\operatorname{diag}}

\title{\textbf{Covariance systems on Hilbert spaces}\\[6pt]
\large Semigroup and Lyapunov conditions for the mean-square stability\\
of stochastic evolution equations}
\author{Corentin Briat\thanks{\href{https://www.briat.info}{\texttt{www.briat.info}} and \href{mailto:corentin@briat.info}{\texttt{corentin@briat.info}}}}
\date{}
\begin{document}
\maketitle
\begin{abstract}
The mean-square stability of linear stochastic systems on a Hilbert space is studied using the associated covariance system. This positive linear system describes the evolution of the second-order moments on a space of self-adjoint trace-class operators. In the time-varying case, uniform exponential stability is characterized in terms of the transition operators. For impulsive systems, the decay estimate involves both the elapsed time and the number of impulses. Differential Lyapunov conditions are obtained when the flow generators have a common domain and satisfy a bounded perturbation assumption. In the time-invariant case, the growth bound of the covariance semigroup coincides with the spectral bound of its generator. A class of diffusions consisting of admissible observations followed by a bounded input operator from a finite-dimensional space is then considered. When the deterministic system is exponentially stable, the effect of the diffusion on stability is characterized by the spectral radius of a positive linear map on symmetric matrices. Applications include stochastic partial differential equations, retarded and neutral stochastic differential equations, and systems with Markovian switching delays. For the delay systems, converse results are obtained in terms of coercive Lyapunov--Krasovskii functionals with prescribed decrease in expectation. The contribution of the delayed diffusion to coercivity is characterized for retarded systems with one fixed delay per mode. Finally, the sampled-data regulation of a first-in first-out buffer is considered. For sampling periods greater than or equal to the residence time, exponential mean-square stability is characterized in terms of three scalar second-order moments.
\end{abstract}
\tableofcontents
\clearpage

\section{Introduction}

Linear symmetric matrix-valued dynamical systems leaving the cone of positive semidefinite matrices invariant can be used for the stability analysis of linear systems with multiplicative noise, Markov jump linear systems and various classes of impulsive systems, see e.g.~\cite{Damm,Dragan,DMS,Briat2021NAHS,BD}. A unified treatment of these problems in the framework of linear Hermitian matrix-valued dynamical systems is given in the forthcoming monograph~\cite{BriatBook}. For instance, let us consider the linear stochastic differential equation
\[
 \dd x(t)=Ax(t)\dd t+\sum_{\ell=1}^m B_\ell x(t)\dd W_\ell(t)
\]
where $A,B_\ell$ are constant real matrices, $W_1,\ldots,W_m$ are independent standard Wiener processes and the initial state is square integrable and independent of their future increments. A direct application of the It\^o formula yields
\[
\begin{aligned}
 &\dot X(t)=AX(t)+X(t)A^*+\sum_{\ell=1}^m B_\ell X(t)B_\ell^*,
 && X(t)=\E[x(t)x(t)^*].
 \end{aligned}
\]
Since $\tr X(t)=\E|x(t)|^2$, the mean-square stability problem can be equivalently reformulated as a stability problem for a deterministic matrix-valued system. Moreover, the linear functional $X\mapsto\tr(PX)$ evaluated along the trajectories of the latter system coincides with the expected value of the quadratic function $x\mapsto x^*Px$. This observation also applies to systems with Markovian switching provided that one considers the second-order moments associated with each mode, weighted by the probability of being in that mode~\cite{Fragoso,DMS,BD}. Following the terminology of the monograph, we refer to the system describing the evolution of the noncentered second-order moments as the covariance system.

Two difficulties arise when extending the above argument to systems evolving on a Hilbert space. First, the drift may be an unbounded operator. Even in the absence of noise, the evolution $X(t)=S(t)X(0)S(t)^*$ is well defined for every trace-class initial condition whereas the individual terms $AX(0)$ and $X(0)A^*$ need not be. Second, the diffusion may involve an observation which is unbounded on the state space. A point measurement of the temperature of a rod and a delayed value of the state are two examples of such observations. In both cases the observation along a trajectory may be square integrable in time. It is then natural to ask which stability properties can be obtained directly from the evolution of the second-order moments and when one can express these properties in terms of the operators of the stochastic system.

A further difficulty is specific to the state chosen for a delay equation. For instance, consider
\[
\begin{aligned}
 &\dd x(t)=-ax(t)\dd t+(cx(t)+bx(t-h))\dd W(t),&& bc\ne0 .
 \end{aligned}
\]
Let $x(0)=1$ and consider the two initial histories equal to $1$ and $-1$, respectively, on $[-h,0)$. Their squares coincide, whereas the right derivatives of $m(t)=\E[x(t)^2]$ at zero differ by $(c+b)^2-(c-b)^2=4bc$. Hence, even if the second-order moment of the state is known at every point of the initial history, the right derivative of $m$ at zero need not be uniquely determined. For $t\ge h$, the particular form of the drift gives $\E[x(t)\mid\mathcal F_{t-h}]=e^{-ah}x(t-h)$ by variation of constants, where $\mathcal F_{t-h}$ denotes the information available at $t-h$. Hence, $\E[x(t)x(t-h)]=e^{-ah}m(t-h)$ after the first delay interval. The difficulty here is that the second-order moments of the individual values of the state do not determine their cross moments. By including the history in the state, we retain, in particular, the cross moments between the current value and its history. This allows us to consider systems for which no such identity is available. It is then natural to ask how the presence of a delayed term in the diffusion affects the form of a quadratic Lyapunov--Krasovskii functional.

The stability of stochastic evolution equations and the associated Lyapunov equations have been extensively studied, see e.g.~\cite{Hau,Ichikawa1982,Ung,DPZ}. In particular, the formulation of stochastic delay equations with delays in the diffusion as evolution equations with unbounded coefficients and the associated quadratic control problem have been considered in~\cite{Fla}. Related semigroup and admissibility results can be found in~\cite{Wei,Fla92,LH,FH}. For parabolic stochastic partial differential equations, deterministic equations for second-order moments and covariances have also been obtained using tensor products~\cite{LLS,KLL}. An important point for stability analysis is the choice of the norm in which the second-order moment is required to converge to zero. The trace norm is particularly well suited to this problem as it coincides, on positive operators, with the expected squared norm of the state whenever the operator is its second-order moment.

The stability of positive operator semigroups and the effect of positive perturbations on their growth bound have been studied in e.g.~\cite{Th98,BA,Mok,Th09,GM}. Integral characterizations of exponential stability go back to~\cite{Datko1970,Datko1972}. See also~\cite{Haidar} for converse Lyapunov results for infinite-dimensional systems and~\cite{BFP,TV} for impulsive systems. One of the difficulties is that the integration of a positive definite quadratic form along the trajectories of an exponentially stable system may yield a noncoercive functional. In particular, the necessity of a Lyapunov condition may be lost by imposing a uniform lower bound on the solution of a prescribed Lyapunov equation. Another difficulty is that the adjoint semigroup need not be strongly continuous on the space of bounded self-adjoint operators.

A different approach consists of interpreting the multiplicative noise as a feedback interconnection. Mean-square stability criteria and stability radii have been obtained along those lines in~\cite{Wil,HP,KR06,KR12,Chen,FB}. In particular, a lower bound on the stability radius for a class of analytic semigroups with unbounded stochastic perturbations is derived in~\cite{KR12} and a spectral radius condition involving an operator acting on covariance matrices has been obtained in the input-output setting in~\cite{FB}. For a given diffusion, it is of interest to determine when such a finite-dimensional condition characterizes exponential stability of the entire state, including the part due to an arbitrary initial history. In this regard, a difficulty lies in justifying the expression and the domain of the generator of the covariance system when some of the coefficients in the diffusion are unbounded.

For deterministic time-delay systems, stability can be analyzed using the characteristic roots, see e.g.~\cite{Datko78,Mich,Nic,MBN,Jin}. A different approach consists of prescribing the derivative of a Lyapunov--Krasovskii functional along the solutions of the system. For instance, for a single delay $h$, one may prescribe the negative of a quadratic form in $x(t)$, $x(t-h)$ and the history over $[t-h,t]$. The associated complete-type functionals and delay Lyapunov matrices have been studied in~\cite{KZ,KP,K10,Kharitonov2013}. See also~\cite{GKC03,Fridman14,Briat15delay} for complete quadratic functionals and~\cite{Gu97,FN,GZP,SGA15} for positivity conditions and finite-dimensional approximations. Necessary conditions involving the delay Lyapunov matrix are given in~\cite{EM}. The same matrix also arises in the computation of the $\mathcal H_2$ norm~\cite{JarlebringVanbiervlietMichiels2011}.

The connection with operator Lyapunov equations is particularly useful in the present context. The infinite-horizon quadratic cost problem for hereditary systems was considered in~\cite{DMM75} and the kernels of solutions of operator Riccati equations were studied in~\cite{Kw}. On the product of the current state space and a space of square integrable histories~\cite{BDDM07,BatkaiPiazzera05}, the value $x(t-h)$ is an unbounded observation. Nevertheless, along a trajectory, the squared norm of this delayed value is integrable over finite time intervals. This distinction, which also arises when the delay enters the diffusion~\cite{Fla}, will allow us to prescribe a cost involving delayed values while requiring the functional itself to be bounded on the product space.

For stochastic delay equations, scalar moment equations, Lyapunov functionals, discretization methods and linear matrix inequality conditions have been considered in~\cite{AR,BN,Shaikhet,FS18,FS,Syk}. Algebraic conditions for second-moment stability boundaries and spectral conditions for systems with delayed diffusion have been obtained in~\cite{ID,AT}. In the neutral case, the difference operator also propagates the initial history. The construction of deterministic functionals in this case is addressed in~\cite{Kharitonov05N,VK,CanulMelchor23} and converse results for neutral equations in Hale's form are given in~\cite{PepeKarafyllis13}. See also~\cite{Rab,CMS,Ben,Netto} for the deterministic stability problem and~\cite{LLW,Ngoc,Ngoc22} for mean-square stability conditions.

A further difficulty arises when the delay depends on a Markov chain. The stability of systems with randomly selected delays has been studied using second moments of solution operators in~\cite{SadeghpourOrosz16,SadeghpourBredaOrosz2019}. Stability conditions for stochastic functional differential equations with switching can be found in~\cite{YuanMao04,SZ,NguyenYin20}. Suppose that the active delay is smaller than the largest possible delay. A portion of the history which is no longer needed in the current mode may be needed again after a switch. It is then natural to ask whether a penalty on the active delayed value suffices to obtain a quadratic lower bound on the whole history, uniformly in the initial mode and the initial time.

Sampled-data control problems provide a further motivation for considering impulsive covariance systems. Indeed, the value of the control input can be included in the state of the system and updated at the sampling instants. In the deterministic case, timer-dependent Lyapunov conditions for infinite-dimensional impulsive systems have been obtained in~\cite{BFP}. In the stochastic case, sampled-data observer-based control of parabolic equations subject to multiplicative noise has been considered in~\cite{WF24}. An issue of interest here is whether the effect of the sampling period on the mean-square stability of the closed-loop system can be characterized without spatial discretization.

\paragraph{Contributions.}
The objective of this paper is to extend the covariance system approach of~\cite{Briat2021NAHS,BD,BriatBook} to linear systems evolving on a separable Hilbert space. Since the trace norm of the second-order moment operator is equal to the expected squared norm of the state, mean-square stability can be studied by considering a positive linear system on a space of trace-class operators.

First, necessary and sufficient conditions for the uniform exponential stability of time-varying covariance systems with impulses at prescribed times are obtained by applying the impulsive Datko lemma~\cite{BFP,TV} with exponent one on the space of second-order moments. The decay estimate is exponential with respect to the sum of the elapsed time and the number of impulses. Since the trace norm is additive on the positive cone, the integral condition can be equivalently expressed in terms of a linear Lyapunov equation in which the weights associated with the flow and the jumps can be prescribed independently. In the autonomous case, a direct proof of the equality of the growth and spectral bounds on the real space of covariance operators is given. See also the results on positive semigroups in~\cite{PSS19,GM}.

Second, we consider the case where the diffusion consists of admissible observations followed by a bounded input operator from a finite-dimensional space. It is shown that the covariance generator and the deterministic covariance generator then have the same domain. Once the exponential stability of the deterministic system has been established, exponential mean-square stability for all initial states is characterized by the spectral radius of a positive linear map on symmetric matrices. The adjoint of this map enters a linear matrix equation for the computation of the Lyapunov operator. The importance of the assumption on the diffusion is illustrated by a parabolic equation with gradient noise for which the two domains differ even though the covariance semigroup is exponentially stable.

Third, we establish a converse Lyapunov--Krasovskii theorem for retarded and neutral stochastic equations on the product of a finite-dimensional space and a space of square integrable histories. The decrease prescribed along the trajectories of deterministic systems in~\cite{KZ,Kharitonov2013} is imposed here in expectation. For neutral equations with Markovian switching, the difference operator may depend on the mode provided that the difference variable is preserved at the switching instants. In the single-mode case, the respective contributions of the difference operator and the delayed diffusion to the functional are determined. For retarded equations with delays described by matrix-valued measures, we characterize when the history block is the sum of a multiplication operator and a compact operator. For a retarded equation with a single constant delay and constant coefficients, we derive the kernels explicitly and determine when the double integral kernel is continuous across the diagonal.

Fourth, an explicit expression for the multiplication operator acting on the history is obtained for retarded systems with Markovian switching delays. This allows us to determine when penalizing the active delayed value suffices to bound the functional from below by a positive multiple of the squared norm of the history. We then show how penalizing the state at the largest delay in every mode yields a uniform lower bound. We also obtain a converse differential condition for time-dependent coefficients without imposing differentiability of the kernels.

Finally, we consider the sampled-data regulation of the relative occupancies of two classes in a first-in first-out (FIFO) buffer. When the sampling period is greater than or equal to the residence time, the mean-square stability of the closed-loop system can be established by considering the evolution of three scalar moments only. A Lyapunov functional on the full state space allows us to consider shorter, possibly aperiodic, sampling intervals. We use the covariance equation a second time to compute the fourth moment of the regulation error and assess the accuracy of the simulations.

\paragraph{Outline.} This paper is structured as follows. Covariance systems are introduced in Section~\ref{sec:semi}. Stability conditions are obtained in terms of the transition operators in Section~\ref{sec:trans} and in terms of the generators in Section~\ref{sec:gen}. In Section~\ref{sec:lift}, these conditions are expressed in terms of the stochastic system and applied to partial differential equations and to retarded and neutral systems. Complete Lyapunov--Krasovskii functionals for these delay systems and the corresponding converse results are given in Section~\ref{sec:kernels}. Section~\ref{sec:sampled} is devoted to the sampled-data regulation of a FIFO buffer.

\paragraph{Notations.} The sets of real and nonnegative real numbers are denoted by $\R$ and $\R_+$, respectively. The space of real symmetric matrices of order $p$ is denoted by $\Sym^p$. The transpose of a real matrix and the adjoint of an operator are denoted by the superscript $*$. The Euclidean norm is denoted by $|\cdot|$. The space of bounded linear operators on a Hilbert space $H$ is denoted by $L(H)$. All Hilbert spaces considered below are real and separable unless otherwise specified. The identity matrix of dimension $n$ and the identity operator on a space $X$ are denoted by $I_n$ and $I_X$, respectively. The domain and resolvent set of an operator $A$ on $X$ are denoted by $D(A)$ and $\rho(A)$, respectively, and $R(\lambda,A)=(\lambda I_X-A)^{-1}$. The spectral radius of a bounded operator $B$ is denoted by $r(B)$. The expectation is denoted by $\E$ and $\ind_E$ is the indicator of the event $E$. The relations $\succeq0$ and $\succ0$ denote positive semidefiniteness and positive definiteness of symmetric matrices, respectively.

\section{Covariance systems on Hilbert spaces}\label{sec:semi}
Let us first consider a linear stochastic system with state $z(t)$ in a Hilbert space and, possibly, a mode taking finitely many values. We wish to construct a deterministic system whose state determines $\E\norm{z(t)}^2$. Two properties will be essential. The evolution must be defined for every admissible initial second-order moment. Moreover, the norm of the associated transition operator must give the best uniform mean-square bound for unit initial states. We first specify the space on which these two properties can be obtained simultaneously.

\subsection{The space of second-order moments}

Let $H$ be a nonzero separable real Hilbert space with inner product $\ip{\cdot}{\cdot}$ and associated norm $\norm{\cdot}$. For $x,y\in H$, $xy^*$ denotes the operator of rank at most one defined by $(xy^*)v=x\ip yv$. A bounded operator $Z$ is said to be trace class if
\[
\begin{aligned}
 &\norm Z_1=\tr|Z|=\sum_{k}\ip{|Z|e_k}{e_k}<\infty,&& |Z|=(Z^*Z)^{1/2},
 \end{aligned}
\]
where $(e_k)$ is any orthonormal basis of $H$. This sum is independent of the choice of the basis. We denote by $\sone$ the real Banach space of \emph{self-adjoint trace-class operators} on $H$, equipped with the trace norm $\norm{\cdot}_1$. Equivalently, a compact self-adjoint operator belongs to this space if and only if its eigenvalues, repeated according to their multiplicities, are absolutely summable. For a bounded \emph{self-adjoint} operator $Z$, we write $Z\ge0$ if $\ip{Zx}x\ge0$ for all $x\in H$. If, in addition, $Z$ is trace class, then $\norm Z_1=\tr Z$.

Let $z$ be an $H$-valued random variable such that $\E\norm z^2<\infty$. Since $\norm{zz^*}_1=\norm z^2$, the operator $Z=\E[zz^*]$ is well defined as a Bochner integral in $\sone$. Moreover, $Z\ge0$ and
\begin{equation}\label{eq:tracecost}
\begin{aligned}
 &\norm Z_1=\E\norm z^2,&& \tr(PZ)=\E\ip{Pz}z
 \end{aligned}
\end{equation}
for any bounded self-adjoint operator $P$. The second identity follows from the continuity of $Z\mapsto\tr(PZ)$ in the trace norm. Conversely, if $Z=\sum_k a_k e_ke_k^*\ge0$ is trace class, then $z=\sum_k\sqrt{a_k}\xi_k e_k$, where the $\xi_k$'s are independent centered random variables of unit variance, converges in mean square and has second-order moment $Z$. In particular, every positive trace-class operator can be obtained as a second-order moment.

When a mode $\sigma$ takes values in $\{1,\ldots,N\}$, the operators of interest are
\[
\begin{aligned}
 &Z_i=\E[zz^*\ind_{\{\sigma=i\}}],&& i=1,\ldots,N.
 \end{aligned}
\]
Whenever $\mathbb P(\sigma=i)>0$, we have
\[
 Z_i=\mathbb P(\sigma=i)\E[zz^*\mid\sigma=i].
\]
The advantage of considering the unnormalized second-order moments is twofold. They remain well defined when the probability of being in a given mode is zero and their sum coincides with the second-order moment of the state. In particular,
\[
 \sum_{i=1}^N\tr Z_i=\E\norm z^2 .
\]
Accordingly, let
\[
\begin{aligned}
 &\X=(\sone)^N,&& \norm Z_1=\sum_{i=1}^N\norm{Z_i}_1 .
 \end{aligned}
\]
The cone $\X_+$ consists of the tuples $Z=(Z_1,\ldots,Z_N)$ such that $Z_i\ge0$ for all $i$. A linear map is said to be positive if it maps this cone into itself. For arbitrary positive trace-class $Z_i$ one may, for instance, take the initial mode to be uniform and prescribe the conditional second-order moment $NZ_i$ in mode $i$. If the initial mode law is fixed, a mode of zero probability must have $Z_i=0$. The case $N=1$ is included in all the results below.

The dual of $\X$ can be identified with the space of $N$-tuples of bounded self-adjoint operators on $H$, equipped with the norm and duality pairing
\[
\begin{aligned}
 &\norm P=\max_i\norm{P_i},&& \ip PZ=\sum_i\tr(P_iZ_i).
 \end{aligned}
\]
Indeed, for a bounded linear functional $f$ on one component, the symmetric bilinear form $(x,y)\mapsto f((xy^*+yx^*)/2)$ is bounded by $\norm f\norm x\norm y$. Hence, there exists a unique bounded self-adjoint $P$ such that $f(xx^*)=\ip{Px}x$. Spectral truncation then yields $f(Z)=\tr(PZ)$ for every self-adjoint trace-class operator $Z$. Testing on unit vectors gives equality of the norms. Positivity of $f$ is equivalent to $P\ge0$. This also explains why the unknown in the Lyapunov equation will be a bounded operator, even though the state of the covariance system is trace class.

Denote by $\Ic=(I_H,\ldots,I_H)$ the tuple of identity operators and by $E_j X$ the tuple having $X$ in position $j$ and zeros elsewhere. By separating the positive and negative eigenvalues in each component, we obtain
\begin{equation}\label{eq:base}
\begin{aligned}
 &\ip{\Ic}Z=\norm Z_1&&(Z\ge0),&&
 Z=Z^+-Z^-,&& Z^\pm\ge0,&& \norm Z_1=\norm{Z^+}_1+\norm{Z^-}_1.
 \end{aligned}
\end{equation}
It follows that, for every bounded positive map $L$ on $\X$,
\begin{equation}\label{eq:norm}
 \norm L=\sup_{j, \norm x=1}\norm{L E_j(xx^*)}_1=\norm{L^*\Ic}.
\end{equation}
To see this, denote the supremum by $b$. For $Z\ge0$, spectral decomposition gives $\norm{LZ}_1\le b\norm Z_1$. Applying this estimate to $Z^+$ and $Z^-$ gives the same inequality for all $Z\in\X$. The last equality in~\eqref{eq:norm} follows by evaluating the quadratic forms associated with the components of $L^*\Ic$.

\subsection{The second-moment lift}
Let $z(t)$ and $\sigma(t)$ denote the state and the mode at time $t$ corresponding to the initial conditions $z(s)=x$ and $\sigma(s)=j$. For any given initial mode, we consider the same noise and the same exogenous mode process for all initial states. We assume that $x\mapsto z(t)$ is linear from $H$ to $L^2(\Omega;H)$ with a bound which is uniform in $s$ whenever $t-s$ remains bounded. We denote expectation for the initial condition $(s,j,x)$ by $\E_{s,j,x}$. We also require the following property when restarting the system at an intermediate time $u$. For $t\ge u\ge s$, the conditional expectation of $\ip{P_{\sigma(t)}z(t)}{z(t)}$ given the information available at time $u$ equals the expectation computed from $(u,\sigma(u),z(u))$, for each $P\in\X^*$. For random initial data we assume that $z(s)$ is square integrable, that $(z(s),\sigma(s))$ is measurable with respect to the information available at time $s$ and that the above conditional expectation identity holds for all $t\ge u\ge s$, including $u=s$. This property follows from the independence of future increments and uniqueness of the solution upon restarting the system at time $u$, by approximating square integrable random initial conditions by simple functions.
The following result relates the mean-square estimate for the stochastic system to the norm of the transition operator of the covariance system.
\begin{proposition}\label{prop:lift}
There is a unique bounded positive linear map $\U(t,s)$ on $\X$ such that
\begin{equation}\label{eq:stoch}
 (\U(t,s)E_j(xx^*))_i
   =\E_{s,j,x}[z(t)z(t)^*\ind_{\{\sigma(t)=i\}}].
\end{equation}
This map satisfies the composition law. For random initial data satisfying the above assumptions, the second-order moments satisfy $Z(t)=\U(t,s)Z(s)$. Moreover, we have
\begin{equation}\label{eq:exactnorm}
 \norm{\U(t,s)}=\sup_{j, \norm x=1}\E_{s,j,x}\norm{z(t)}^2.
\end{equation}
If the moments are time homogeneous and the right-hand side of~\eqref{eq:stoch} converges to $\ind_{\{i=j\}}xx^*$ in trace norm as $t\downarrow s$ for every $j,x$, the lift is a $C_0$-semigroup.
\end{proposition}
\begin{proof}
Since $\norm{z(t)z(t)^*}_1=\norm{z(t)}^2$, the expectation in~\eqref{eq:stoch} is well defined. Taking the duality pairing of the right-hand side of~\eqref{eq:stoch} with $P\in\X^*$ and summing over the modes yields the bounded quadratic form $\E_{s,j,x}\ip{P_{\sigma(t)}z(t)}{z(t)}$ in $x$. By polarization, this quadratic form is represented by a bounded self-adjoint operator on $H$. Hence, any linear relation between the initial conditions $E_jxx^*$ also holds between their images, since it holds after taking the duality pairing with any $P\in\X^*$. This proves that the linear extension to their span is well defined. The spectral decomposition and~\eqref{eq:base} then yield the existence and uniqueness of a bounded positive extension to $\X$ together with~\eqref{eq:exactnorm}.

Conditioning at time $u$ yields the composition law for $E_jxx^*$ and, by linearity and continuity, for any $Z\in\X$. Conditioning at time $s$ proves the assertion for random initial data, even when $z(s)$ and $\sigma(s)$ are dependent. Finally, in the time-homogeneous case, strong continuity at zero follows by density and local boundedness. The semigroup property then implies strong continuity at any time.
\end{proof}

In particular, the exact norm measures mean-square exponential stability uniformly in the initial mode and state. More precisely, exponential stability in mean square means that there exist $M\ge1$ and $\alpha>0$ such that
\[
\begin{aligned}
 &\E_{s,j,x}\norm{z(t)}^2\le M e^{-\alpha(t-s)}\norm x^2
 &&\text{for all }t\ge s, j=1,\ldots,N, x\in H.
 \end{aligned}
\]
By~\eqref{eq:exactnorm} this is equivalent to the corresponding operator norm estimate for $\U(t,s)$. This construction does not require a common bounded sample operator on $H$. For results on the existence of stochastic flows, see e.g.~\cite{GP}.

\begin{example}[Failure of bounded sample operators]\label{ex:flow}
Let $H=\ell^2(\mathbb N;\R^2\times\R)$, let $D$ generate planar rotations with unit angular velocity and let $a>0$. With a single scalar Brownian motion, consider
\[
\begin{aligned}
 &\dd u_n=(-aI_2+2\pi nD)u_n\dd t,&&
 \dd v_n=-av_n\dd t+u_{n,1}\dd W .
 \end{aligned}
\]
The drift generates a damped rotation group by dominated convergence and the diffusion is bounded. The isometry gives
$\E\norm{z(t)}^2\le e^{-2at}(1+t)\norm{z(0)}^2$.
For the unit input with $u_n(0)=(1,0)$ and all other coordinates zero, the output $v_n(1)$ is $e^{-a}\int_0^1\cos(2\pi n r)\dd W(r)$. These outputs for $n\ge1$ are independent centered Gaussians of common positive variance. Their absolute supremum is infinite almost surely, already on this countable set of inputs. This precludes a common bounded sample operator even in an exponentially stable system.
\end{example}

\subsection{Time-varying covariance systems with impulses}\label{sec:imp}

The composition property in~\cref{prop:lift} allows us to consider systems whose coefficients depend on time. It also allows us to separate the evolution between consecutive impulses from the action of the impulses. We adopt the convention that the state at an impulse time is its value immediately after the impulse.

\begin{definition}
A covariance system on $\X$ consists of a flow $\U(t,s)$ and a possibly empty sequence of jump operators $\J_k$ at prescribed times $t_k$. Its trajectories satisfy
\[
 \begin{aligned}
 Z(t)&=\U(t,s)Z(s), &&t_k\le s\le t<t_{k+1},\\
 Z(t_k)&=\J_k Z(t_k^-), &&k\ge 1 .
 \end{aligned}
\]
Here $t_0=0$ and the last flow interval extends to infinity when there are finitely many impulses. The impulse times are strictly increasing, positive and locally finite. On each interval between consecutive resets let $\U(t,s)$ be a positive evolution family on $\X$, jointly strongly continuous on the closed flow interval. Hence, $\U(s,s)=I_{\X}$ and $\U(t,r)\U(r,s)=\U(t,s)$ within the interval. For $t_{k-1}\le s<t_k$, the operator $\U(t_k,s)$ gives the value immediately before the impulse. We further assume that
\[
\begin{aligned}
 &L=\sup\{\norm{\U(t,s)}:0\le t-s\le1, s,t\text{ in one closed flow interval}\}<\infty,
 && \norm{\J_k}\le J,&& J\ge1 ,
 \end{aligned}
\]
where $\J_k$ are positive bounded maps.

\end{definition}

The full transition $\Sc(t,s)$ is the chronological product of flows and resets at times in $(s,t]$, with $\Sc(s,s)=I_{\X}$. Let us also define
\[
\begin{aligned}
 &\kappa(t,s)=\#\{k:s<t_k\le t\},&&
 \Sc(t_k,s)=\J_k\Sc(t_k^-,s)&&(s<t_k).
 \end{aligned}
\]
The above product uniquely determines the trajectory for each initial condition and satisfies the composition law. The existence of the left limits follows from strong continuity. For the lift of~\cref{prop:lift} to define such a flow, one must also verify joint strong continuity and the required local bound. For example, a uniform local bound, forward continuity and $\U(s+h,s)Z\to Z$ uniformly on compact subintervals of the closed flow interval, with $s$ and $s+h$ in that interval, imply joint continuity by the composition law.

Forward continuity alone is insufficient. In dimension one, set $\U(t,s)=(1-t)/(1-s)$ for $s\le t<1$, zero for $s<1\le t$, and one for $1\le s\le t$. This is a bounded positive evolution satisfying the composition law with continuous forward orbits and a discontinuity at $(1,1)$, even though its square root is a deterministic state cocycle.

\paragraph{Covariance equations at the impulse times.}

Let us now derive the jump operator associated with a change of mode and a reset of the state at time $t_k$. Given the past up to $t_k^-$ and the current mode $j$, let $p_{ji}^{(k)}$ be the probability of a transition to mode $i$. Conditionally on this transition, the state is reset from $x$ to $D_{ij}^{(k)}x$, where the conditional law of the reset is prescribed independently of the past. Suppose also that $x\mapsto D_{ij}^{(k)}x$ is linear into $L^2(\Omega;H)$ with uniformly bounded norm. The mode-indexed covariance and the dual jump operator are then given by
\begin{align*}
 (\J_k Z)_i&=\sum_j p_{ji}^{(k)}\E[D_{ij}^{(k)}Z_j D_{ij}^{(k)*}],\\
 (\J_k^*P)_j&=\sum_i p_{ji}^{(k)}\E[D_{ij}^{(k)*}P_i D_{ij}^{(k)}].
\end{align*}
The first expectation is defined initially for $Z_j=xx^*$ by the outer product of $D_{ij}^{(k)}x$. The second is defined by the expected quadratic form. Polarization and spectral decomposition as in~\cref{prop:lift} extend both expressions. In particular, $\norm{\J_k}$ is bounded by the largest squared norm of the maps into $L^2(\Omega;H)$. This justifies the use of the above formulas even when the realization by bounded sample operators is unavailable.

An identity reset preserves the phase point. For a retarded equation it preserves both the current value and the history, whereas resetting only the current value to $Dx$ acts by $\diag(D,I_{L^2})$ and also changes the cross moments in general. For a neutral equation, preserving the difference variable may result in a jump of the current value when the difference matrix depends on the mode. See Section~\ref{sec:complete}.

When the sequence of impulses is empty, $\Sc(t,s)=\U(t,s)$ for all $t\ge s$. Even if the flow depends only on $t-s$, the full transition generally depends on the location of the impulses in $(s,t]$. For instance, for a scalar state satisfying $\dot x=a(t)x$ and $x(t_k)=d_kx(t_k^-)$, one has
\[
 \Sc(t,s)Z=\exp\left(2\int_s^t a(r)\dd r\right)
 \left(\prod_{s<t_k\le t}d_k^2\right) Z .
\]
Two intervals of equal length may therefore give different second-order moments even when $a$ is constant.

\subsection{Autonomous covariance systems}

\leavevmode{}%
Recall that a $C_0$-semigroup on $\X$ is a family of bounded linear operators $\T(t)$, $t\ge0$, satisfying $\T(0)=I_{\X}$, $\T(t+s)=\T(t)\T(s)$ and $\lim_{t\downarrow0}\norm{\T(t)Z-Z}_1=0$ for all $Z\in\X$. Its generator is the operator
\[
 \G Z=\lim_{t\downarrow0}\frac{\T(t)Z-Z}{t}
\]
whose domain $D(\G)$ consists of all $Z\in\X$ for which this limit exists in $\X$. We refer the reader to~\cite{EngelNagel2000} for further details.

\begin{definition}
An autonomous covariance system is a positive $C_0$-semigroup $\T$ on $\X$ acting by $Z(t)=\T(t)Z(0)$. Its generator is denoted by $\G$. The growth bound $\omega_0$ is defined as the infimum of all $\omega$ for which $\norm{\T(t)}\le M e^{\omega t}$ for some finite $M$ and every $t\ge0$. The spectral bound $s(\G)$ is the supremum of the real parts of its spectrum, with $\sup\varnothing=-\infty$. Spectra are taken after complexification.
\end{definition}

Autonomy concerns the evolution of the second-order moments. The state of the stochastic system may jump. For instance, let the state be constant between the arrivals of an independent Poisson process of rate $\lambda$ and let $x^+=Dx^-$ at each arrival, where $D\in L(H)$. Conditioning on the number of arrivals yields
\[
\begin{aligned}
 &\T(t)Z=e^{-\lambda t}\sum_{n\ge0}\frac{(\lambda t)^n}{n!}D^n Z(D^*)^n,
 && \G Z=\lambda(DZD^*-Z).
 \end{aligned}
\]
The series converges in operator norm on bounded time intervals. In this example the jumps are accounted for in the semigroup itself. The same issue arises for Markovian switching, as discussed in Section~\ref{sec:markov}.

\subsection{Classes of systems admitting a covariance representation}

It is important to distinguish between the semigroup of the deterministic system and the covariance semigroup of the stochastic system. Let $A$ generate a $C_0$-semigroup $S$ on $H$. In the absence of noise, the second-order moment evolves according to $Z\mapsto S(t)ZS(t)^*$. In the presence of multiplicative noise, replacing $S$ in this expression by the solution operator of the mean equation would, in general, give an incorrect result. This point will be illustrated in Section~\ref{sec:sampled}.

Let us briefly discuss the classes of systems which can be considered in this setting and the corresponding choices of the state space, see e.g.~\cite{Curtain95,EngelNagel2000,BFP}.

Reaction--diffusion and transport equations can be considered on $L^2$ spaces. For the wave equation with homogeneous Dirichlet boundary conditions on a bounded smooth domain $\Omega$, one can take $H=H^1_0(\Omega)\times L^2(\Omega)$, the state consisting of the displacement and the velocity. For a clamped Euler--Bernoulli beam on $(0,1)$, the corresponding space is $H^2_0(0,1)\times L^2(0,1)$.

In the case of conservative systems, one may consider, for instance, the Schr\"odinger equation. Indeed, the group generated by $\mathrm i\Delta$ with homogeneous Dirichlet boundary conditions can be viewed as an orthogonal group on the real Hilbert space of pairs consisting of the real and imaginary parts of the solution of the Schr\"odinger equation. In this case, its second-order moment includes the cross moments between those two parts.

Product spaces are also useful for the analysis of coupled ordinary and partial differential equations. In particular, a boundary condition involving the state of an ordinary differential equation can be incorporated in the domain of the generator of the interconnected system.

In the case of systems with discrete and distributed delays, the state consists of the current value of the solution and its history. For neutral systems, the choice of the finite-dimensional component needs to be modified as explained in Section~\ref{sec:neutral}. Similarly, a Volterra equation can be considered whenever the introduction of a memory variable yields a $C_0$-semigroup on a Hilbert space.

In all those cases, the generation property needs to be established for the boundary and interconnection conditions under consideration. For finitely many independent scalar Wiener processes, bounded linear diffusion operators then suffice for the construction in Section~\ref{sec:lift}. The case of certain unbounded diffusion operators is addressed in Section~\ref{sec:obs}. A finite-state Markov chain can also be included by considering one second-order moment per mode. Prescribed switching and sampling times lead, in general, to the transition operators considered in Section~\ref{sec:imp}.

Finally, one may consider the linearization of a nonlinear partial differential equation about a stationary solution. For instance, in the case of a reaction term $f(v)$, the linearized reaction term about $\bar v$ is $f'(\bar v)z$ where $z$ is the deviation from $\bar v$. If $f'(\bar v)\in L^\infty(\Omega)$, this term defines a bounded perturbation of the diffusion generator on $L^2(\Omega)$. For the resulting stochastic equation to be homogeneous, the noise coefficient must vanish at the equilibrium. The boundary conditions must also be linearized. The conclusions then pertain to the variational equation. An implication for the nonlinear system would require additional estimates on the remainder.

As an example, consider the Lighthill--Whitham--Richards equation $\rho_t+\partial_\xi f(\rho)=0$ on a finite road section~\cite{LW55,R56}. For smooth perturbations of a constant equilibrium $\bar\rho$ and a smooth flux, the variational equation is $z_t+f'(\bar\rho)z_\xi=0$. For $f'(\bar\rho)\ne0$, prescribing the equilibrium density at the incoming characteristic boundary gives a translation semigroup with zero inflow on $L^2$. When $\xi$ increases in the direction of traffic, the boundary condition is imposed at the entrance of the road section for $f'(\bar\rho)>0$ and at its exit for $f'(\bar\rho)<0$. At critical density the linearized transport speed vanishes. This calculation concerns small perturbations about a constant state and gives no conclusion about shocks.

\section{Stability conditions in terms of the transition operators}\label{sec:trans}
\subsection{Integral stability and Lyapunov conditions}

We first establish a characterization of exponential stability which only involves $\Sc(t,s)$. In the presence of impulses, we require exponential decay with respect to both the elapsed time and the number of impulses. Indeed, since no positive lower bound on the interimpulse times is imposed, arbitrarily many impulses may occur over an interval of fixed length. As illustrated in~\cref{ex:preimpulse}, exponential decay in time alone need not ensure that the sum of the pre-impulse norms in~\eqref{eq:impdatko} is bounded uniformly in the initial time. When $\Sc$ describes the second-order moments of a stochastic system,~\cref{prop:lift} gives $\E_{s,j,x}\norm{z(t)}^2\le\norm{\Sc(t,s)}\norm x^2$. Hence, the decay rates obtained for the covariance system apply directly to the second-order moments of the stochastic system.

All integrals with values in $\X^*$ are understood in the weak-star sense, i.e. by pairing with each $Z\in\X$. Similarly, weak-star measurability and continuity refer to measurability and continuity of all such pairings.

The implication (ii) $\Rightarrow$ (i) in the following result corresponds to the case $p=1$ of the impulsive Datko lemma in~\cite{TV}. See also~\cite{BFP} for time-invariant flows. We give a proof using the sum of the elapsed time and the number of impulses.

\begin{theorem}[Impulsive converse theorem]\label{th:hybrid}
The following are equivalent.
\begin{enumerate}
\item There exist $M\ge1$, $\alpha>0$ and $0<\rho<1$ such that
\begin{equation}\label{eq:hybrid}
\begin{aligned}
 &\norm{\Sc(t,s)}\le M e^{-\alpha(t-s)}\rho^{\kappa(t,s)}&&(t\ge s\ge0).
 \end{aligned}
\end{equation}
\item There exists a constant $b>0$ such that, for every $s\ge0$ and every $Z\in\X$,
\begin{equation}\label{eq:impdatko}
 \int_s^\infty \norm{\Sc(u,s)Z}_1\dd u+\sum_{t_k>s}\norm{\Sc(t_k^-,s)Z}_1\le b\norm Z_1 .
\end{equation}
\item For every bounded weak-star measurable $Q$ and bounded sequence $R_k$ with $Q(t),R_k\ge q\Ic$ for some $q>0$, there is a unique bounded solution $P$ of
\begin{equation}\label{eq:integral}
 \begin{aligned}
 P(s)={}&\Sc(t,s)^*P(t)+\int_s^t\Sc(u,s)^*Q(u)\dd u\\
        &+\sum_{s<t_k\le t}\Sc(t_k^-,s)^*R_k,&& t\ge s\ge0 ,
 \end{aligned}
\end{equation}
and $P(s)\ge0$ for every $s$.
\item For some weights as in (iii), a bounded $P\ge0$ satisfies~\eqref{eq:integral} with $\ge$ in place of equality.
\end{enumerate}
When there are no scheduled jumps all sums and requirements on $R$ are omitted.
\end{theorem}
\begin{proof}
\emph{Proof that (i) implies (iii).}
Assume that~\eqref{eq:hybrid} holds. We define $P(s)$ as the sum of the improper integral and the series obtained by letting $t$ tend to infinity in~\eqref{eq:integral}. Its norm is bounded by $M(\sup\norm Q/\alpha+\sup_k\norm{R_k}/(1-\rho))$, since the $j$th subsequent pre-jump term has $j-1$ preceding jumps. The pairings are measurable by weak-star measurability and boundedness of $Q$, since each continuous orbit is the pointwise limit of simple functions on a flow interval. The composition law then yields~\eqref{eq:integral}. Uniqueness follows by letting $t$ tend to infinity in that identity.

\emph{Proof that (iii) implies (iv) and that (iv) implies (ii).}
The first implication is immediate since the integral and the series defining $P(s)$ are nonnegative. Assume now that (iv) holds. Evaluating the inequality at $Z\ge0$, omitting the nonnegative terminal term and letting $t$ tend to infinity yields (ii) on $\X_+$. The result for arbitrary $Z\in\X$ follows from~\eqref{eq:base}.

\emph{Proof that (ii) implies (i).}
Let $y(u)=\Sc(u,s)Z$ for some $Z\in\X$. By (ii), the sum of the integral and the series in~\eqref{eq:impdatko} is bounded from above by $b\norm Z_1$. We first derive a uniform bound on the transition operators. If $t-s\ge1$ and there is no impulse in $(t-1,t]$, integrating $\norm{y(t)}_1\le L\norm{y(u)}_1$ over $[t-1,t]$ yields $\norm{y(t)}_1\le Lb\norm Z_1$. Otherwise, either $t-s<1$ and no impulse has occurred since $s$, or the last impulse occurred at some $t_k\in(t-1,t]$. In the former case, we have $\norm{y(t)}_1\le L\norm Z_1$. In the latter case, we have
\[
 \norm{y(t)}_1\le LJ\norm{y(t_k^-)}_1\le LJb\norm Z_1.
\]
Hence, $\norm{\Sc(t,s)}\le C:=L\max(1,b,Jb)$ for all $t\ge s$. By the composition law, we then have, for $s\le u\le t$ and $s<t_k\le t$,
\[
\begin{aligned}
 &\norm{y(t)}_1\le C\norm{y(u)}_1,&&
 \norm{y(t)}_1\le CJ\norm{y(t_k^-)}_1 .
 \end{aligned}
\]
Integrating the first inequality and summing the second one, we get
\[
 (t-s+\kappa(t,s))\norm{\Sc(t,s)}\le CJb.
\]
Let $D=2CJb$. Let us partition $[s,t]$ as follows. Starting at $u=s$, we choose the smallest $v\le t$ such that $v-u+\kappa(v,u)\ge D$, whenever such a $v$ exists. We repeat the construction starting at $v$. Since $\kappa$ increases by one at each impulse, we have $v-u+\kappa(v,u)\le D+1$ and $\norm{\Sc(v,u)}\le1/2$. The norm of the transition operator on the remaining interval is bounded from above by $C$. By the additivity of $\kappa$ and the composition law, we get
\[
 \norm{\Sc(t,s)}\le 2C \exp\left(-\frac{\log 2}{D+1}((t-s)+\kappa(t,s))\right).
\]
This proves (i) using only the local bounds.
\end{proof}

The estimates are uniform over any family of impulse sequences for which the hypotheses hold with the same constants. However, $P(s)$ may depend on all the impulse times subsequent to $s$. Hence, the construction need not yield a common functional or one depending only on past impulse times.

\begin{example}[Role of the pre-impulse observations]\label{ex:preimpulse}
Let $\U(t,s)=e^{-(t-s)}I_{\X}$, $\J_k=I_{\X}$ and $t_k=\sqrt{k}$. The continuous integral in~\eqref{eq:impdatko} equals $\norm Z_1$ for every starting time. However, the interval $(n,n+1]$ contains $2n+1$ impulses. For $s=n$ the sum of the corresponding pre-impulse norms is at least $(2n+1)e^{-1}\norm Z_1$. Hence, uniform exponential decay in elapsed time alone does not imply~\eqref{eq:hybrid} for locally finite impulse sequences. If instead $\kappa(t,s)\le c_0+c_1(t-s)$ with fixed nonnegative $c_0,c_1$, then any uniform exponential time estimate implies~\eqref{eq:hybrid} by choosing $-\log\rho$ sufficiently small.
\end{example}

\subsection{Time-varying systems without impulses}

When the impulse sequence is empty, $\kappa(t,s)=0$ and the sums in~\cref{th:hybrid} vanish. Hence, uniform exponential stability of $\U$ is equivalent to the existence of $b>0$ such that
\[
\begin{aligned}
 &\int_s^\infty\norm{\U(u,s)Z}_1\dd u\le b\norm Z_1,&& s\ge0, Z\in\X .
 \end{aligned}
\]
It is important that the same constant $b$ be valid for all initial times $s$. For comparison, Datko's criterion for evolution families~\cite[Theorem~1]{Datko1972} integrates the squared norm of an orbit in a Banach space. Here, on the positive cone, the first power of the trace norm already gives the second moment. In particular, for initial data $E_j(xx^*)$, the integrand is $\E_{s,j,x}\norm{z(u)}^2$. The sum in~\eqref{eq:impdatko} accounts for the pre-impulse observations when impulses are present.

For a bounded weak-star measurable $Q$ satisfying $Q(u)\ge q\Ic$ for some $q>0$, the bounded solution in the stable case is given by
\begin{equation}\label{eq:timecost}
 P(s)=\int_s^\infty\U(u,s)^*Q(u)\dd u
     =\U(t,s)^*P(t)+\int_s^t\U(u,s)^*Q(u)\dd u .
\end{equation}
This is the form of the Lyapunov equation that we shall use for systems with time-dependent matrices and Markovian switching delays in Section~\ref{sec:switch}.

By continuity of the flow at $s$, we have $\ip{P(s)}Z>0$ for every nonzero $Z\in\X_+$. A uniform lower bound $P(s)\ge c\Ic$, $c>0$, holds if and only if there exist $\delta,\epsilon>0$ such that
\begin{equation}\label{eq:lower}
\begin{aligned}
 &\int_s^{s+\delta}\norm{\U(u,s)Z}_1\dd u\ge \epsilon\norm Z_1,
 && s\ge0,&& Z\ge0 .
 \end{aligned}
\end{equation}
Indeed, sufficiency follows from~\eqref{eq:base} and $Q(u)\ge q\Ic$. Conversely, choose $\delta$ large enough that $\norm{\U(s+\delta,s)^*P(s+\delta)}\le c/2$ uniformly in $s$. Pairing~\eqref{eq:timecost} at $t=s+\delta$ with $Z\ge0$ gives~\eqref{eq:lower} with $\epsilon=c/(2\sup_u\norm{Q(u)})$.

\subsection{Periodic systems}\label{sec:periodic}
In the periodic case, it is sufficient to study the evolution of the covariance system over one period. The periodicity assumption below concerns both the transition operators and the sequence of impulse times.
\begin{corollary}\label{cor:period}
Suppose $\Sc(t+T,s+T)=\Sc(t,s)$ for some $T>0$ and the reset times are exactly the translates of a finite pattern in $(0,T]$ by $nT$, $n\ge0$. Then~\eqref{eq:hybrid} holds if and only if $r(\Sc(T,0))<1$. Under these equivalent conditions, the bounded solution in~\cref{th:hybrid} is $T$-periodic whenever the flow weight is $T$-periodic and the jump weights are repeated at the corresponding impulses in each period.
\end{corollary}
\begin{proof}
Necessity follows from the identity $\Sc(nT,0)=\Sc(T,0)^n$. Conversely, we decompose $\Sc(t,s)$ at the first and last multiples of $T$ in $[s,t]$, whenever they exist. By periodicity and local boundedness, the norm of the transition operator over any interval of length at most $T$ is uniformly bounded. Since $r(\Sc(T,0))<1$, the powers of $\Sc(T,0)$ decay geometrically. Hence, $\norm{\Sc(t,s)}$ is bounded from above by $M_0e^{-\beta(t-s)}$ for some $\beta>0$. If there are $p$ jumps per period, $\kappa(t,s)\le p(1+(t-s)/T)$. Choosing $\rho\in(0,1)$ sufficiently close to one so that $\beta+(p/T)\log\rho>0$ yields~\eqref{eq:hybrid}. The periodicity of $P$ follows from uniqueness by a time translation of $T$.
\end{proof}

The periodicity of the transition operators alone does not suffice, even when all the resets are identities. For example, the scalar transition $e^{-(t-s)}$ with identity jumps at $n+1/(j+1)$ for integers $n\ge1$, $1\le j\le n$, is periodic, and each jump repeats one unit later. However, the number of impulses in $(n,n+1]$ is $n$. Applying~\eqref{eq:hybrid} on $[n,n+1]$ would therefore yield $e^{-1}\le M e^{-\alpha}\rho^n$, which is impossible as $n$ tends to infinity.

If the mode is held constant between $kT$ and $(k+1)T$ and chosen at $(k+1)T$ with transition probabilities $p_{ji}$ from $j$ to $i$, the one-period map has components $\sum_j p_{ji}\T_j(T)Z_j$. When the modes are chosen independently with probabilities $p_i$, this map can be expressed as $\iota L$ where $LZ=\sum_j\T_j(T)Z_j$ and $\iota Y=(p_iY)_i$. The nonzero spectra of $\iota L$ and $L\iota$ coincide by the resolvent identity for products. The stability test is therefore $r(\sum_j p_j\T_j(T))<1$. For deterministic flows with different discrete delays this gives a trace-class counterpart of the second-moment test in~\cite{SadeghpourBredaOrosz2019}. The two conditions have the same form, although the corresponding operators act on different history spaces.

\subsection{Autonomous covariance systems}
Let us now specialize the above results to the case of autonomous covariance systems. The period can then be chosen arbitrarily and, for a constant weight, the solution of the integral Lyapunov equation is independent of the initial time.
\begin{corollary}\label{cor:aut}
Let $\T$ be an autonomous covariance system. The following statements are equivalent.
\begin{enumerate}
\item $\T$ is exponentially stable, i.e. $\omega_0<0$.
\item $r(\T(h))<1$ for some, equivalently every, $h>0$.
\item There exists a constant $b>0$ such that
\[
\begin{aligned}
 &\int_0^\infty \norm{\T(t)Z}_1\dd t\le b\norm Z_1
 &&\text{for all }Z\in\X .
 \end{aligned}
\]
\item For every $Q\in\X^*$ with $Q\ge q\Ic$ for some $q>0$ there is a unique $P\in\X^*$ satisfying
\begin{equation}\label{eq:identity}
\begin{aligned}
 &P=\T(t)^*P+\int_0^t\T(u)^*Q\dd u,&& t\ge0 ,
 \end{aligned}
\end{equation}
and this $P$ is nonnegative.
\item There exist $P\in\X^*$, $P\ge0$, and $q>0$ such that
\begin{equation}\label{eq:mildineq}
\begin{aligned}
 &\T(t)^*P-P\le -q\int_0^t\T(u)^*\Ic\dd u,&& t\ge0 .
 \end{aligned}
\end{equation}
\end{enumerate}
In the stable case, the solution in (iv) is
\begin{equation}\label{eq:gram}
 P=\int_0^\infty\T(u)^*Q\dd u .
\end{equation}
\end{corollary}
\begin{proof}
With $\U(t,s)=\T(t-s)$ and no impulses,~\cref{th:hybrid} gives the equivalence of (i) and (iii). The empty impulse pattern is periodic for every $h>0$, so that~\cref{cor:period} gives the equivalence of (i) and (ii). Under (i), taking $Q$ constant in~\eqref{eq:timecost} and changing variables gives~\eqref{eq:gram}, independently of $s$. This proves (iv), which implies (v) by taking $Q=\Ic$. Finally, (v) is the inequality in~\cref{th:hybrid}(iv) with $P$ constant and $Q=q\Ic$.
\end{proof}

\section{Stability conditions in terms of the generators}\label{sec:gen}

The results of Section~\ref{sec:trans} do not require differentiability of the trajectories. We now determine when the integral Lyapunov equation can be replaced by a differential equation between successive impulses and an algebraic equation at the impulses. In the autonomous case, we shall also express the stability conditions in terms of the spectrum of the generator.

\subsection{Differential conditions on a fixed domain}
Let us consider the class of time-varying systems for which the flow on each interval satisfies
\begin{equation}\label{eq:perturb}
 \U(t,s)Z=\T_b(t-s)Z+\int_s^t\T_b(t-u)D(u)\U(u,s)Z\dd u .
\end{equation}
Here $\T_b$ is a positive $C_0$-semigroup with generator $G_b$ on $\X$ and $D(u)$ is uniformly bounded, strongly right-continuous and piecewise strongly continuous. Assume $D(u)+cI_{\X}\ge0$ for one $c\ge0$. As we shall see in Section~\ref{sec:lift}, this includes~\eqref{eq:bounded} when the diffusion operators and rates are uniformly bounded, right-continuous and piecewise continuous in operator norm. Boundedness alone would not ensure the stated time regularity. Replacing $\T_b(t)$ by $e^{-ct}\T_b(t)$ and $D$ by $D+cI_{\X}$ leaves the solution unchanged by direct substitution and the Fubini theorem. We may therefore assume that $D\ge0$ in the proof. Picard iteration on finite intervals gives a positive evolution family and the required local bound by the exponential series.

In the following result $\mathrm d^+/\mathrm d s$ denotes the right derivative of a scalar function. At an impulse time the flow equation is interpreted on the interval starting just after that impulse, with $P(t_k)$ the post-impulse value.

\begin{proposition}\label{prop:diff}
For $Q$ and $R_k$ as in~\cref{th:hybrid}(iii), with $Q$ weak-star right-continuous and piecewise weak-star continuous,~\eqref{eq:integral} for bounded $P$ is equivalent to weak-star continuity on each half-open interval with weak-star left limits at the resets and
\begin{align}
 \frac{\mathrm d^+}{\mathrm d s}\ip{P(s)}Z+\ip{P(s)}{(G_b+D(s))Z}
     &=-\ip{Q(s)}Z,&& Z\in D(G_b),\label{eq:diff}\\
 P(t_k^-)&=\J_k^*P(t_k)+R_k.\label{eq:jump}
\end{align}
In particular,~\eqref{eq:hybrid} is equivalent to the existence of a bounded nonnegative solution of these equations for $Q=R_k=\Ic$. The same criterion holds for bounded nonnegative $P$ and $Q=R_k=\Ic$ if one requires the stated continuity, left limits and scalar right derivatives on $D(G_b)$ and replaces~\eqref{eq:diff} by $\le$ on positive domain data and~\eqref{eq:jump} by $\ge$.
\end{proposition}
\begin{proof}
On a flow interval, $\norm{\U(s+h,s)Z-Z}_1$ is bounded by $\norm{\T_b(h)Z-Z}_1+Ch\norm Z_1$ for $0<h\le1$. Applying~\eqref{eq:integral} on that interval gives uniform continuity of the scalar pairings on each bounded flow interval. Their limits define a bounded functional. Letting $s\uparrow t_k$ in the identity ending at $t_k$ yields~\eqref{eq:jump}. For $Z\in D(G_b)$ the forward difference quotient of the flow at $s$ converges in trace norm to $(G_b+D(s))Z$ by~\eqref{eq:perturb}. Pairing with $P(s+h)$ and passing to the limit proves~\eqref{eq:diff}.

Conversely, since $D(G_b)$ is invariant under $\T_b$, we can evaluate the differential condition along $r\mapsto\T_b(r-s)Z$ for $Z\in D(G_b)$ on a flow interval. The product rule follows by norm differentiability of this orbit and weak-star continuity and boundedness of $P$. The right derivative of the pairing is bounded above by
$-\ip{Q(r)+D(r)^*P(r)}{\T_b(r-s)Z}$ in the inequality case for $Z\ge0$. To integrate this right-continuous upper bound, we subtract its primitive and the function $r\mapsto\varepsilon(r-s)$, $\varepsilon>0$, from the pairing. The resulting continuous function has a negative right derivative on $[s,t)$ and can therefore attain its minimum on $[s,t]$ only at $t$. Letting $\varepsilon$ tend to zero and approximating any $Z\ge0$ by positive elements of $D(G_b)$ using the resolvent yields
\[
 P(s)\ge \T_b(t-s)^*P(t)+\int_s^t\T_b(r-s)^*
           (Q(r)+D(r)^*P(r))\dd r .
\]
In the equality case the same calculation gives equality on all data. We now use the inequality to obtain a lower bound on $P(r)$ in the integrand. Since $D$ and $\T_b$ are positive, this substitution preserves the inequality and can be repeated. On a compact interval the remainder is bounded by a constant times $C^n(t-s)^n/n!$. The resulting ordered integrals are the adjoints of the Picard series for~\eqref{eq:perturb}, with terminal and running weights. Hence, one recovers the flow identity or inequality. Taking the left limits at the impulse times and summing over the successive flow intervals yields the result by~\eqref{eq:jump}. The stability conclusions now follow from~\cref{th:hybrid}.
\end{proof}

\begin{remark}[The fixed-domain assumption]
Let us explain how the iteration in the proof of~\cref{prop:diff} recovers the transition operator of the perturbed system. After the scalar shift making $D$ positive, fix a terminal time $t$ in one flow interval and define
\begin{align*}
 L(s)&=\T_b(t-s)^*P(t)+\int_s^t\T_b(r-s)^*Q(r)\dd r,\\
 (\mathcal V F)(s)&=\int_s^t\T_b(r-s)^*D(r)^*F(r)\dd r .
\end{align*}
Each integral exists by duality. In fact, $r\mapsto D(r)\T_b(r-s)Z$ is strongly measurable and has bounded norm on the interval. Its pairing with the bounded weak-star measurable $F(r)$ is measurable by approximation by simple functions. The inequality $P\ge L+\mathcal V P$ implies
\[
 P\ge\sum_{j=0}^{k-1}\mathcal V^j L+\mathcal V^kP,
\]
where
\[
 \norm{(\mathcal V^k P)(s)}
 \le\sup_{s\le r\le t}\norm{P(r)}
 \frac{\left((t-s)\sup_{0\le u\le t-s}\norm{\T_b(u)}
                    \sup_{s\le r\le t}\norm{D(r)}\right)^k}{k!}.
\]
The latter estimate follows by induction. Expanding one more term in the terminal part inserts the factor $D(r)$ between $\T_b(t-r)$ and $\T_b(r-s)$. In the running part the same insertion takes place before the integration time of $Q$. Fubini's theorem applies on each ordered simplex by the displayed estimate. This identifies the two sums in the limit with $\U(t,s)^*P(t)$ and $\int_s^t\U(r,s)^*Q(r)\dd r$, respectively.

The reason for testing the differential inequality along $\T_b(r-s)Z$ is that this orbit remains in $D(G_b)$ for $Z\in D(G_b)$. A bounded strongly continuous perturbation need not map that domain into itself. In particular, a formal differentiation along the perturbed trajectory would require an additional argument. A different difficulty arises when a point delay enters the diffusion with a time-dependent coefficient. Even if the delay is constant, the corresponding perturbation of the covariance generator need not be bounded on the space of trace-class operators.
\end{remark}

\Needspace{13\baselineskip}\subsection{Spectral and resolvent conditions in the autonomous case}
For positive semigroups on noncommutative $L^1$ spaces, equality of the spectral and growth bounds is established in~\cite[Theorem~3.1]{PSS19}. For stability criteria in terms of resolvent positivity on ordered Banach spaces, see~\cite{GM}. We give a direct argument on $\X$ which also applies to an arbitrary positive semigroup on the real self-adjoint space.
\begin{theorem}\label{th:semi}
Let $\T$ be an autonomous covariance system with generator $\G$. Then $\omega_0=s(\G)$ and the following statements are equivalent.
\begin{enumerate}
\item $\T$ is exponentially stable.
\item $s(\G)<0$.
\item $0\in\rho(\G)$ and $(-\G)^{-1}$ is positive.
\end{enumerate}
\end{theorem}
\begin{proof}
The Laplace resolvent formula gives $s(\G)\le\omega_0$. Hence, (i) implies (ii). Assuming (ii), take $a>\max(0,\omega_0)$. The positivity of $\T$ implies that $R(a,\G)$ is positive. We show that this property holds on the entire interval $[0,a]$. Indeed,
\[
\begin{aligned}
 &R(u-d,\G)=\sum_{k\ge0}d^k R(u,\G)^{k+1}
 &&\text{if }0\le d\norm{R(u,\G)}<1 .
 \end{aligned}
\]
The resolvent is bounded on $[0,a]$, so finitely many steps suffice. This proves (iii). For $B=(-\G)^{-1}\ge0$ and $Z\ge0$, integration of the semigroup gives
\[
 0\le\int_0^t\T(u)Z\dd u=BZ-B\T(t)Z\le BZ .
\]
Pairing with $\Ic$ gives the integral bound of~\cref{cor:aut}(iii) for $Z\ge0$ with $b=\norm B$. For arbitrary $Z$, the same estimate follows by considering $Z^+$ and $Z^-$ separately and using~\eqref{eq:base}. This proves (i) by~\cref{cor:aut}. Finally, for every real $c>s(\G)$ the generator $\G-cI_{\X}$ of $e^{-ct}\T(t)$ has negative spectral bound. Hence, $\omega_0-c<0$ by the equivalence just proved. Together with $s(\G)\le\omega_0$ this gives equality, also when the spectrum is empty.
\end{proof}

By additivity of the trace norm on the positive cone, the norm of the integral equals the integral of the norm. This argument does not apply to the Hilbert--Schmidt norm. For instance, a rank-$m$ orthogonal projection divided by $m$ has trace one and Hilbert--Schmidt norm $m^{-1/2}$.

\subsection{Lyapunov equations and inequalities in the autonomous case}
For a deterministic $C_0$-semigroup $S$ on $H$, the Lyapunov characterization of exponential stability involves a bounded nonnegative operator on $H$, see~\cite{Datko1970} and~\cite[Theorem~5.1.3]{Curtain95}. Indeed, taking $\T(t)Z=S(t)ZS(t)^*$ and $Q=I_H$ in~\eqref{eq:identity} and testing on $xx^*$ gives
\[
 \ip{PS(t)x}{S(t)x}-\ip{Px}x=-\int_0^t\norm{S(u)x}^2\dd u .
\]
For a stochastic realization, the left-hand side involves the expected quadratic form at time $t$ and the integral involves the expected squared norm. The following result is formulated directly on the domain of the covariance generator.

\begin{corollary}\label{th:dual}
Let $\T$ be an autonomous covariance system with generator $\G$. The following statements are equivalent.
\begin{enumerate}
\item $\T$ is exponentially stable.
\item For every $Q\in\X^*$ with $Q\ge q\Ic$ for some $q>0$ there exists $P\in\X^*$, $P\ge0$, such that
\begin{equation}\label{eq:weak}
\begin{aligned}
 &\ip P{\G Z}=-\ip QZ,&& Z\in D(\G).
 \end{aligned}
\end{equation}
\item There exist $P\in\X^*$, $P\ge0$, and $q>0$ such that
$\ip P{\G Z}\le-q\norm Z_1$ for all $Z\in D(\G)\cap\X_+$.
\end{enumerate}
In the stable case the solution of~\eqref{eq:weak} is unique and is given by $P=(-\G)^{-*}Q$, where $(-\G)^{-*}$ denotes the adjoint of $(-\G)^{-1}$.
\end{corollary}
\begin{proof}
Applying~\cref{prop:diff} with $G_b=\G$, $D=0$, no impulses and constant $P$ and $Q$ gives the equivalence of~\eqref{eq:identity} and~\eqref{eq:weak}. Hence, (i) implies (ii) by~\cref{cor:aut}. Since $-\G$ is invertible by~\cref{th:semi}, testing~\eqref{eq:weak} at $Z=(-\G)^{-1}Y$ for arbitrary $Y\in\X$ gives both uniqueness and the expression for $P$. Taking $Q=\Ic$ gives (iii). Conversely, we apply the inequality part of~\cref{prop:diff} to the constant function $P/q$ to obtain (i).
\end{proof}

For the same $P$ and $q$, the inequality in (iii) is equivalent to~\eqref{eq:mildineq}. Indeed, the argument of~\cref{prop:diff} gives the integral inequality on testing along $\T(t)Z$. Conversely, pair~\eqref{eq:mildineq} with $Z\in D(\G)\cap\X_+$, divide by $t$ and let $t\downarrow0$.

Equation~\eqref{eq:weak} is equivalent to $P\in D(\G^*)$ and $\G^*P=-Q$ for the Banach adjoint. The inequality alone need not place $P$ in $D(\G^*)$. To see this, take a single mode on $\ell^2$ with free evolution $S(t)e_k=e^{-kt}e_k$, $k\ge1$, and $\T(t)Z=S(t)ZS(t)^*$. For $Z\ge0$, $\tr(\T(t)Z)\le e^{-2t}\tr Z$. Differentiation for $Z\in D(\G)\cap\X_+$ gives (iii) with $P=I_{\ell^2}$ and $q=2$. However, $\ip{I_{\ell^2}}{\G(e_ke_k^*)}=-2k$ and $\norm{e_ke_k^*}_1=1$. Moreover, $\norm{\T(t)^*I_{\ell^2}-I_{\ell^2}}=1$ for every $t>0$, so strong continuity need not pass to the adjoint.

The noncoercivity of the solution of a Lyapunov equation does not preclude the existence of a coercive solution of a Lyapunov inequality. For instance, assume that there exists $\gamma\in\R$ such that
\[
\begin{aligned}
 &\norm{\T(t)}\le e^{\gamma t},&& t\ge0 .
 \end{aligned}
\]
Testing on positive domain elements and differentiating at zero yields $\ip{\Ic}{\G Z}\le\gamma\norm Z_1$. If $\T$ is exponentially stable and $P$ denotes the solution of~\eqref{eq:weak} for $Q=\Ic$, then, for any $\delta>0$ with $\delta\gamma<1$,
\[
\begin{aligned}
 &P+\delta\Ic\ge\delta\Ic,&&
 \ip{P+\delta\Ic}{\G Z}\le-(1-\delta\gamma)\norm Z_1,&& Z\in D(\G)\cap\X_+ .
 \end{aligned}
\]
It is essential to this construction that the multiplicative constant in the short-time estimate be equal to one. A bound $M e^{\gamma t}$ with $M>1$ would yield an unbounded upper estimate after division by $t$ at zero. This distinction also occurs for impulsive systems~\cite{BFP}.

\subsection{Constant dwell-time}\label{sec:constant}

Let the impulses occur at $t_k=kT$, $k\ge1$, for some $T>0$. Assume that the flow is described by the positive $C_0$-semigroup $\T$ with generator $\G$, and the jump operator $\J$ is bounded, positive and independent of the impulse index. In this case, the results in~\cite{BFP} can be related to a discrete-time Lyapunov equation for the covariance system. To see this, observe that
\[
\begin{aligned}
 &Z((k+1)T)=\J\T(T)Z(kT),&& k\ge0,
 \end{aligned}
\]
where $Z(0)$ is the initial condition and $Z(kT)$ is the value immediately after the impulse for $k\ge1$. In the following result, $r$ denotes the time elapsed since the last impulse. Hence, $P(0)$ and $P(T)$ are associated with the values of the state immediately after and immediately before an impulse, respectively. The periodicity of the Lyapunov functional does not require these two operators to coincide since the state is reset at the impulse times.

\Needspace{7\baselineskip}\begin{theorem}\label{th:constant}
Let $\mathcal M=\J\T(T)$. The following statements are equivalent.
\begin{enumerate}
\item The impulsive covariance system satisfies~\eqref{eq:hybrid}.
\item We have $r(\mathcal M)<1$.
\item There exists a bounded $X\in\X^*$, $X\ge0$, such that
\begin{equation}\label{eq:stein}
 \T(T)^*\J^*X-X\le-\Ic.
\end{equation}
\item For every $Q,R\in\X^*$ such that $Q,R\ge q\Ic$ for some $q>0$, there exists a unique weak-star continuous solution $P:[0,T]\to\X^*$ of
\begin{equation}\label{eq:timer}
 \begin{aligned}
 \frac{\mathrm d^+}{\mathrm d r}\ip{P(r)}Z+\ip{P(r)}{\G Z}
 &=-\ip QZ,&& Z\in D(\G),&& 0\le r<T,\\
 \J^*P(0)-P(T)&=-R,
 \end{aligned}
\end{equation}
and $P(r)\ge0$ for all $r\in[0,T]$.
\item There exist a weak-star continuous $P:[0,T]\to\X^*$, $P(r)\ge0$, and an $\varepsilon>0$ such that
\begin{equation}\label{eq:timerineq}
 \begin{aligned}
 \frac{\mathrm d^+}{\mathrm d r}\ip{P(r)}Z+\ip{P(r)}{\G Z}
 &\le-\varepsilon\norm Z_1,&& Z\in D(\G), Z\ge0,&& 0\le r<T,\\
 \J^*P(0)-P(T)&\le-\varepsilon\Ic.
 \end{aligned}
\end{equation}
The scalar right derivatives in the first inequality are required to exist.
\end{enumerate}
\end{theorem}
\begin{proof}
The equivalence of (i) and (ii) follows from~\cref{cor:period}. When (ii) holds, the series $X=\sum_{k\ge0}(\mathcal M^*)^k\Ic$ converges in norm and gives the unique solution of~\eqref{eq:stein} with equality. Conversely, (iii) implies that $X\ge\Ic$ and
\[
 0\le\mathcal M^*X\le X-\Ic\le(1-\norm X^{-1})X.
\]
Iteration and~\eqref{eq:norm} yield (ii).

Assume now that (i) holds. By~\cref{th:hybrid,cor:period,prop:diff}, the solution for the constant weights $Q$ and $R$ is periodic and satisfies~\eqref{eq:timer} on restricting it to one period, with $P(T)$ equal to the left limit at the first impulse. Conversely, any solution on $[0,T]$ extends by repetition of its restriction to $[0,T)$ to a solution of~\eqref{eq:integral}. This extension is bounded by the uniform boundedness principle. Uniqueness follows from~\cref{th:hybrid}. Hence, (iv) holds. Taking $Q=R=\Ic$ yields (v) by~\eqref{eq:base}. Finally, in (v) the right derivatives exist on the entire domain. Indeed, for $Z\in D(\G)$ take $\lambda>\omega_0$ and write $Y=(\lambda I_{\X}-\G)Z=Y^+-Y^-$. By positivity of the resolvent, $Z=R(\lambda,\G)Y^+-R(\lambda,\G)Y^-$ is a difference of two positive domain elements. The assertion follows by linearity. Repeating $P/\varepsilon$ as above and applying the inequality part of~\cref{prop:diff} with $G_b=\G$ and $D=0$ yields (i).
\end{proof}

It is interesting to compare the discrete-time Lyapunov inequality in (iii) with the differential Lyapunov equation in (iv). Integrating~\eqref{eq:timer} along the flow yields
\[
 P(0)-\mathcal M^*P(0)
 =\int_0^T\T(r)^*Q\dd r+\T(T)^*R .
\]
The right-hand side need not be coercive. For instance, for the left translation with zero extension on $L^2(0,1)$, $T=1$ and $Q=R=I_{L^2(0,1)}$, its quadratic form at $x$ is $\int_0^1 s|x(s)|^2\dd s$. In contrast, any solution of~\eqref{eq:stein} in (iii) is coercive. The advantage of~\eqref{eq:timerineq} is that it can be checked without computing $\T(T)$.

\subsection{Sampled-data systems}
Let us consider a stochastic system with state $w\in H$ and input $u$ held constant between two consecutive sampling instants. Suppose that the flow on the augmented space of pairs $(w,u)$ defines a covariance semigroup. For a bounded measurement operator $C$ and a bounded gain $K$, the update $u(kT)=KCw(kT)$ corresponds to the reset
\[
\begin{aligned}
 &D=\begin{bmatrix}I_H&0\\KC&0\end{bmatrix},&& \J Z=DZD^*,&& \J^*P=D^*PD .
 \end{aligned}
\]
Hence,~\cref{th:constant} applies to the augmented system. A dynamic controller can be treated by including its continuous state in $w$. In Section~\ref{sec:sampled}, the continuous state of the controller is the correction to the fraction of incoming data allocated to one class and $u$ is its commanded rate of change.

\section{Stability of stochastic evolution and delay equations}\label{sec:lift}

The objective of this section is to express the conditions of Sections~\ref{sec:trans} and~\ref{sec:gen} in terms of the operators of the stochastic system. Consider, for instance, a system in which the diffusion depends on $x(t-h)$ for some $h>0$. The difficulty here is that point evaluation is unbounded on the space of square integrable histories. However, the integral of $|x(t-h)|^2$ over $[0,h]$ is precisely the squared norm of the initial history. We shall use this property to verify an admissibility condition which also applies to point measurements of solutions of partial differential equations.

We first show how to test the generator inequalities on vectors in the domain of the drift operator. We then derive a finite-dimensional stability test for a class of unbounded diffusion operators. Sections~\ref{sec:retarded} and~\ref{sec:neutral} apply these results to retarded and neutral equations, respectively. For the time-varying system of Section~\ref{sec:switch}, we shall work directly with the transition operators.

\subsection{Lyapunov conditions on the domain of the drift operator}
Let $A_i$ generate a $C_0$-semigroup $S_i$ on $H$. Let us define
\[
 (\T_0(t)Z)_i=S_i(t)Z_i S_i(t)^*.
\]
Let $\G_0$ denote the generator of $\T_0$. Positivity follows by congruence. Strong continuity on rank-one data follows from
$\norm{uu^*-vv^*}_1\le(\norm u+\norm v)\norm{u-v}$ and extends by density and local boundedness.

Recall that the graph norm of an operator $A$ is $\norm x+\norm{Ax}$ on $D(A)$. A linear subspace of its domain is a core if it is dense for this norm. To extend a Lyapunov inequality from a core to the whole domain, we shall need to approximate each positive element of the domain by positive elements of the core. Density in the graph norm alone does not guarantee this property.

\begin{lemma}[Positive approximation in graph norm]\label{lem:core}
The span $\mathcal D$ of $E_i(dd^*)$, $d\in D(A_i)$, is a core for $\G_0$, and
\[
 \G_0 E_i(dd^*)=E_i((A_id)d^*+d(A_id)^*).
\]
Every positive $Z\in D(\G_0)$ is a graph limit of finite sums of such positive rank-one tuples.
\end{lemma}
\begin{proof}
The formula follows by differentiation. Let $L_{ni}=nR(n,A_i)$ and $(F_n Z)_i=L_{ni}Z_i L_{ni}^*$. The $F_n$ commute with $\T_0$, are uniformly bounded for large $n$ and converge strongly to identity by rank-one approximation. Hence, $F_nZ\to Z$ in graph norm on $D(\G_0)$. For fixed $n$, replace each $Z_i$ inside $F_n$ by spectral truncations. The products $A_iL_{ni}$ are bounded. The displayed formula therefore gives convergence of the images under $\G_0$ in trace norm, and closedness identifies the limit. The truncations are positive when $Z$ is positive.
\end{proof}

In particular, suppose $\G=\G_0+\B$ on $D(\G_0)$ where $\B$ is graph bounded and the resulting operator generates a positive semigroup. Since $\B$ is continuous for the graph norm of $\G_0$, the same sequence also converges for the graph norm of $\G$. For the bounded example
\begin{equation}\label{eq:bounded}
 (\B Z)_i=\sum_{\ell=1}^m B_{\ell i}Z_iB_{\ell i}^*+\sum_j\lambda_{ji}Z_j ,
\end{equation}
$B_{\ell i}\in L(H)$ and $\Lambda=(\lambda_{ij})$ is a rate matrix with nonnegative off-diagonal entries and zero row sums. Bounded perturbation gives generation~\cite{EngelNagel2000}. Adding a sufficiently large positive multiple of the identity operator to $\B$ makes the perturbation positive. Positivity of the semigroup then follows by iteration of the variation of constants formula and rescaling. By~\cref{lem:core},~\eqref{eq:weak} reduces exactly to
\begin{equation}\label{eq:forms}
\begin{aligned}
 &2\ip{P_i d}{A_i d}+\sum_\ell\ip{P_iB_{\ell i}d}{B_{\ell i}d}
 +\sum_j\lambda_{ij}\ip{P_jd}d=-\ip{Q_i d}d,&& d\in D(A_i).
 \end{aligned}
\end{equation}
Replacing equality by $\le$ gives the corresponding test in~\cref{th:dual}(iii) for $Q=q\Ic$. The formulation as a quadratic form does not require the a priori inclusion $P_iD(A_i)\subset D(A_i^*)$.

\noindent\textbf{Bounded diffusion operators.}\quad For $\dd z=Az\dd t+\sum_\ell B_\ell z\dd W_\ell$ with bounded $B_\ell$ and independent scalar Brownian motions, mild solutions have the properties of~\cref{prop:lift}~\cite{DPZ}. The It\^o isometry, polarized and applied after testing against vectors of $H$, gives
\[
 \T(t)Z=\T_0(t)Z+
 \int_0^t\T_0(t-u)\sum_\ell B_\ell(\T(u)Z)B_\ell^*\dd u
\]
first on $xx^*$ and then by linearity and continuity. This identifies the generator of the one-mode lift with~\eqref{eq:bounded}. The next construction treats unbounded observations.

\subsection{Admissible observations and finite-dimensional inputs}\label{sec:obs}
Let $A$ generate $S$ on $H$, let $J:\R^p\to H$ be bounded and linear and let $C_\ell:D(A)\to\R^p$, $1\le\ell\le m$, be linear and bounded for the graph norm. Assume $L^2$-admissibility,
\begin{equation}\label{eq:admiss}
\begin{aligned}
 &\int_0^1\sum_\ell |C_\ell S(u)x|^2\dd u\le c\norm x^2,&& x\in D(A).
 \end{aligned}
\end{equation}

Condition~\eqref{eq:admiss} is the finite-time observation estimate of~\cite{Wei}, see also~\cite[Definition~4.3.1 and Proposition~4.3.2]{TucsnakWeiss09}. It only involves the trajectories of the deterministic system. In the stochastic case, we also need to give a meaning to the observation of the stochastic convolution. We shall use the fact that the range of $J$ is finite-dimensional both here and in the proof of~\eqref{eq:domain}.

The maps $x\mapsto C_\ell S(\cdot)x$ extend to $O_\ell:H\to L^2_{\rm loc}(\R_+;\R^p)$, bounded on each finite interval, by splitting into unit intervals. We write $O_\ell(u)x$ in expressions interpreted almost everywhere in $u$. This notation does not presume a bounded point evaluation. The shift identity $O_\ell(\cdot+s)x=O_\ell(\cdot)S(s)x$ follows by density. The matrices $H_\ell(u)=O_\ell(u)J$ are locally square integrable.

On a filtered probability space satisfying the usual conditions, let $(W_1,\ldots,W_m)$ be a standard Wiener process with respect to the given filtration. For a deterministic $x\in H$, define a solution from $x$ by
\begin{align}
 y_\ell(t)&=O_\ell(t)x+\sum_{k=1}^m\int_0^t H_\ell(t-u)y_k(u)\dd W_k(u),\label{eq:output}\\
 z(t)&=S(t)x+\sum_{k=1}^m\int_0^t S(t-u)Jy_k(u)\dd W_k(u).\label{eq:state}
\end{align}
The first identity is an equality of equivalence classes of predictable processes in $L^2(\Omega\times(0,T))$ for each $T<\infty$, with time measured by Lebesgue measure. The state identity holds in $L^2(\Omega;H)$ at each $t$. Uniqueness is understood in these spaces. For bounded $C_\ell$, applying $C_\ell$ to~\eqref{eq:state} gives $y_\ell=C_\ell z$. For an unbounded point observation,~\eqref{eq:output} defines the output as a function of time. Related admissibility methods for stochastic equations are discussed in~\cite{FH}.

An important point here is that the observation operators need not be bounded on $H$. As a consequence, the perturbation of the covariance generator induced by the diffusion need not be bounded either. The finite dimensionality of the input space will nevertheless allow us to show that the domain of the covariance generator is preserved.

\begin{theorem}[Realization and generator]\label{th:adm}
Under~\eqref{eq:admiss},~\eqref{eq:output}--\eqref{eq:state} have a unique solution with locally square-integrable outputs and a mean-square continuous state. The state defines a positive covariance $C_0$-semigroup on $\sone$. Let $\G$ denote its generator and let $\G_0$ denote the generator of $Z\mapsto S(t)ZS(t)^*$. Then,
\begin{equation}\label{eq:domain}
\begin{aligned}
 &D(\G)=D(\G_0),&& \G=\G_0+\B,&&
 \B(dd^*)=\sum_{\ell=1}^m(JC_\ell d)(JC_\ell d)^*,&& d\in D(A),
 \end{aligned}
\end{equation}
where $\B$ extends from the span in~\cref{lem:core} by graph continuity. Hence,~\eqref{eq:forms} with one mode and $B_\ell d=JC_\ell d$ gives necessary and sufficient Lyapunov tests.
\end{theorem}
\begin{proof}
\emph{Construction.} For any given $T<\infty$, we equip the space of square integrable predictable tuples with the norm whose square is given by
$\int_0^T e^{-\gamma t}\sum_k\E|y_k(t)|^2\dd t$.
The squared operator norm of the stochastic integral in~\eqref{eq:output} is at most
\[
\begin{aligned}
 &\int_0^T e^{-\gamma r} k(r)\dd r,&&
 k(r)=\sum_\ell\norm{H_\ell(r)}^2 .
 \end{aligned}
\]
Indeed, use the isometry, Tonelli and $r=t-u$. The output lies in predictable $L^2$ by approximation of the kernels by smooth functions in $L^2(0,T)$, for which the stochastic convolutions have continuous adapted versions by integration by parts. The bound tends to zero as $\gamma\to\infty$. Contraction and consistency on overlapping intervals give unique outputs with squared norm bounded by $c_T\norm x^2$ in unweighted $L^2$. Equation~\eqref{eq:state} gives a linear map with $\sup_{t\le T}\E\norm{z(t)}^2\le c'_T\norm x^2$. Strong continuity of $S$, the isometry and absolute continuity of the integral imply mean-square continuity.

\emph{Conditional restart.} Let us fix a deterministic time $s$ and split each stochastic integral at $s$. For the integral over $[0,s]$ in~\eqref{eq:output}, the shift identity gives
\[
 O_\ell(r)z(s)=O_\ell(r+s)x+
      \sum_k\int_0^s H_\ell(r+s-u)y_k(u)\dd W_k(u)
\]
in $L^2(\Omega\times(0,T))$. To see this, apply the bounded map $O_\ell:H\to L^2(0,T;\R^p)$ to~\eqref{eq:state} at $s$ and use the Hilbert-space isometry. In particular,
\[
 \int_0^s\int_0^T\norm{H_\ell(r+s-u)}^2\E|y_k(u)|^2\dd r\dd u
 \le\int_0^{T+s}\norm{H_\ell(v)}^2\dd v\int_0^s\E|y_k(u)|^2\dd u<\infty .
\]
This justifies stochastic Fubini without choosing a common pointwise representative of $O_\ell(r)$ on all of $H$. The past part of the state similarly becomes $S(r)z(s)$. Uniqueness with the shifted Brownian motions gives restart, first for simple random initial data and then by continuity. Now apply~\cref{prop:lift}.

\emph{Derivative on rank-one data.} For $d\in D(A)$ the free output is continuous at zero. Let $f(t)=\sum_k\E|y_k(t)|^2$. For sufficiently small $h>0$ the isometry gives
\[
 \int_0^h f(t)\dd t\le C_d h+
 \left(\int_0^h k(r)\dd r\right)\int_0^h f(t)\dd t .
\]
Hence, the left side is $O(h)$ and
$\int_0^h\sum_\ell\E|y_\ell(t)-C_\ell d|^2\dd t=o(h)$.
Since $S(r)J\to J$ in operator norm by finite dimensionality, the isometry in~\eqref{eq:state} yields
\[
 \frac{\T(h)(dd^*)-\T_0(h)(dd^*)}{h}
 =\frac1h\sum_k\int_0^h \E[w_{k,h}(u)w_{k,h}(u)^*]\dd u
  \longrightarrow \sum_k (JC_kd)(JC_kd)^* ,
\]
where $w_{k,h}(u)=S(h-u)Jy_k(u)$. Convergence in trace norm follows from the rank-one difference estimate and Cauchy--Schwarz in time and probability. This proves that $\mathcal D\subset D(\G)$ and identifies $\G-\G_0$ on $\mathcal D$.

\emph{Extension and domain equality.} For a rank-one initial condition, we define
\[
\begin{aligned}
 &f_{xx^*}(u)=\sum_\ell (JO_\ell(u)x)(JO_\ell(u)x)^*,&&
 K_\lambda Z=\int_0^\infty e^{-\lambda u}f_Z(u)\dd u .
 \end{aligned}
\]
The first formula extends linearly into weighted trace-norm $L^1$ for sufficiently large real $\lambda$. To verify that the extension is well defined, consider a finite relation $\sum_j a_jx_jx_j^*=0$. On the span of the $x_j$'s choose representatives of the outputs of a basis and extend them linearly. For almost every $u$, these representatives define linear maps on this finite-dimensional span. Taking congruences by each of these maps followed by $J$ and summing yields $\sum_j a_j f_{x_jx_j^*}(u)=0$ almost everywhere. No common exceptional set over all of $H$ is required. The integral of the weighted trace norm on $xx^*$ is at most
\[
 c\norm J^2\norm x^2\sum_{j\ge0}e^{-\lambda j}\norm{S(j)}^2 .
\]
Spectral decomposition and completion prove the assertion. Hence, $K_\lambda$ is positive, uniformly bounded for large $\lambda$ and strongly convergent to zero by dominated convergence for each fixed $Z$. Its range lies in $F=J\Sym^p J^*$, a fixed finite-dimensional space. The convergence need not be uniform on the unit ball of $\X$. However, for all sufficiently large $\lambda$, the images of this ball under $K_\lambda$ lie in a common bounded subset of $F$, on which the convergence is uniform. This explains why we consider the square of $K_\lambda$. Indeed,
\begin{equation}\label{eq:square}
 \norm{K_\lambda^2}\le \norm{K_\lambda|_F}\norm{K_\lambda}\longrightarrow0 .
\end{equation}

For $Z\in\mathcal D$, $f_Z(u)=\B\T_0(u)Z$ and $f'_Z=f_{\G_0Z}$ in local $L^1$. Indeed, the shift identity first gives $f_Z(\cdot+h)=f_{\T_0(h)Z}$ for rank-one $Z$ and then for all $Z$ by continuity in local $L^1$. Therefore, for $Z\in D(\G_0)$,
\[
\begin{aligned}
 &\frac{f_Z(\cdot+h)-f_Z}{h}
 =f_{(\T_0(h)Z-Z)/h}\longrightarrow f_{\G_0 Z}
 &&\text{in }L^1(0,T;\sone)
 \end{aligned}
\]
for every finite $T$. Testing against compactly supported smooth functions identifies the limit as the distributional derivative. Hence, $f_Z$ has a locally absolutely continuous representative. For $Z\in\mathcal D$, graph continuity of each $C_\ell$ gives continuity of the original expression down to zero. At zero the continuous representative has value $\B Z$. Integration by parts gives
\[
 K_\lambda(\lambda-\G_0)Z=\B Z .
\]
There is no boundary term at infinity since $e^{-\lambda u} f_Z$ and its derivative are integrable. For fixed sufficiently large $\lambda$, $K_\lambda(\lambda-\G_0)$ is bounded for the graph norm of $\G_0$. As all these operators agree on $\mathcal D$, they define the same unique graph-bounded extension by~\cref{lem:core}. For $Z\in D(\G_0)$ let $Z_n\in\mathcal D$ converge to $Z$ in the graph norm of $\G_0$. Then $\G Z_n=\G_0 Z_n+\B Z_n\to\G_0Z+\B Z$. Closedness of $\G$ gives $\G_0+\B\subset\G$. For large $\lambda$,~\eqref{eq:square} implies invertibility of $I_{\X}-K_\lambda$. Hence,
\[
 \lambda-\G_0-\B=(I_{\X}-K_\lambda)(\lambda-\G_0)
\]
is onto. For $Z\in D(\G)$, choose $Y\in D(\G_0)$ such that $(\lambda-\G_0-\B)Y=(\lambda-\G)Z$. By the inclusion just proved, $(\lambda-\G)(Y-Z)=0$. Taking $\lambda$ also larger than the growth bound of $\T$ yields $Y=Z$. Hence, the domains coincide. Positive graph approximation now gives the claimed inequality test.
\end{proof}

\begin{remark}[On the domain of the covariance generator]\label{rem:domain}
There are two distinct issues in the proof of~\cref{th:adm}. First, the differentiation on $dd^*$ does not require the existence of $y_\ell(0)$ for arbitrary initial data. In fact, for $d\in D(A)$,
\begin{align*}
 \int_0^h\sum_\ell\E|y_\ell(t)-C_\ell d|^2\dd t
 &\le 2\int_0^h\sum_\ell|C_\ell S(t)d-C_\ell d|^2\dd t\\
 &{}+2\int_0^h k(r)\dd r\int_0^h f(u)\dd u .
\end{align*}
The first term is $o(h)$ since $S(t)d\to d$ in graph norm. The second is $o(h)$ by local integrability of $k$ and the estimate on $f$. Hence, convergence in the time average suffices. Differentiating a stochastic trajectory in the state space would require quite different assumptions.

Second, convergence of $K_\lambda Z$ to zero for every $Z$ does not imply $\norm{K_\lambda}\to0$, even for scalar noise. To see this, consider the scalar delay equation
\begin{equation}\label{eq:first}
\begin{aligned}
 &\dd x(t)=-ax(t)\dd t+b x(t-h)\dd W(t),&& h>0,
 \end{aligned}
\end{equation}
with $a>0$ and $b\ne0$ on $H=\R\times L^2(-h,0)$ and $Jv=(v,0)$. For the deterministic drift and $x=(0,\varphi)$ the future current component is zero. Its delayed observation is $b\varphi(t-h)$ for $0<t<h$ and zero afterwards. Hence,
\[
 \norm{K_\lambda(xx^*)}_1=b^2\int_0^h e^{-\lambda t}|\varphi(t-h)|^2\dd t .
\]
For $\varphi=\epsilon^{-1/2}\ind_{(-h,-h+\epsilon)}$, the right-hand side tends to $b^2$ as $\epsilon\downarrow0$ for every fixed $\lambda>0$, whereas $\norm{xx^*}_1=1$. The use of $K_\lambda^2$ in~\eqref{eq:square} is therefore important. The range of the first factor is contained in the same finite-dimensional space for every $\lambda$, on which strong convergence is uniform on the unit ball.
\end{remark}

\subsubsection{A stability condition involving a finite-dimensional positive operator}

Let us now turn our attention to the stability analysis of~\eqref{eq:state}. As we shall see below, once the exponential stability of the deterministic system has been established, it is sufficient to compute the spectral radius of a positive linear map on $\Sym^p$. Note that the dimension $p$ of the observation space need not coincide with the number $m$ of scalar Wiener processes.

\begin{theorem}\label{th:gain}
Suppose that~\eqref{eq:admiss} holds. Then, the following statements are equivalent.
\begin{enumerate}
\item The system~\eqref{eq:output}--\eqref{eq:state} is exponentially stable in mean square.
\item The semigroup $S$ is exponentially stable and the positive linear map $\K:\Sym^p\to\Sym^p$ defined by
\begin{equation}\label{eq:gain}
 \K(Y)=\int_0^\infty\sum_{\ell=1}^m H_\ell(t)YH_\ell(t)^*\dd t
\end{equation}
satisfies $r(\K)<1$.
\item The semigroup $S$ is exponentially stable and there exists a matrix $Y\succ0$ such that $\K(Y)-Y\prec0$.
\end{enumerate}
\end{theorem}
\begin{proof}
Taking expectations in~\eqref{eq:state} yields $\E z(t)=S(t)x$. Hence, $\norm{S(t)x}^2\le\E\norm{z(t)}^2$ and the exponential mean-square stability of the stochastic system implies the exponential stability of $S$. Let us now assume that $S$ is exponentially stable. In this case, the series used to bound $K_\lambda$ in the proof of~\cref{th:adm} converges for $\lambda=0$. Let us define
\[
\begin{aligned}
 &\iota(Y)=JYJ^*,&&
 D(xx^*)=\int_0^\infty\sum_\ell (O_\ell(t)x)(O_\ell(t)x)^*\dd t .
 \end{aligned}
\]
The extension argument of~\cref{th:adm}, applied before multiplication by $J$ and $J^*$, gives a bounded positive map $D:\sone\to\Sym^p$. In particular, admissibility and exponential stability give $\sum_\ell\int_0^\infty\norm{H_\ell(t)}^2\dd t<\infty$ by testing on the finitely many columns of $J$. It follows that
\begin{equation}\label{eq:factorD}
\begin{aligned}
 &K_0=\iota D=\B(-\G_0)^{-1},&& \K=D\iota .
 \end{aligned}
\end{equation}
The equality involving $\B$ follows by integration by parts on the core and graph continuity, as in~\cref{th:adm}.

\emph{(ii) implies (i).}
Since $K_0^k=\iota\K^{k-1}D$ for $k\ge1$, the series $\sum_{k\ge0}K_0^k$ converges in operator norm. In particular,
\[
 (I_{\X}-K_0)^{-1}=I_{\X}+\iota(I_{\Sym^p}-\K)^{-1}D\ge0 .
\]
The factorization $-\G=(I_{\X}-K_0)(-\G_0)$ on $D(\G_0)$ yields
\begin{equation}\label{eq:invG}
 (-\G)^{-1}=(-\G_0)^{-1}\big[I_{\X}+\iota(I_{\Sym^p}-\K)^{-1}D\big]\ge0 .
\end{equation}
The conclusion follows from~\cref{th:semi,prop:lift}.

\emph{(i) implies (ii).}
Assume to the contrary that $r(\K)\ge1$. By the finite-dimensional Perron--Frobenius theorem for positive maps on a proper cone, there exists a nonzero $Y\ge0$ such that $\K(Y)=r(\K)Y$. The matrix $Y$ need not be positive definite. However, $\iota(Y)\ne0$ since otherwise $D\iota(Y)=0$. This observation dispenses with any injectivity assumption on $J$. Let
\[
 Z=(-\G_0)^{-1}\iota(Y).
\]
Then $0\ne Z\in D(\G)\cap\X_+$ and
\[
 \G Z=-\iota(Y)+\iota D\iota(Y)=(r(\K)-1)\iota(Y)\ge0 .
\]
Under (i), $(-\G)^{-1}$ is positive. Hence, $Z=-(-\G)^{-1}\G Z\le0$, a contradiction. In particular, equality in the spectral radius condition is excluded.

\emph{Equivalence of (ii) and (iii).}
If $r(\K)<1$, then $Y=\sum_{k\ge0}\K^k(I_p)$ satisfies (iii). Conversely, if (iii) holds, there exists an $\epsilon\in(0,1)$ such that $\K(Y)\le(1-\epsilon)Y$. For any $X\in\Sym^p$, one has $-cY\le X\le cY$ with $c=\norm{Y^{-1}}\norm X$. Applying $\K^k$ to these inequalities gives $\norm{\K^k}\le\norm{Y^{-1}}\norm Y(1-\epsilon)^k$, which proves the result.
\end{proof}

The equivalence of (i) and (ii) in~\cref{th:gain} can also be obtained from~\cite[Theorem~3.5]{Th09}. Indeed, assume that $S$ is exponentially stable. Then $s(\G_0)<0$. The cone $\X_+$ is normal and generating, and $\G_0$ and $\G$ are resolvent positive since they generate positive semigroups. By~\cref{lem:core,th:adm}, $\G=\G_0+\B$ on $D(\G_0)$ and $\B Z\ge0$ for all $Z\in D(\G_0)\cap\X_+$. Hence, $s(\G)$ has the same sign as
\[
 r\big(\B(-\G_0)^{-1}\big)-1=r(\iota D)-1=r(D\iota)-1=r(\K)-1,
\]
where we have used~\eqref{eq:factorD} and the fact that $\iota D$ and $D\iota$ have the same nonzero spectrum. The result then follows from~\cref{th:semi}. The identification of the domain in~\cref{th:adm} is essential to this argument.

The dimension of the space on which~\eqref{eq:gain} acts is $p(p+1)/2$. The computation of the functions $H_\ell$ and the stability analysis of $S$ may still involve infinite-dimensional systems. In the terminology of~\cite{Wil,FB}, the matrices $H_\ell$ are the impulse responses from the input to the observations entering the multiplicative noise. In the input-output formulation of~\cite{FB}, stability is expressed in terms of uniform bounds on the variances of the signals in the loop in response to an external excitation. In~\cref{th:gain}, the external excitation is zero and exponential decay is required for every initial state. The factorization~\eqref{eq:factorD} relates the corresponding matrix condition to the resolvent of the covariance generator on the full state space. In particular, the initial condition need not belong to the range of $J$.
A condition on the exponential decay rate can also be obtained by applying~\cref{th:gain} to the exponentially weighted state.
\begin{corollary}\label{cor:rate}
Let $\beta\ge0$. There exist $M\ge1$ and $\epsilon>0$ such that
$\E\norm{z(t)}^2\le M e^{-(\beta+\epsilon)t}\norm x^2$ for all $x,t$ if and only if $e^{\beta t/2}S(t)$ is exponentially stable and the map obtained by multiplying the integrand in~\eqref{eq:gain} by $e^{\beta t}$ has spectral radius less than one.
\end{corollary}
\begin{proof}
Multiplying the state and all the outputs by $e^{\beta t/2}$ yields a system with semigroup $e^{\beta t/2}S(t)$ and impulse responses $e^{\beta t/2}H_\ell(t)$. Admissibility on $[0,1]$ is preserved. The result follows from~\cref{th:gain}.
\end{proof}

\subsubsection{Computation of the Lyapunov operator}
The same reduction can be used to compute a quadratic cost. This is of particular interest for time-delay systems since the computation only requires the deterministic trajectories and the solution of a linear matrix equation.

\begin{corollary}\label{cor:compute}
Suppose that~\eqref{eq:admiss} holds and that the system~\eqref{eq:output}--\eqref{eq:state} is exponentially stable in mean square, as in~\cref{th:gain}(i). For any bounded self-adjoint $Q$ on $H$, define
\[
 P_d=\int_0^\infty S(t)^*QS(t)\dd t .
\]
Then, $Y=J^*PJ$ is the unique symmetric solution of
\begin{equation}\label{eq:smallP}
 Y=J^*P_dJ+\int_0^\infty\sum_\ell H_\ell(t)^*YH_\ell(t)\dd t,
\end{equation}
where $P$ is the solution of~\eqref{eq:weak}. Moreover,
\begin{equation}\label{eq:Pdet}
 \ip{Px}x=\ip{P_dx}x+
 \int_0^\infty\sum_\ell (O_\ell(t)x)^*Y(O_\ell(t)x)\dd t .
\end{equation}
\end{corollary}
\begin{proof}
The duality on $\Sym^p$ is the trace pairing. Taking adjoints in~\eqref{eq:invG} gives
$P=P_d+D^*(I_{\Sym^p}-\K^*)^{-1}J^*P_dJ$. Since $r(\K^*)=r(\K)<1$, $Y=(I_{\Sym^p}-\K^*)^{-1}J^*P_dJ$ is the unique solution of~\eqref{eq:smallP}. Multiplying $P=P_d+D^*Y$ by $J^*$ and $J$ yields $J^*PJ=J^*P_dJ+\K^*Y=Y$. Evaluating on $xx^*$ gives~\eqref{eq:Pdet}.
\end{proof}

\subsection{Markovian switching with and without state resets}\label{sec:markov}
Assume that, for each fixed mode $i$, the covariance system is described by a semigroup $\T_i$ with generator $\G_i$. We first assume that all modes have the same state space and that switching leaves the state unchanged. Let the switching signal be a homogeneous finite-state Markov chain with rates $\lambda_{ij}$, independent of the driving Wiener processes. The following construction can also be performed directly on the covariance space by conditioning on the ordered switching times. In a stochastic realization, we assume that the states can be restarted measurably for those times, for instance for mild solutions with bounded diffusion operators. Conditioning on the last switch gives, with $V_i(t)=e^{\lambda_{ii}t}\T_i(t)$,
\[
 Z_i(t)=V_i(t)Z_i(0)+\int_0^t V_i(t-u)\sum_{j\ne i}\lambda_{ji}Z_j(u)\dd u .
\]
Indeed, the term without a switch is the survival-weighted evolution. Each transition into $i$ at $u$ contributes its rate times the incoming moment followed by survival through $t$. Iterating on the ordered switch times is absolutely convergent on compact intervals by the factorial bound on the simplex volumes and local boundedness of the finitely many semigroups. The covariance generator is therefore
\[
\begin{aligned}
 &(\G Z)_i=\G_i Z_i+\sum_j\lambda_{ji}Z_j,&& D(\G)=\prod_i D(\G_i).
 \end{aligned}
\]
In particular, the order of the indices in the rate term is reversed when passing to the Lyapunov equation. Indeed,
\[
 \sum_i\tr\left(P_i\sum_j\lambda_{ji}Z_j\right)
 =\sum_j\tr\left(\left(\sum_i\lambda_{ji}P_i\right)Z_j\right).
\]
Since $\sum_i\lambda_{ji}=0$, the switching term makes no direct contribution to the derivative of the sum of the traces when the state is preserved at the switches. This is also a way of checking the use of probability-weighted moments in the forward equation~\cite{DMS,BD}. The switching term is bounded. For the realizations above,~\eqref{eq:forms} is exact even if the state domains differ by mode. The random switches of the chain enter this generator.

A change of mode may also result in a jump of the state. Suppose that a transition from $j$ to $i$ resets the state from $x$ to $D_{ij}x$, where $D_{ij}\in L(H)$. Under the same restart assumption, the incoming term $\lambda_{ji}Z_j(u)$ in the last-switch formula is then replaced by $\lambda_{ji}D_{ij}Z_j(u)D_{ij}^*$. Hence,
\[
\begin{aligned}
 &(\G Z)_i=\G_i Z_i+\lambda_{ii}Z_i+
       \sum_{j\ne i}\lambda_{ji}D_{ij} Z_jD_{ij}^*,
 && D(\G)=\prod_i D(\G_i).
 \end{aligned}
\]
Indeed, the incoming terms still define a bounded positive perturbation of the diagonal generator. Pairing with $P$ shows that the switching contribution in mode $j$ to the dual equation is $\sum_{i\ne j}\lambda_{ji}(D_{ij}^*P_iD_{ij}-P_j)$. For a retarded equation, one may reset the current value of the state while leaving its history unchanged, as in Section~\ref{sec:imp}.

\subsection{Stochastic partial differential equations}\label{sec:spdes}

The choice of a stability criterion depends on which trajectories we can compute. When the stochastic solution can be computed,~\cref{prop:lift} gives the norm of the covariance evolution directly. When only the deterministic response is available,~\cref{th:gain} can be used provided that the diffusion satisfies the hypotheses of~\cref{th:adm}. We shall illustrate both cases and explain why point observations of a temperature profile and of a history can be treated in much the same way.

\subsubsection{A reaction--diffusion equation with multiplicative noise}

Let us consider a rod of unit length with homogeneous Dirichlet boundary conditions and a spatially uniform fluctuation of the reaction coefficient,
\begin{equation}\label{eq:rod}
\begin{aligned}
 &\dd u(t,\xi)=\left(\nu u_{\xi\xi}(t,\xi)+a u(t,\xi)\right)\dd t+
                 \sigma u(t,\xi)\dd W(t),&& 0<\xi<1 ,
 \end{aligned}
\end{equation}
where $\nu>0$, $a,\sigma\in\R$ and $W$ is a scalar Wiener process. The state space is $H=L^2(0,1)$ and the domain of the drift operator is $H^2(0,1)\cap H^1_0(0,1)$. Let $e_k(\xi)=\sqrt2\sin(k\pi\xi)$ and $\lambda_k=\nu\pi^2k^2-a$. The coefficient of the solution along $e_k$ is given by
\[
 u_k(t)=u_k(0)\exp\left[-(\lambda_k+\sigma^2/2)t+\sigma W(t)\right].
\]
The same Wiener process acts on all the modes. In particular, applying the It\^o product rule to $u_j u_k$ yields
\[
 (\T(t)Z)_{jk}=e^{-(\lambda_j+\lambda_k-\sigma^2)t}Z_{jk}.
\]
In terms of the second-order moment kernel $K(t,\xi,\eta)$, this is the solution of
\[
 K_t=\nu(K_{\xi\xi}+K_{\eta\eta})+(2a+\sigma^2)K
\]
with homogeneous Dirichlet conditions on the square. The identity follows first for finite Fourier sums and then in the mild sense by approximation. See also~\cite{LLS,KLL} for deterministic equations for second-order moments.

For stability purposes, one can dispense with the computation of this kernel. Indeed, for an initial condition $x\in H$,
\[
 \E\norm{u(t)}^2=\sum_{k\ge1}e^{-(2\lambda_k-\sigma^2)t}|\ip x{e_k}|^2 .
\]
The upper bound obtained by replacing $\lambda_k$ by $\lambda_1$ is attained for $x=e_1$. Hence, by~\eqref{eq:exactnorm},
\[
 \norm{\T(t)}=e^{-(2\lambda_1-\sigma^2)t}.
\]
It follows that the mean decays exponentially for $a<\nu\pi^2$ whereas exponential mean-square stability holds if and only if $a<\nu\pi^2-\sigma^2/2$. At equality the second-order moment of the first mode is constant.

Assume that the latter inequality holds. For $Q=I_H$, integrating the preceding expression gives the unique solution of~\eqref{eq:weak},
\[
 Pe_k=\frac{1}{2\lambda_k-\sigma^2}e_k .
\]
This operator is positive definite and compact. On the other hand, the choice $P=I_H$ in the Lyapunov \emph{inequality} gives, by integration by parts,
\[
 2\ip{x}{(\nu\Delta_D+aI_H)x}+\sigma^2\norm x^2
 =-2\nu\norm{x'}^2+(2a+\sigma^2)\norm x^2
 \le -(2\lambda_1-\sigma^2)\norm x^2 .
\]
Hence, the Lyapunov inequality with a coercive solution gives the exact stability boundary even though the solution of the Lyapunov equation for the identity weight fails to be coercive.

\subsubsection{Transport noise and the domain of the covariance generator}

Let us now consider the following It\^o equation on the circle of length $2\pi$,
\begin{equation}\label{eq:grad}
\begin{aligned}
 &\dd u=(\nu u_{\xi\xi}-a u)\dd t+\sigma u_\xi\dd W,&& a,\nu>0.
 \end{aligned}
\end{equation}
Here the noise acts through an unbounded operator with infinite-dimensional range when $\sigma\ne0$. For results on stochastic parabolicity, see e.g.~\cite{BV12}. The question of interest here is whether the covariance semigroup exists on the trace class over $H=L^2(0,2\pi)$ and whether its generator has the domain of the deterministic covariance generator.

For a trigonometric polynomial, solving the scalar equations for the Fourier coefficients yields
\[
\begin{aligned}
 &\widehat u_k(t)=\exp\left[-\left(a+(\nu-\sigma^2/2)k^2\right)t
                   +\mathrm i\sigma kW(t)\right]\widehat u_k(0),&& k\in\mathbb Z .
 \end{aligned}
\]
The conjugate coefficients are paired to obtain a real solution. For $2\nu\ge\sigma^2$ this gives
\[
 u(t,\xi)=e^{-at}\left(e^{(\nu-\sigma^2/2)t\partial_{\xi\xi}}u(0,\cdot)\right)(\xi+\sigma W(t)).
\]
In particular, the truncations converge in mean square, translations are isometries, and the independence of the increments gives the restart property. By dominated convergence at zero and~\cref{prop:lift}, the covariance semigroup is strongly continuous. Its norm is $e^{-2at}$, with equality attained on constants. For $2\nu<\sigma^2$, the expected squared norm from a unit vector of frequency $k$ is unbounded in $k$ for every $t>0$. Hence, no bounded second-moment evolution on this space can agree with the solutions for trigonometric polynomials.

In order to compare the two generators, let us consider the limiting case $2\nu=\sigma^2$. The solution is then a damped random translation. For $L^2$ initial data, this representation follows by passing to the limit in the Fourier series or by testing against smooth periodic functions. For $k\ge1$, let $\Pi_k$ be the orthogonal projection onto the span of $\sin(k\xi)$ and $\cos(k\xi)$. Since each of these planes is invariant under translation,
\[
\begin{aligned}
 &Z=\sum_{k\ge1} k^{-2}\Pi_k\in\sone,&&
 \T(t)Z=e^{-2at}Z,&&
 \T_0(t)Z=\sum_{k\ge1} k^{-2}e^{-2(a+\nu k^2)t}\Pi_k .
 \end{aligned}
\]
Therefore, $Z\in D(\G)$ and $\G Z=-2aZ$. If $Z$ were in $D(\G_0)$, the diagonal entries of $\G_0 Z$ on these planes would be $-2(a+\nu k^2)/k^2$, which are not absolutely summable. Hence, the domain identity in~\eqref{eq:domain} cannot be inferred solely from the existence and exponential stability of the covariance semigroup.

Finally, the Lyapunov operator for $Q=I_H$ has Fourier multipliers $[2a+(2\nu-\sigma^2)k^2]^{-1}$. It is compact for $2\nu>\sigma^2$ and equal to $I_H/(2a)$ at equality, although the covariance semigroup has the same norm in both cases.

\subsubsection{A heat equation with point measurements}\label{sec:sensor}

Let $A=\nu\Delta_D-aI_H$ on $H=L^2(0,1)$, with $\nu>0$ and $a\ge0$. Let $\mu_k=\nu\pi^2k^2+a$ and let $S$ denote the heat semigroup. Consider
\begin{equation}\label{eq:sens}
\begin{aligned}
 &\dd u=Au\dd t+\sum_{\ell=1}^m \sigma_\ell g_\ell u(t,\xi_\ell)\dd W_\ell,
 && 0<\xi_\ell<1 ,
 \end{aligned}
\end{equation}
where the $W_\ell$ are independent and $g_\ell\in L^2(0,1)$. The intensity of the random heat source with spatial profile $g_\ell$ depends on the temperature measured at $\xi_\ell$. Let $Jv=\sum_\ell g_\ell v_\ell$ and $C_\ell x=\sigma_\ell x(\xi_\ell)f_\ell$ where $f_\ell$ is the $\ell$-th coordinate vector of $\R^m$. Point evaluation is graph bounded on $D(A)$ by the Sobolev embedding. Moreover,
\[
 \int_0^\infty |(S(t)x)(\xi_\ell)|^2\dd t
 \le 2\norm x^2\sum_{k\ge1}\int_0^\infty e^{-2\mu_k t}\dd t
 =\norm x^2\sum_{k\ge1}\mu_k^{-1}<\infty .
\]
Hence, the assumptions of~\cref{th:adm} are satisfied. In particular,~\eqref{eq:output} defines the measurements in~\eqref{eq:sens} as locally square integrable functions of time even when the initial temperature has no prescribed value at any of the sensors.

\begin{proposition}\label{prop:heat}
System~\eqref{eq:sens} is exponentially stable in mean square if and only if the nonnegative matrix $D$ with entries
\[
 D_{\ell j}=\sigma_\ell^2\int_0^\infty |(S(t)g_j)(\xi_\ell)|^2\dd t
\]
is Schur stable.
\end{proposition}
\begin{proof}
The only possibly nonzero row of $H_\ell(t)=C_\ell S(t)J$ is its $\ell$-th row. Hence, $\K$ in~\eqref{eq:gain} takes values in the diagonal matrices. Its restriction to these matrices satisfies $\K(\diag(v))=\diag(Dv)$. Relative to the decomposition into diagonal matrices and matrices with zero diagonal, $\K$ is block upper triangular with diagonal blocks $D$ and zero. The result follows from~\cref{th:gain}.
\end{proof}

For a single measurement and $g_1=e_k$, the condition reduces to $\sigma_1^2 |e_k(\xi_1)|^2<2\mu_k$. Under this strict inequality, let us compute the Lyapunov functional for $Q=I_H$. By~\eqref{eq:smallP}, we have $Y=(2\mu_k-\sigma_1^2|e_k(\xi_1)|^2)^{-1}$. Hence, by~\eqref{eq:Pdet},
\[
 \ip{Px}x=\sum_{j\ge1}\frac{|\ip x{e_j}|^2}{2\mu_j}
      +\frac{\sigma_1^2\int_0^\infty |(S(t)x)(\xi_1)|^2\dd t}
       {2\mu_k-\sigma_1^2|e_k(\xi_1)|^2}.
\]
Placing the sensor at a node of $e_k$ therefore removes the restriction on $\sigma_1$, although other components of the initial temperature may still contribute to the second term.

\begin{example}[Interaction between two noise channels]\label{ex:twoheat}
Let $\nu=\pi^{-2}$, $a=0$, $g_1=e_2$, $g_2=e_3$, $\xi_1=1/2$, $\xi_2=1/3$ and $\sigma_1=\sigma_2=\sigma$. Each sensor is at a node of its own forcing profile. Each of the two systems obtained by retaining only one channel is therefore exponentially stable in mean square for every $\sigma$. With both channels present,
\[
\begin{aligned}
 &D=\sigma^2\begin{bmatrix}0&1/9\\3/16&0\end{bmatrix},&&
 r(D)=\frac{\sigma^2}{4\sqrt3}.
 \end{aligned}
\]
Indeed, $|e_3(1/2)|^2=2$ and $|e_2(1/3)|^2=3/2$. Hence, stability is equivalent to $\sigma^4<48$. This bound can also be obtained directly by restricting the initial state to the invariant plane spanned by $e_2,e_3$. The second moments of the two coefficients satisfy
\[
 \frac{\mathrm d}{\mathrm dt}
 \begin{bmatrix}\E u_2^2\\ \E u_3^2\end{bmatrix}
 =\begin{bmatrix}-8&2\sigma^2\\3\sigma^2/2&-18\end{bmatrix}
 \begin{bmatrix}\E u_2^2\\ \E u_3^2\end{bmatrix}.
\]
The determinant vanishes at $\sigma^4=48$. The restriction gives necessity, whereas~\cref{prop:heat} gives sufficiency for every initial temperature in $L^2(0,1)$.
\end{example}

\subsection{Retarded stochastic equations with discrete and distributed delays}\label{sec:retarded}

For the heat equation, the admissibility of a point observation follows from the smoothing property of the semigroup. No such smoothing occurs when translating a history. In this case, however, integrating the square of the delayed state over a time interval amounts to integrating the square of the state over a translated interval. This is precisely what allows us to use the same stability criterion.

The representation of a delay equation on a product space is classical, see~\cite[Chapter~4, Sections~3.2 and~4]{BDDM07} and~\cite{BatkaiPiazzera05}. In particular, the compatibility condition at $\theta=0$ is imposed on the domain of the generator. The construction with an unbounded noise coefficient in~\cite{Fla} is directly relevant here. We specify the deterministic input and observation maps in order to apply~\cref{th:gain} to the entire phase point, including an independently prescribed initial history.

For systems with instantaneous drift and delayed diffusion, the asymptotic behavior of the second-order moments and the excitation of the dominant modes by the initial history are studied in~\cite{AT}. See also~\cite{ID} for the determination of second-moment stability boundaries in the single-delay case. In what follows, we allow for several discrete delays and distributed terms in both the drift and the diffusion. The mean-square estimate we seek is uniform over all initial phase points.

\subsubsection{State space and stability conditions}

Let $0<h_j\le h$ for $j=1,\ldots,d$. For a history $\varphi\in L^2(-h,0;\R^n)$ and current value $r\in\R^n$, we let $z=(r,\varphi)\in\ms=\R^n\times L^2(-h,0;\R^n)$ with the norm
\[
\begin{aligned}
 &\norm{z}_{\ms}^2=|r|^2+\norm\varphi_2^2,&&
 \norm\varphi_2^2=\int_{-h}^0|\varphi(\theta)|^2\dd\theta .
 \end{aligned}
\]
The two coordinates can be prescribed separately. Let $H^1(-h,0;\R^n)$ denote the Sobolev space of square integrable functions with square integrable weak derivative. For histories in this space we use the continuous representative. For $r\in\R^n$ and $\varphi\in H^1(-h,0;\R^n)$ define
\begin{align*}
 Lz&=A_0r+\sum_{j=1}^d A_j\varphi(-h_j)+\int_{-h}^0 K(\theta)\varphi(\theta)\dd\theta,\\
 C_\ell z&=C_{\ell0}r+\sum_{j=1}^d C_{\ell j}\varphi(-h_j)
               +\int_{-h}^0 D_\ell(\theta)\varphi(\theta)\dd\theta .
\end{align*}
The coefficient matrices are real of order $n$ and the distributed matrix kernels are square integrable. Interpret point evaluations on trajectories almost everywhere in time. We consider
\begin{equation}\label{eq:ret}
\begin{aligned}
 &\dd x(t)=Lz(t)\dd t+\sum_{\ell=1}^m C_\ell z(t)\dd W_\ell(t),&&
 z(t)=(x(t),x_t),&& x_t(\theta)=x(t+\theta).
 \end{aligned}
\end{equation}
The initial history is prescribed almost everywhere on $[-h,0)$ and $x(0)=r$. The deterministic generator and input operator are
\begin{equation}\label{eq:retgen}
\begin{aligned}
 &Az=(Lz,\varphi'),&&
 D(A)=\{(r,\varphi):\varphi\in H^1(-h,0;\R^n), \varphi(0)=r\},
 && Jv=(v,0).
 \end{aligned}
\end{equation}
The following result shows that the delayed terms in the diffusion can be treated as admissible observations of the deterministic delay system.
\begin{proposition}\label{prop:ret}
Equation~\eqref{eq:ret} defines the realization of~\cref{th:adm} for~\eqref{eq:retgen}. The following properties are equivalent.
\begin{enumerate}
\item $\E|x(t)|^2\le M e^{-\alpha t}\norm{z(0)}_{\ms}^2$ for some $M,\alpha>0$, all $t\ge0$ and all deterministic $z(0)\in\ms$.
\item The deterministic semigroup $S$ of~\eqref{eq:retgen} is exponentially stable and $r(\K)<1$ in~\eqref{eq:gain}.
\item For some bounded $P\ge0$ on $\ms$ and $q>0$,
\begin{equation}\label{eq:retform}
\begin{aligned}
 &2\ip{Pz}{Az}+\sum_\ell\ip{PJC_\ell z}{JC_\ell z}\le-q\norm z^2,&& z\in D(A).
 \end{aligned}
\end{equation}
\end{enumerate}
\end{proposition}
\begin{proof}
Let us first consider the case where $K=0$. On each interval of length smaller than the smallest delay, the delayed terms are known and integrable. The deterministic equation can therefore be solved using the method of steps. The Cauchy--Schwarz and Gronwall inequalities yield a bound on the current state on each finite interval by a constant times $\norm z$. The continuity of translations in $L^2$ and uniqueness of the solution then yield a $C_0$-semigroup. Differentiating the segment at compatible $H^1$ data gives the stated operator. Conversely, if the difference quotient of the history converges in $L^2$, testing against smooth functions with compact support in $(-h,0)$ yields a weak derivative in $L^2$. Failure of the compatibility condition at zero would make the quotient unbounded in $L^2$ near zero. Hence, the domain is as claimed. The distributed drift adds the bounded perturbation $z\mapsto J\int_{-h}^0K(\theta)\varphi(\theta)\dd\theta$. To identify the perturbed evolution, we first consider initial conditions in $D(A)$. The history solves the translation equation with boundary equal to the current component, so it remains the segment of that component. Approximation by domain data and the integrated bound~\eqref{eq:shift} below give the same assertion for arbitrary phase points.

The $C_\ell$ are graph bounded by the one-dimensional Sobolev trace bound. For each discrete delay,
\begin{equation}\label{eq:shift}
 \int_0^T |x(t-h_j)|^2\dd t
 \le\norm\varphi_2^2+\int_0^T |x(t)|^2\dd t .
\end{equation}
Applying this to the deterministic semigroup gives~\eqref{eq:admiss}. By density, the extended outputs coincide in $L^2(0,T;\R^n)$ with the observations evaluated along the deterministic trajectory for every $T>0$.

Let $F(t)$ be the current block of $S(t)J$ for $t\ge0$, zero for $t<0$. If $x^d$ denotes the deterministic solution from $z$, the current block of~\eqref{eq:state} is
\begin{equation}\label{eq:convolution}
 x(t)=x^d(t)+\sum_k\int_0^t F(t-u)y_k(u)\dd W_k(u).
\end{equation}
The history block of $S(t)J$ is $\theta\mapsto F(t+\theta)$ almost everywhere, so the second block of~\eqref{eq:state} is the segment of~\eqref{eq:convolution}. Substituting at $t-h_j$ and integrating against $D_\ell$ yields exactly~\eqref{eq:output} for $y_\ell=C_\ell z$. Stochastic Fubini applies since $F$ is bounded on compact intervals, $D_\ell\in L^1$ on the finite window, and the outputs are locally square integrable. Substituting the integrated deterministic equation for $F$ into~\eqref{eq:convolution} and using the same interchange gives~\eqref{eq:ret}. Conversely, for prescribed integrands the difference from~\eqref{eq:convolution} solves the homogeneous deterministic equation with zero data, so uniqueness follows from~\cref{th:adm}.

Exponential decay of the full state implies (i) by projection. Conversely, integrate (i) over the moving window for $t\ge h$ and bound the initial part by $\norm\varphi_2^2$ for $t<h$, increasing the constant by a factor depending only on $h,\alpha,M$. The equivalences now follow from~\cref{th:gain,th:adm,th:dual}.
\end{proof}

\subsubsection{The adjoint of the delay operator}

The domain of the adjoint of~\eqref{eq:retgen} illustrates the advantage of expressing the Lyapunov condition as in~\eqref{eq:retform}. Let $d$ range over the distinct delays and set $A(d)=\sum_{j:h_j=d}A_j$, with $A(h)=0$ if $h$ is not a delay. A pair $(v,\psi)$ belongs to $D(A^*)$ if and only if $\psi$ belongs to $H^1$ on each of the open subintervals separated by the delay points, with
\begin{equation}\label{eq:retad}
\begin{aligned}
 &\psi(-h^+)=A(h)^*v,&&
 \psi(-d^+)-\psi(-d^-)=A(d)^*v,&& 0<d<h .
 \end{aligned}
\end{equation}
Here and below the interior conditions apply only at the distinct delays. In this case,
\[
 A^*(v,\psi)=\left(A_0^*v+\psi(0^-), K(\cdot)^*v-\psi'(\cdot)\right),
\]
where the derivative is taken separately on each subinterval.

Indeed, testing the definition of the adjoint on smooth histories compactly supported in each open subinterval yields the stated weak derivative there. Since the representing vector and $K(\cdot)^*v$ are square integrable, the derivative is square integrable on the whole of each subinterval. Integrating $\int_{-h}^0\psi^*\varphi'\dd\theta$ by parts gives the boundary terms
\[
 \psi(0^-)^*r-\psi(-h^+)^*\varphi(-h)
 -\sum_{d<h}(\psi(-d^+)-\psi(-d^-))^*\varphi(-d).
\]
The coefficients of the delayed values must cancel those from $v^*Lz$. To see necessity, take piecewise linear histories of fixed height and shrinking support at each delay, with $r=0$. Their phase norms tend to zero. This proves~\eqref{eq:retad}. Conversely, these conditions remove all point evaluations from the pairing and give the claimed adjoint. In particular, an expression involving $A^*Pz$ can impose jump conditions on the history component of $Pz$ which are absent from~\eqref{eq:retform}.

\subsubsection{Effect of the delay on the stability margin and the decay rate}

Let us first consider~\eqref{eq:first}. The deterministic fundamental solution is $F(t)=e^{-at}$ for $t\ge0$, with zero extension to negative times. The observation of its history yields $H_1(t)=bF(t-h)$. Hence, the scalar gain in~\eqref{eq:gain} is $b^2/(2a)$ and the stability condition is $b^2<2a$, independently of $h$. The decay rate, however, depends on $h$. Indeed, for $0\le\beta<2a$, the weighted gain in~\cref{cor:rate} is
\[
 b^2\int_h^\infty e^{\beta t}e^{-2a(t-h)}\dd t
 =\frac{b^2e^{\beta h}}{2a-\beta}.
\]
For $0<b^2<2a$, the supremum of the exponential decay rates of the second-order moment is therefore the unique $\beta_\star\in(0,2a)$ satisfying
\[
 \beta_\star+b^2e^{\beta_\star h}=2a .
\]
Indeed, the left-hand side is strictly increasing in $\beta_\star$ and, for positive $\beta_\star$, in $h$. Hence, the best decay rate decreases with the delay even though the stability boundary is unchanged.

The same example illustrates the role of the initial history in the Lyapunov functional. For a deterministic initial phase point $(r,\varphi)$, the It\^o formula gives $\dot m(t)=-2am(t)+b^2m(t-h)$ almost everywhere, where $m(t)=\E|x(t)|^2$ for $t\ge0$ and $m(t)=|\varphi(t)|^2$ on $(-h,0)$. Integration in the stable case gives
\begin{equation}\label{eq:scalarcost}
 \int_0^\infty m(t)\dd t
 =\frac{|r|^2+b^2\norm\varphi_2^2}{2a-b^2}.
\end{equation}
In particular, whenever $b\ne0$, penalizing the current value alone yields a lower bound on the squared norm of the entire initial history. See also~\cite{AR} for the scalar renewal approach.

To compare point and distributed observations, replace $b x(t-h)$ by
$b x(t-h)+c\int_{-h}^0x(t+\theta)\dd\theta$ in the same noise channel. The response of the integral term is $c(1-e^{-at})/a$ up to $h$ and decays thereafter at rate $a$. Integrating the square of the sum of the two responses gives the necessary and sufficient condition
\begin{equation}\label{eq:distributed}
 \frac{b^2}{2a}+\frac{bc(1-e^{-ah})}{a^2}
       +c^2\frac{ah-1+e^{-ah}}{a^3}<1 .
\end{equation}
For two point delays $0<h_1<h$ in the same channel, the impulse response is $bF(t-h_1)+cF(t-h)$ and the condition becomes
\begin{equation}\label{eq:shared}
 \frac{b^2+c^2+2bc e^{-a(h-h_1)}}{2a}<1 .
\end{equation}
In either case independent Wiener processes remove the mixed term. For the two point delays this distinction will also affect the form of the Lyapunov operator, as shown in~\cref{ex:shift}.

\subsubsection{Delays described by matrix-valued measures}

The restriction to finitely many point evaluations and square integrable densities in~\cref{prop:ret} can be relaxed. This is of interest, for instance, for the Stieltjes delay terms considered in~\cite{FS18,FS}. Let $\mu$ and $\nu_\ell$ be finite matrix-valued Borel measures on $[-h,0]$, with no atom at zero, and let
\[
\begin{aligned}
 &Lz=A_0r+\int_{[-h,0]}\mu(\dd\theta)\varphi(\theta),&&
 C_\ell z=C_{\ell0}r+\int_{[-h,0]}\nu_\ell(\dd\theta)\varphi(\theta).
 \end{aligned}
\]
An atom at zero can be included in the instantaneous coefficient. These expressions are initially defined on $D(A)$ in~\eqref{eq:retgen}. The following estimate explains the distinction between an operator defined at each time and one defined on time trajectories.

\begin{proposition}\label{prop:measure}
The assertions of~\cref{prop:ret} remain valid for the above operators, with the delayed terms in~\eqref{eq:ret} interpreted as locally square integrable functions of time. The impulse responses in~\eqref{eq:gain} are given almost everywhere by
\[
 H_\ell(t)=C_{\ell0}F(t)+\int_{[-h,0]}\nu_\ell(\dd\theta)F(t+\theta).
\]
\end{proposition}
\begin{proof}
For any one of the measures, say $\mu$, let $|\mu|$ denote its total variation measure and $\norm\mu_{\rm TV}=|\mu|([-h,0])$. Minkowski's integral inequality gives
\begin{equation}\label{eq:measure}
 \left(\int_0^T\left|\int_{[-h,0]}\mu(\dd\theta)x(t+\theta)\right|^2\dd t\right)^{1/2}
 \le\norm\mu_{\rm TV}\norm{x}_{L^2(-h,T)} .
\end{equation}
In particular, changing the representative of $x$ on a Lebesgue null set leaves this time function unchanged almost everywhere, even for a singular measure. There is no need to evaluate $\varphi$ against $\mu$ at the initial instant.

For the deterministic problem use the integrated drift equation as a fixed point equation on $C([0,T],\R^n)$ with prescribed history on $[-h,0)$. For two candidate current trajectories the histories cancel. The Lipschitz constant of the right-hand side in the uniform norm is bounded by $T(\norm{A_0}+\norm\mu_{\rm TV})$. The initial-history forcing is integrable by~\eqref{eq:measure}, with primitive bounded by $\sqrt T\norm\mu_{\rm TV}\norm\varphi_2$. Taking $T$ small and restarting yields existence, uniqueness and the required bound on compact intervals. Translation continuity gives strong continuity of the phase semigroup. For compatible $H^1$ data, the joined trajectory is continuous and the integral against $\mu$ converges at zero by uniform continuity. This gives the current derivative. The segment difference quotient gives exactly the domain in~\eqref{eq:retgen} by the argument of~\cref{prop:ret}.

The Sobolev embedding into continuous functions gives graph boundedness on this domain. Applying~\eqref{eq:measure} to $\nu_\ell$ gives admissibility and the displayed expression for $H_\ell$. In the stochastic convolution one may interchange the finite measure and the stochastic integral. Indeed, the integral with respect to $|\nu_\ell|$ of the $L^2(\Omega\times(0,t))$ norm of the integrand is bounded by
\[
 \norm{\nu_\ell}_{\rm TV}\sup_{0\le v\le T}\norm{F(v)}
 \left(\int_0^T\E|y_k(u)|^2\dd u\right)^{1/2}
\]
for each channel $k$ and $t\le T$. The zero extension of $F$ accounts for the upper limit $t+\theta$ whenever it is smaller than $t$. The same estimate for $\mu$ followed by integration in time justifies substitution of the drift equation for $F$. This proves the claimed realization. The stability equivalences follow as before.
\end{proof}

This extension concerns autonomous systems. In particular, it does not imply a representation of the Lyapunov operator by a multiplication operator and a square integrable kernel for arbitrary measures, as will be seen in~\cref{ex:shift}.

\subsubsection{Independent forcing and stationary second moments}
For an autonomous covariance system, consider the additional constant forcing $Z_f\in\X_+$. When $\T$ is exponentially stable,
\[
\begin{aligned}
 &Z(t)=\T(t)Z(0)+\int_0^t\T(u)Z_f\dd u
  \longrightarrow Z_\infty=(-\G)^{-1}Z_f,&&
 \ip Q{Z_\infty}=\ip P{Z_f} ,
 \end{aligned}
\]
where the integral in~\eqref{eq:gram} defines $P$ for any bounded $Q$, including semidefinite weights. Indeed, convolution with a constant input gives the displayed solution, and $\int_0^\infty\T(u)\dd u=(-\G)^{-1}$ by exponential stability. Taking the adjoint gives the cost identity. For stationary delay covariances, see also~\cite{KM}. For example, take one mode, a stable deterministic delay drift $Lz=A_0r+A_1\varphi(-h)$ and additive forcing $B\dd W_0$. With $W_0$ independent of the initial state, the mild formula and the isometry give $Z_f=JBB^*J^*$. A stationary solution is obtained by integrating the impulse response against a two-sided Wiener process from $-\infty$. Its current lag covariance for $v\ge0$ is
\[
 K(v)=\E[x(t+v)x(t)^*]=\int_0^\infty F(u+v)BB^*F(u)^*\dd u .
\]
Extending by $K(-v)=K(v)^*$, the drift equation at positive lags and the stationary It\^o product rule at zero yield
\[
\begin{aligned}
 K'(v)&=A_0K(v)+A_1 K(v-h)\text{ for }v>0,\\
 0&=A_0K(0)+K(0)A_0^*+A_1 K(h)^*+K(h)A_1^*+BB^* .
\end{aligned}
\]
Equivalently, the delay Lyapunov matrix for the transposed drift and weight $BB^*$ is $K(v)^*$, since the fundamental matrix of the transposed equation is $F(t)^*$ by the Laplace resolvent formula. For the output $Cx(t)$ the stationary energy $\tr(CK(0)C^*)$ equals $\int_0^\infty\norm{CF(u)B}_{\rm F}^2\dd u$, the squared $\mathcal H_2$ norm~\cite{JarlebringVanbiervlietMichiels2011}. Here $\norm{\cdot}_{\rm F}$ denotes the Frobenius norm. If additive and multiplicative noise share a channel, cross terms can involve the mean. In a switching model even constant coefficients give time-dependent modal forcing unless the mode probabilities are stationary or the forcing is otherwise constant.

\subsection{Neutral stochastic delay equations}\label{sec:neutral}
In the retarded case, the current value provides the boundary value of the translated history. In the neutral case, a difference of current and delayed values is governed by the stochastic differential equation. This changes both the domain of the drift operator and the impulse response entering~\eqref{eq:gain}.

In the deterministic case, a converse result is given in~\cite{PepeKarafyllis13} for neutral equations in Hale's form with a strongly stable difference operator and continuous initial histories. A converse result for input-to-state stability on a Sobolev space is obtained in~\cite{EfimovFridman20}. See also~\cite{CanulMelchor23} for Lyapunov matrices with nondifferentiable initial data. In~\cite{PepeVerriest12} a retarded equation is coupled with a difference equation and the history of the undifferentiated variable is measured in $L^p$. Here we take $p=2$ and seek a quadratic functional on $\ms$ for exponential stability in mean square. Strong stability of the deterministic semigroup alone would not suffice~\cite{Rab}.

\subsubsection{A scalar difference variable}

The role of the associated difference equation in stability analysis is discussed in~\cite{Rab,CMS,Netto}. We first consider a case where its contribution to the mean-square stability condition can be evaluated independently of the noise.

Let $h>0$ and consider
\begin{equation}\label{eq:neutral}
\begin{aligned}
 &y(t)=x(t)-d x(t-h),&&
 \dd y(t)=-a y(t)\dd t+\sigma y(t)\dd W(t),
 \end{aligned}
\end{equation}
where $a,d,\sigma$ are real scalars. The phase point is $(y(t),x_t)$ with separately prescribed initial coordinates $(y_0,\varphi)\in\R\times L^2(-h,0)$. The relation $x(t)=y(t)+d x(t-h)$ determines $x$ almost everywhere by the method of steps. The current coordinate of the phase point is now the difference variable. For $d\ne0$ and $0<t<h$, pointwise reconstruction of $x(t)$ requires $\varphi(t-h)$. Even for continuous histories, this point evaluation is unbounded with respect to the $L^2$ norm. For an arbitrary element of $L^2$, its value depends on the choice of a representative.

\begin{proposition}
The neutral system~\eqref{eq:neutral} is exponentially stable in mean square on its phase space if and only if $2a>\sigma^2$ and $|d|<1$. Its covariance system has the bounded diffusion realization of Section~\ref{sec:lift} with
\[
 \begin{aligned}
 A(y,\varphi)&=(-ay,\varphi'),&
 D(A)&=\{(y,\varphi):\varphi\in H^1(-h,0), y=\varphi(0)-d\varphi(-h)\},\\
 B(y,\varphi)&=(\sigma y,0).
 \end{aligned}
\]
\end{proposition}
\begin{proof}
In the absence of diffusion, the expression for $y$ and the recursion for $x$ yield solution operators which are uniformly bounded on compact time intervals. The semigroup property follows from uniqueness and strong continuity follows from the continuity of translations. Differentiating the segment on compatible data gives the displayed generator. Conversely, differentiability of the segment in $L^2$ implies $H^1$ regularity in the interior, and the difference quotient on $(-t,0)$ would be unbounded in norm as $t\downarrow0$ if the joining value $y_0+d\varphi(-h)$ differed from $\varphi(0)$. To identify the stochastic mild solution, we first consider the scalar mild equation for $y$. For $kh\le t<(k+1)h$ the recursion gives
\[
 x(t)=\sum_{j=0}^k d^j y(t-jh)+d^{k+1}\varphi(t-(k+1)h).
\]
Substitution of the mild equation into this finite sum gives the segment of the stochastic convolution with the deterministic semigroup and injection $(\sigma y,0)$. This proves the claimed realization.

Since $\E|y(t)|^2=e^{-(2a-\sigma^2)t}|y_0|^2$, the first condition is necessary. For $y_0=0$ the history at time $kh$ equals $d^k\varphi$, forcing the second. Conversely, put $u_k=(\int_{kh}^{(k+1)h}\E|x(t)|^2\dd t)^{1/2}$ and $u_{-1}=\norm\varphi_2$. Minkowski's inequality yields
\[
 u_k\le C e^{-(2a-\sigma^2)kh/2}|y_0|+|d|u_{k-1}.
\]
Iteration bounds $u_k$ by $C_\eta\eta^k(|y_0|+\norm\varphi_2)$ for every $\eta$ strictly between $\max(|d|,e^{-(2a-\sigma^2)h/2})$ and one. The result follows from the fact that any interval of length $h$ intersects at most two of the successive intervals of the partition in sets of positive measure.
\end{proof}

The neutral stability test separates the stochastic decay of the difference variable from the propagation of the past. It illustrates the importance of choosing the phase space before lifting. For more general neutral equations, generation and the observation estimate must be checked for their own difference operator.

\subsubsection{Neutral equations with delayed drift and diffusion}

Mean-square exponential stability criteria for neutral stochastic functional differential equations have been obtained by comparison arguments in~\cite{Ngoc}. See also~\cite{LLW,Ngoc22} for other classes of neutral stochastic delay equations. For the constant matrices and the single difference delay considered below, we can separate the stability of the deterministic neutral semigroup from the additional condition imposed by the noise.

Let us now consider the system
\begin{equation}\label{eq:neu2}
 \begin{aligned}
 y(t)&=x(t)-D x(t-h),\\
 \dd y(t)&=(A_0y(t)+A_1x(t-h))\dd t
    +\sum_\ell (C_{0\ell}y(t)+C_{1\ell}x(t-h))\dd W_\ell(t)
 \end{aligned}
\end{equation}
where $x(t),y(t)\in\R^n$ and all the matrices are constant. The current variable in the drift and in the diffusion can equivalently be taken to be $x(t)$ by a change of the delayed coefficients. The deterministic exponential stability assumption in the following result concerns the entire neutral semigroup. Strong stability of individual trajectories, which also arises in the analysis of neutral equations~\cite{Rab}, would not suffice.

\begin{proposition}\label{prop:neutral}
Let $S$ denote the deterministic phase semigroup of~\eqref{eq:neu2} on $\ms$ with state $(y(t),x_t)$. We define the matrix functions $F_y,F_x$ by the deterministic response to the initial condition $(I_n,0)$ and set $F_x(t)=0$ for $t<0$. Then,~\eqref{eq:neu2} is exponentially stable in mean square if and only if $S$ is exponentially stable and $r(\K)<1$ with
\[
 H_\ell(t)=C_{0\ell}F_y(t)+C_{1\ell}F_x(t-h).
\]
Equivalently, one can use~\eqref{eq:retform} with $Jv=(v,0)$ and
\[
 \begin{aligned}
 A(y,\varphi)&=(A_0y+A_1\varphi(-h),\varphi'),\\
 D(A)&=\{(y,\varphi)\in\ms:\varphi\in H^1(-h,0;\R^n),
                     \varphi(0)=y+D\varphi(-h)\},\\
 C_\ell(y,\varphi)&=C_{0\ell}y+C_{1\ell}\varphi(-h).
 \end{aligned}
\]
\end{proposition}
\begin{proof}
On the first interval of length $h$, $x(t-h)=\varphi(t-h)$ almost everywhere. Solve the ordinary differential equation for $y$ with this forcing and set $x(t)=y(t)+D\varphi(t-h)$. Cauchy--Schwarz gives
\[
 \sup_{0\le t\le h}|y(t)|^2+\int_0^h|x(t)|^2\dd t
 \le c_h(|y(0)|^2+\norm\varphi_2^2).
\]
Repeating the argument on successive intervals yields the local bound and the semigroup property. Translation in $L^2$ gives strong continuity of the segment even though $x$ need not be continuous. On the displayed domain the joined history is $H^1$ across zero and differentiation gives $A$. Conversely, convergence of the segment difference quotient gives an $L^2$ weak derivative of the initial history. Its trace at zero must equal $y(0)+D\varphi(-h)$ by the boundary interval argument of the preceding scalar example. This proves generation with the indicated domain. The local estimate and~\eqref{eq:shift} imply admissibility.

For prescribed integrands $y_k$ in~\eqref{eq:state}, the current convolution has kernel $F_y(t-u)$. Reconstructing $x$ by successive substitutions of $x(t)=y(t)+D x(t-h)$ gives the convolution kernel
\[
\begin{aligned}
 &F_x(t)=\sum_{j=0}^{\lfloor t/h\rfloor}D^j F_y(t-jh),&& t\ge0.
 \end{aligned}
\]
Only finitely many terms occur on each compact interval. Substituting at $t-h$ gives the asserted $H_\ell$, so that~\eqref{eq:output} identifies $y_\ell$ with the diffusion coefficient in~\eqref{eq:neu2}. Finally, $F_y(0)=I_n$ and $F_y'=A_0F_y+A_1F_x(\cdot-h)$ almost everywhere. As both response matrices are locally bounded, stochastic Fubini gives the integrated equation for $y$. The result follows from~\cref{th:adm,th:gain}.
\end{proof}

\begin{example}[The effect of combining two observations]
Let $D=d$, $A_0=-a$, $A_1=0$ with $a>0$, $|d|<1$ and let the diffusion in~\eqref{eq:neu2} be $c y(t)+b x(t-h)$ in a single channel. The deterministic responses are $F_y(t)=e^{-at}$ and $F_x(t)=\sum_{j\ge0}d^j F_y(t-jh)$ with zero extension to negative times. Let $\rho=e^{-ah}$. By grouping terms in the absolutely convergent double sum according to $|j-k|$, one obtains
\[
 \int_0^\infty F_x(t)^2\dd t
 =\frac{\sum_{j,k\ge0}d^{j+k}\rho^{|j-k|}}{2a}
 =\frac{1+d\rho}{2a(1-d^2)(1-d\rho)} .
\]
Moreover, $\int_0^\infty F_y(t)F_x(t-h)\dd t=\rho/[2a(1-d\rho)]$ by summation of a geometric series. Hence,~\cref{prop:neutral} gives the necessary and sufficient condition
\[
 c^2+2bc\frac{\rho}{1-d\rho}
 +b^2\frac{1+d\rho}{(1-d^2)(1-d\rho)}<2a .
\]
The term in $bc$ disappears if the two observations are driven by independent Wiener processes. For $d=0$ and $c=0$ one recovers the condition for~\eqref{eq:first}. For $b=0$ this is the condition for~\eqref{eq:neutral} with $\sigma=c$.
\end{example}

\Needspace{10\baselineskip}\subsection{Markovian switching delays and time-dependent matrices}\label{sec:switch}

The conditions of~\cref{prop:ret,prop:neutral} are expressed in terms of the deterministic response to an input applied at time zero. When the matrices depend on time, we need to consider the responses associated with all initial times. An additional difficulty arises when the delay itself changes from one mode to another. We therefore return to the two-parameter evolution of Section~\ref{sec:imp} and derive an integral Lyapunov--Krasovskii condition on a common history space.

In~\cite{SadeghpourOrosz16} the delay is selected at the beginning of each interval of prescribed length. This yields a second-moment map over one interval as in Section~\ref{sec:periodic}. In the present case, the delay is selected by a continuous-time Markov chain and may change at each jump of the chain. The transition probabilities over a delay interval enter both the moment equations and the Lyapunov functional.

In~\cite[Theorem~1]{SZ}, a common delay and countably many modes are considered. Matrix inequalities in each mode yield a conditional mean-square estimate. Here we consider finitely many modes, allow the delay to depend on the mode and obtain a converse by allowing the quadratic form to act on the whole history. For continuous-time delay-difference equations with Markovian switching, see~\cite{ZXL25}.

\subsubsection{The common history space}

A change of the active delay changes the point of the history which is observed. Discarding the rest of the history at a switch would in general make it impossible to reconstruct the observations at subsequent switches. We therefore retain the longest history in every mode.

Let $\sigma$ be a finite-state exogenous Markov chain with bounded measurable rates $\lambda_{ij}(t)$, independent of the Wiener processes. We denote by $\Pi_{ij}(s,t)$ its transition probabilities. At time $t$ in mode $i$ we consider
\begin{equation}\label{eq:switch}
 \begin{aligned}
 \dd x(t)={}&[A_{0i}(t)x(t)+A_{1i}(t)x(t-h_i)]\dd t\\
 &+\sum_\ell[C_{0\ell i}(t)x(t)+C_{1\ell i}(t)x(t-h_i)]\dd W_\ell(t).
 \end{aligned}
\end{equation}
The matrix functions are deterministic, bounded and piecewise continuous. The rates are understood as transition intensities with absolutely continuous compensators. There are no additional prescribed jumps. We consider deterministic initial data in the specified mode, or initial data whose conditional law of the future noises and chain given the past is that of a restart in the current mode. The active mode at time $t$ selects the delay, $0<h_i\le h=\max_i h_i$. Since a subsequent switch may increase the delay, we retain the history over $[t-h,t]$ in every mode and leave it unchanged at switching instants. Predictable versions of the coefficients at switches give the same integrals. In the autonomous case~\cref{sec:markov} and~\cref{prop:ret} give the coupled test~\eqref{eq:forms} with the appropriate modewise domains.
We first establish a finite-time estimate which is uniform in the initial time and in the realization of the Markov chain.
\begin{lemma}\label{lem:switch}
For~\eqref{eq:switch} the lift is a positive jointly strongly continuous evolution family with a uniform local bound on $\X$ for $H=\ms$.
\end{lemma}
\begin{proof}
Let us condition on the entire trajectory of the Markov chain and solve the equation by the method of steps on intervals of length less than $\min_i h_i$. On each such interval, the delayed terms are known and the matrices multiplying the current state are bounded. The solution is linear and depends only on the chain and noise up to the observation time. For $0\le u\le T$, the Cauchy--Schwarz inequality and the It\^o isometry allow us to bound $\E_W|x(s+u)|^2$ by
\[
 c_T\left(|r|^2+\int_s^{s+u}\E_W |x(v)|^2\dd v+
   \sum_i\int_s^{s+u}\E_W |x(v-h_i)|^2\dd v\right),
\]
where $\E_W$ denotes the expectation with respect to the Wiener processes for a given realization of the Markov chain. By~\eqref{eq:shift} and the Gronwall inequality, we obtain the upper bound $c'_T\norm z^2$, which is independent of $s$ and of the realization of the chain. Integrating over the history interval yields the corresponding bound for the second moment of the phase point. The estimate extends to $L^2$ histories by density. The conditional expectation property in~\cref{prop:lift} follows from uniqueness, independence of the Wiener increments and the Markov property of the chain.

For $\delta<\min_i h_i$, the same estimate for the increment gives
\[
 \E_W|x(s+\delta)-r|^2\le c\left(\delta\norm z^2+
 \sum_i\int_{-h_i}^{-h_i+\delta}|\varphi(\theta)|^2\dd\theta\right).
\]
For fixed $z$ this tends to zero uniformly in $s$. Translation continuity of the history and the local moment bound control the segment increment. The probability of a mode change is $O(\delta)$ uniformly. The rank-one estimate preceding~\cref{lem:core} and the uniform conditional bound give
\[
\begin{aligned}
 &\lim_{\delta\downarrow0}\sup_{s\ge0}
 \norm{\U(s+\delta,s)E_i(zz^*)-E_i(zz^*)}_1=0
 &&\text{for each fixed }z\in\ms .
 \end{aligned}
\]
Density and local boundedness give the same limit for each fixed $Z\in\X$. At a fixed starting time, continuity of the current trajectory in mean square, continuity of segment translations and the bounded jump intensities give forward continuity. The criterion of Section~\ref{sec:imp} now gives joint strong continuity.
\end{proof}

The convergence in the proof is uniform in the starting time for fixed data. It need not be uniform over the unit sphere. For example, take one mode, zero drift and zero diffusion, and $z_\delta=(0,\delta^{-1/2}\ind_{(-h,-h+\delta)})$ in the scalar phase space. Then $\norm{z_\delta}=1$, whereas the phase point after time $\delta$ is zero. The trace norm of the difference of the two rank-one operators is exactly one.

\begin{corollary}[Integral Lyapunov--Krasovskii criterion]\label{cor:LK}
Uniform mean-square exponential stability of~\eqref{eq:switch} is equivalent to the existence of bounded positive operators $P_i(s)$, uniformly bounded over $i,s$, and $q>0$ such that $V(s,z,i)=\ip{P_i(s)z}z$ satisfies
\[
 \E_{s,i,z} V(t,z(t),\sigma(t))-V(s,z,i)
     \le -q\int_s^t \E_{s,i,z}\norm{z(u)}_{\ms}^2\dd u
\]
for all starts and $t\ge s$. Equivalently one may require equality with $q=1$.
\end{corollary}
\begin{proof}

By~\cref{lem:switch,prop:lift}, the second-order moments evolve according to a positive evolution family $\U(t,s)$ on the covariance space associated with $\ms$. The changes of mode are included in $\U(t,s)$, so there are no prescribed impulses. In the stable case, take $Q=\Ic$ in~\eqref{eq:timecost}. Pairing with $E_i(zz^*)$ gives the asserted equality since
\[
\begin{aligned}
 &\ip{P(t)}{\U(t,s)E_i(zz^*)}=\E_{s,i,z} V(t,z(t),\sigma(t)),&&
 \ip{\Ic}{\U(u,s)E_i(zz^*)}=\E_{s,i,z}\norm{z(u)}_{\ms}^2 .
 \end{aligned}
\]
Conversely, the inequality extends by spectral decomposition from the $E_i(zz^*)$ to all positive initial moments. It therefore gives~\cref{th:hybrid}(iv) with $Q=q\Ic$. The estimate relating the current state to the full history in the proof of~\cref{prop:ret} is uniform in the starting time.

\end{proof}

\subsubsection{Forward equations for the covariance blocks}
Let $\E_i[\cdot]=\E[\ind_{\{\sigma(t)=i\}} \cdot]$ at the observation time $t$. For simplicity, we let $x=x(t)$ and $x_\theta=x(t+\theta)$ throughout this subsection. The mode-indexed covariance of $z(t)$ has blocks
\[
\begin{aligned}
 &X_0^i=\E_i[xx^*],&& X_1^i(\theta)=\E_i[xx_\theta^*],&&
 X_2^i(\theta,\eta)=\E_i[x_\theta x_\eta^*].
 \end{aligned}
\]
In the terminology of~\cite{BriatBook}, $X_0^i$ is the constrained block. Indeed, letting $E(r,\varphi)=r$, we have $X_0^i=EZ_iE^*$. Although this projection alone does not determine $X_1^i$ and $X_2^i$, these blocks cannot be treated as free inputs. Their evolution is governed by the translation of the history and the corresponding boundary conditions. For example, positivity of the covariance gives
\[
\begin{aligned}
 &|a^*X_1^i\psi|^2\le (a^*X_0^i a)\ip{X_2^i\psi}\psi ,
 && a\in\R^n,&& \psi\in L^2(-h,0;\R^n),
 \end{aligned}
\]
where the kernels act by integration. This follows by applying the Cauchy--Schwarz inequality to the scalar random variables $\ind_{\{\sigma(t)=i\}}a^*x(t)$ and $\ind_{\{\sigma(t)=i\}}\ip{x_t}\psi$. The inequality alone does not impose the transport equations. With $f_i=A_{0i}x+A_{1i}x_{-h_i}$ and $b_{\ell i}=C_{0\ell i}x+C_{1\ell i}x_{-h_i}$, the equations are
\begin{align*}
 \dot X_0^i&=\E_i[f_i x^*+x f_i^*+\textstyle\sum_\ell b_{\ell i}b_{\ell i}^*]
                         +\sum_j\lambda_{ji}X_0^j,\\
 (\partial_t-\partial_\theta)X_1^i(\theta)&=\E_i[f_i x_\theta^*]
                         +\sum_j\lambda_{ji}X_1^j(\theta),\\
 (\partial_t-\partial_\theta-\partial_\eta)X_2^i(\theta,\eta)&=
                       \sum_j\lambda_{ji}X_2^j(\theta,\eta).
\end{align*}
The incoming boundary values are $X_1^i(0)=X_0^i$, $X_2^i(0,\eta)=X_1^i(\eta)$ and $X_2^i(\theta,0)=X_1^i(\theta)^*$. The drift term in the second equation is $A_{0i}X_1^i(\theta)+A_{1i}\E_i[x_{-h_i}x_\theta^*]$. Here and in the noise squares, delayed products denote observations along the trajectories integrated in time. Arbitrary $L^2$ representatives of $X_2^i$ cannot be evaluated on prescribed lines or points.

To verify these equations, test a history against a smooth scalar function $\psi$ on $[-h,0]$. The change $u=t+\theta$ gives the locally absolutely continuous process
\[
\begin{aligned}
 &w_\psi(t)=\int_{-h}^0\psi(\theta)x(t+\theta)\dd\theta,&&
 w_\psi'=\psi(0)x-\psi(-h)x_{-h}-w_{\psi'} .
 \end{aligned}
\]
Let $\chi$ be a second test function. We apply the product rule to $xx^*$, $xw_\psi^*$ and $w_\psi w_\chi^*$ multiplied by the indicator of mode $i$. Since $w_\psi$ and $w_\chi$ have finite variation, only the first product gives rise to an It\^o correction. The compensated mode indicators contribute $\sum_j\lambda_{ji}X^j$ since the state is continuous. This gives the displayed equations in the weak sense including the boundary terms. To justify the above calculation, we first consider bounded continuous initial histories. The finiteness of the fourth moments on bounded time intervals then follows from the method of steps. For arbitrary initial conditions in $\ms$, the conditional estimate of~\cref{lem:switch},~\eqref{eq:shift} and the Cauchy--Schwarz inequality allow us to pass to the limit in the integrated products by density.

\subsubsection{Propagation of the delayed moments}

The preceding equations can be made more explicit without differentiating the initial history. For simplicity let the initial time be $s$ and let $\theta\le\eta\le0$. When $t+\eta\ge s$, conditioning on the chain and the state up to $t+\eta$ yields
\begin{equation}\label{eq:historytransport}
 X_2^i(t,\theta,\eta)=\sum_j\Pi_{ji}(t+\eta,t)
                    X_1^j(t+\eta,\theta-\eta)^* .
\end{equation}
Indeed, both factors in the product $x(t+\theta)x(t+\eta)^*$ are known at $t+\eta$, and the conditional probability of ending in $i$ is $\Pi_{\sigma(t+\eta),i}(t+\eta,t)$. When $t+\eta<s$, the corresponding formula is
\[
 X_2^i(t,\theta,\eta)=\sum_j\Pi_{ji}(s,t)X_2^j(s,t+\theta-s,t+\eta-s).
\]
The other triangle follows by symmetry. These are identities almost everywhere in the history variables. In particular, the first identity is the solution along the characteristics of the last transport equation.

A separate identity holds for the delayed square in the current equation. For $t-h_i\ge s$ one has
\[
 \E_i[x(t-h_i)x(t-h_i)^*]
     =\sum_j\Pi_{ji}(t-h_i,t)X_0^j(t-h_i).
\]
Before that time one uses the prescribed initial history and the transition probabilities from $s$. This calculation justifies the observation on the diagonal directly from the process. Restricting an arbitrary square integrable kernel to its diagonal would give no such identity.

For instance, take deterministic drift $A_{0i}x$ in every mode and purely delayed diffusion, i.e. $A_{1i}=C_{0\ell i}=0$. For $t\ge s+h$ the current blocks alone satisfy
\begin{align*}
 \dot X_0^i(t)={}&A_{0i}X_0^i(t)+X_0^i(t)A_{0i}^*
                    +\sum_j\lambda_{ji}(t)X_0^j(t)\\
 &+\sum_{\ell,j}\Pi_{ji}(t-h_i,t)
 C_{1\ell i}X_0^j(t-h_i)C_{1\ell i}^* ,
\end{align*}
where the coefficient matrices are evaluated at $t$. The modes in the last sum are the modes at the delayed time. In particular, replacing $\Pi_{ji}(t-h_i,t)$ by $\ind_{\{j=i\}}$ would treat the mode at the two ends of the delay interval as identical, ignoring transitions between distinct modes. With delayed drift or mixed instantaneous and delayed diffusion the cross moments reappear.

We have seen how the choice of the delay in the diffusion affects the equations for the second-order moments. The corresponding question for the dual system is the following. Which terms in the functional of~\cref{cor:LK} are due to the presence of $x(t-h_i)$ in the diffusion?

\section{Complete Lyapunov--Krasovskii functionals}\label{sec:kernels}
The converse results of Section~\ref{sec:trans} allow us to prescribe a bounded quadratic form in the state as the rate of decrease of the Lyapunov functional. For time-delay systems, we would also like to prescribe terms involving point values of the history. The difficulty here is that point evaluation is unbounded on the space of square integrable histories.

It is important here to distinguish between prescribing the decrease of a Lyapunov--Krasovskii functional and prescribing its form. In the deterministic case, the former approach leads, under suitable assumptions, to the complete-type functionals considered in~\cite{KZ,Kharitonov2013}. In the stochastic case, the presence of delayed terms in the diffusion may substantially affect the form of the functional. For this reason, we first establish the existence of a bounded and coercive quadratic functional with prescribed decrease in expectation. We then determine when this functional admits a representation in terms of matrix-valued kernels. We consider retarded and neutral equations as well as systems with Markovian switching delays.
\subsection{Converse stability conditions and uniform coercivity}\label{sec:complete}

Let us first consider the scalar equation $\dot x(t)=-ax(t)$, $a>0$, on $\ms$ with a history of length $h$. For $x(0)=0$, the integral of the squared norm of the phase point is $\int_{-h}^0(h+\theta)|\varphi(\theta)|^2\dd\theta$. It can be made arbitrarily small on the unit sphere by concentrating the initial history near $-h$. However, the integral of $|x(t-h)|^2$ over the first $h$ units of time is exactly $\norm\varphi_2^2$. This suggests prescribing the decrease of the functional so as to account for the values leaving the history window.

Two properties of the deterministic constructions are of interest here. The first is the possibility of prescribing the derivative of the functional~\cite{KZ,Kharitonov2013}. The second is the quadratic lower bound. For systems with a single delay, the lower bounds in Lemmas~2.12 and~6.13 of~\cite{Kharitonov2013} both involve the integral of the squared history. The former also involves the square of the current value of the state and the latter the square of the difference variable. We seek the corresponding bounds on $\ms$ for a prescribed decrease in expectation. In the switching case the bounds must hold uniformly over all initial modes and starting times.

For all the systems considered in this section, the state in $\ms$ is denoted by $z(u)=(r(u),x_u)$.
For the retarded equation~\eqref{eq:ret}, including the measures of~\cref{prop:measure}, and for~\eqref{eq:switch}, one has $r(u)=x(u)$.
For the neutral equation~\eqref{eq:neu2}, including~\eqref{eq:neutral}, one has $r(u)=y(u)$, with $y(u)=x(u)-Dx(u-h)$ almost everywhere.
In the retarded and neutral equations with constant matrices in each mode we also allow the drift and diffusion coefficients to depend on a homogeneous finite-state Markov chain as in Section~\ref{sec:markov}. The phase point is preserved at switches. In the neutral case, we allow the difference matrix $D_i$ to depend on the mode $i$ and assume that $h$ is common to all modes. More precisely, we let
\[
 y(u)=x(u)-D_{\sigma(u)}x(u-h)
\]
for almost all $u$ and preserve $y$ at the switching instants, as in the difference equation formulation of~\cite{MSY08,HCY19}. In particular, $x$ may jump at a change of mode. The one-mode case is recovered by omitting the mode index.

Let $\mathcal D_h$ be a finite subset of $(0,h]$ containing $h$. One may, for instance, take all the distinct point delays and the length of the history window. We denote by $\mathcal M_R$ the multiplication operator associated with a bounded matrix function $R$. Let $Q_0,Q_2\succ0$ and $B_d\succeq0$ for $d\in\mathcal D_h$, with $B_h\succ0$. We consider the quadratic form
\begin{equation}\label{eq:completecost}
 w(u)=r(u)^*Q_0r(u)+\sum_{d\in\mathcal D_h}x(u-d)^*B_d x(u-d)
        +\int_{-h}^0 x(u+\theta)^*Q_2 x(u+\theta)\dd\theta .
\end{equation}
The delayed values are used under a time integral. In particular, $w$ need not be a bounded quadratic form on $\ms$. We represent a quadratic functional $V(s,z,i)=\ip{P_i(s)z}z$ by self-adjoint operators. Uniform boundedness means that $|V(s,z,i)|\le C\norm z_{\ms}^2$ for some $C$ independent of $s,i,z$. Uniform coercivity means that $V(s,z,i)\ge c\norm z_{\ms}^2$ for some $c>0$ independent of $s,i,z$.

For a single retarded delay with $\mathcal D_h=\{h\}$, the three weights in~\eqref{eq:completecost} correspond to $W_0,W_1,W_2$ in~\cite[Definition~2.7]{Kharitonov2013}. With several delays, Definition~3.3 therein prescribes positive definite weights for the point and integral terms associated with the delays. In~\eqref{eq:completecost} we use a single integral over the full window and allow zero weights at the shorter delays. The role of the condition $B_h\succ0$ will be apparent in the proof.

\begin{theorem}\label{th:complete}
For each of the above systems without additive forcing, the following statements are equivalent.
\begin{enumerate}
\item The phase point is uniformly exponentially stable in mean square.
\item For every choice of the weights in~\eqref{eq:completecost} there exists a uniformly bounded, uniformly coercive quadratic functional $V(s,z,i)=\ip{P_i(s)z}z$ satisfying, for every initial time $s$, mode $i$ and phase point $z$,
\begin{equation}\label{eq:completedec}
\begin{aligned}
 &\E_{s,i,z} V(t,z(t),\sigma(t))-V(s,z,i)
     =-\E_{s,i,z}\int_s^t w(u)\dd u,&& t\ge s .
 \end{aligned}
\end{equation}
\item For some such weights there exists a uniformly bounded nonnegative quadratic functional satisfying~\eqref{eq:completedec} with $\le$ in place of equality for every initial time, mode and phase point.
\end{enumerate}
In (ii) the functional is unique among uniformly bounded quadratic solutions, weak-star continuous in its operator coefficients and independent of $s$ for time-invariant data. It is given by
\[
 V(s,z,i)=\E_{s,i,z}\int_s^\infty w(u)\dd u .
\]
\end{theorem}
\begin{proof}
For the autonomous systems the covariance semigroups follow from~\cref{prop:ret,prop:measure,prop:neutral} and Section~\ref{sec:markov}. More explicitly, for a given realization of the chain, we concatenate the successive solutions on the common phase space. For retarded equations, the use of a common history interval ensures that all the delayed values needed after a switch are available. For the neutral equations, a switch from mode $i$ to mode $j$ leaves $(y,x_t)$ unchanged. Indeed, the new value of $x$ at the switching instant has no effect on the history in $L^2$. By~\cref{prop:neutral}, the solution in mode $j$ can be initialized at any point in $\ms$. In particular, the phase point need not satisfy the compatibility condition defining $D(A_j)$. The covariance generator has domain $\prod_i D(\G_i)$ by Section~\ref{sec:markov} since the switching operator is bounded.

For~\eqref{eq:neu2} with mode-dependent matrices, we can also construct the solution by the method of steps, as in~\cite[eq.~(2.7)]{KKMMM03}. Indeed, on each successive interval of length $h$, $x(t-h)$ is already known almost everywhere. We solve the linear It\^o equation for $y$, using the left limits of the chain in the stochastic integrals, and let $x(t)=y(t)+D_{\sigma(t)}x(t-h)$ almost everywhere. The resulting solution is adapted to the joint filtration of the chain and the Wiener processes and, by uniqueness on each interval, coincides with the one obtained by concatenation.

The conditional second moment on a horizon of length $T$ is bounded by $c_T^{k+1}\norm z^2$ for $k$ switches, where $c_T\ge1$ bounds the fixed-mode estimates. The switch count is dominated by a Poisson variable of parameter $T\max_i(-\lambda_{ii})$, so the bound is integrable. The conditional covariance is a product of strongly continuous operators, measurable in the switching times. Conditioning on the first switch gives strong continuity at zero since the contribution of paths with a switch tends to zero. For~\eqref{eq:switch} we use~\cref{lem:switch}.

Assume first that (i) holds. Let $B=\sum_d B_d$ and introduce the history weight
\begin{equation}\label{eq:completeweight}
\begin{aligned}
 &W(\theta)=\sum_{d\in\mathcal D_h}\ind_{\{\theta>-d\}}B_d
              -\frac{h+\theta}{h}B,&& -h<\theta<0 .
 \end{aligned}
\end{equation}
Let us now define
\[
 F(\varphi)=\int_{-h}^0\varphi(\theta)^* W(\theta)\varphi(\theta)\dd\theta.
\]
A change of variables in each integral yields
\begin{equation}\label{eq:completebalance}
 F(x_t)-F(x_s)=\int_s^t\left(\frac1h\int_{-h}^0x(u+\theta)^*B x(u+\theta)\dd\theta
                    -\sum_d x(u-d)^*B_d x(u-d)\right)\dd u .
\end{equation}
Indeed, differentiating the integral over the last $d$ units of time yields the difference between the current and delayed quadratic forms. With the linear weight $(h+\theta)/h$, the delayed term is replaced by the average over the history interval. The current terms therefore cancel, which is particularly useful in the neutral case. The integral identity follows from the Fubini theorem for locally square integrable paths.

Let $\widehat P_i(s)$ be the bounded cost operator in~\eqref{eq:timecost} with the same bounded weight $\widehat Q=\diag(Q_0,\mathcal M_{Q_2+B/h})$ in each mode. By~\eqref{eq:completebalance} and decay of the expected squared norm of the phase point,
\begin{equation}\label{eq:completeP}
\begin{aligned}
 &V(s,z,i)=\ip{\widehat P_i(s)z}z+F(\varphi),&& z=(r,\varphi).
 \end{aligned}
\end{equation}
This proves boundedness and~\eqref{eq:completedec}. Although $W$ may be indefinite, the infinite-horizon cost is nonnegative. Taking $t$ to infinity in~\eqref{eq:completedec} gives uniqueness. Time translation gives stationarity in the autonomous case. In the time-varying case weak-star continuity follows by splitting~\eqref{eq:timecost} over $[s,s+\delta]$. The first integral is $O(\delta)$ on each fixed datum and $\U(s+\delta,s)Z\to Z$ uniformly in $s$ for fixed $Z$ by~\cref{lem:switch}.

To prove uniform coercivity, let $b>0$ satisfy $B_h\succeq b I_n$. The contribution of the delay $h$ over $[s,s+h]$ gives $V(s,z,i)\ge b\norm\varphi_2^2$. For $z=Jr=(r,0)$ the integral of the first term of~\eqref{eq:completecost} over a sufficiently short interval gives $V(s,Jr,i)\ge a|r|^2$ for some $a>0$ independent of $s,i$. Indeed, by strong continuity in the autonomous case and by~\cref{lem:switch} otherwise, the second moment converges to its initial value uniformly in $s$ on those data. The convergence is uniform for $|r|=1$ since the initial moments lie in a fixed finite-dimensional space. With $C=\sup_{s,i}\norm{P_i(s)}$, the triangle inequality for the seminorm $V^{1/2}$ gives
\[
 \sqrt a |r|\le V(s,z,i)^{1/2}+\sqrt C \norm\varphi_2
 \le (1+\sqrt{C/b})V(s,z,i)^{1/2}.
\]
This proves (ii). The implication from (ii) to (iii) is immediate. Assume now that (iii) holds. We omit the nonnegative terminal value and use the fact that $w(u)\ge q\norm{z(u)}_{\ms}^2$ almost everywhere for some $q>0$. The resulting uniform integral estimate extends from single-mode rank-one moments to $\X$ by spectral decomposition and~\eqref{eq:base}. Applying~\cref{th:hybrid} without prescribed impulses proves (i).
\end{proof}
In the autonomous case, the decrease of the functional can also be expressed in terms of the generator of the deterministic system.
\begin{corollary}\label{cor:completeform}
For the autonomous systems in~\cref{th:complete}, exponential mean-square stability is also equivalent to the existence, for every choice of the weights, of bounded coercive operators $P_i$ satisfying
\begin{equation}\label{eq:completeform}
 \begin{aligned}
 2\ip{P_i z}{A_i z}
 &+\sum_\ell\ip{P_i JC_{\ell i}z}{JC_{\ell i}z}
       +\sum_j\lambda_{ij}\ip{P_jz}z\\
 &=-r^*Q_0r-\sum_d\varphi(-d)^*B_d\varphi(-d)
       -\int_{-h}^0\varphi^*Q_2\varphi\dd\theta,&& z\in D(A_i).
 \end{aligned}
\end{equation}
Equivalently, one can require the inequality $\le$ for some such weights and bounded nonnegative $P_i$. Here $A_i,C_{\ell i}$ are the drift and observation operators in the corresponding mode. In particular, the compatibility condition in mode $i$ in the neutral case is $\varphi(0)=r+D_i\varphi(-h)$.
\end{corollary}
\begin{proof}
In the stable case apply~\cref{th:adm,lem:core,th:dual} and the bounded switching perturbation to $\widehat P$ in~\eqref{eq:completeP}. The correction $\diag(0,\mathcal M_W)$ annihilates $J$ and is independent of the mode. Its only contribution is
\[
 2\int_{-h}^0\varphi^*W\varphi'\dd\theta
 =\frac1h\int_{-h}^0\varphi^*B\varphi\dd\theta-\sum_d\varphi(-d)^*B_d\varphi(-d).
\]
There is no term at zero since $W(0^-)=0$. In particular, no term involving $D_i$ arises from the correction. Moreover, the contribution of the correction to the switching term vanishes since $\sum_j\lambda_{ij}=0$. This gives the equality. Conversely, dropping the point penalties from the inequality gives the bounded-weight test of~\cref{th:dual} by the positive approximation of~\cref{lem:core} in each mode. Once stability holds, subtracting the correction from any solution of the equality gives the unique bounded solution for $\widehat Q$.
\end{proof}

\subsection{Construction for retarded and neutral equations}\label{sec:completeblocks}

Let us first consider the case of a single autonomous mode in~\cref{th:complete} and assume exponential mean-square stability. With the weight $\widehat Q$ in~\eqref{eq:completeP}, we solve~\eqref{eq:smallP} for $Y=J^*\widehat P J=J^*PJ$. Denote the deterministic trajectory by $(r_d(t),x_{d,t})$ and its observations by $b_\ell(t)=C_\ell(r_d(t),x_{d,t})$, understood as square integrable functions of time. By~\cref{cor:compute} and~\eqref{eq:completebalance},
\begin{equation}\label{eq:completeconstruct}
 \begin{aligned}
 V(z)={}&\int_{-h}^0\varphi(\theta)^*
 \left((h+\theta)Q_2+\sum_{d: \theta>-d} B_d\right)\varphi(\theta)\dd\theta\\
 &+\int_0^\infty\left[r_d(t)^*Q_0r_d(t)+x_d(t)^*(hQ_2+B)x_d(t)
            +\sum_\ell b_\ell(t)^*Yb_\ell(t)\right]\dd t .
 \end{aligned}
\end{equation}
Indeed, every future value of $x_d$ contributes to the window cost for a duration $h$ and to each delayed cost once. Formula~\eqref{eq:completeconstruct} also gives the cross term and the history block by polarization. In the neutral case the distinction between $r_d$ and $x_d$ is essential.

\begin{proposition}\label{prop:completeblocks}
Assume exponential mean-square stability. Let
\[
 R_b(\theta)=(h+\theta)Q_2+\sum_{d:\theta>-d}B_d.
\]
The following statements hold for the history block of~\eqref{eq:completeconstruct}.
\begin{enumerate}
\item For the retarded system of~\cref{prop:measure}, define $L_\ell:L^2(-h,0;\R^n)\to L^2(0,\infty;\R^n)$ by
\[
 (L_\ell\varphi)(t)=\int_{[-h,0]}\nu_\ell(\dd\theta)\widetilde\varphi(t+\theta),
\]
where $\widetilde\varphi$ is the zero extension of $\varphi$. The history block is the sum of a Hilbert--Schmidt operator and
\begin{equation}\label{eq:measureblock}
 \mathcal M_{R_b}+\sum_\ell L_\ell^*\mathcal M_Y L_\ell .
\end{equation}
For~\eqref{eq:ret} only the point delays need be retained in $L_\ell$ modulo Hilbert--Schmidt operators. If each channel contains at most one distinct point delay, the resulting operator is multiplication by
\[
 R_b(\theta)+\sum_{\ell,j: \theta>-h_j} C_{\ell j}^*Y C_{\ell j},
\]
where coefficients at coincident delays are combined first.
\item For the neutral system~\eqref{eq:neu2}, $r(D)<1$. The history block is the sum of a Hilbert--Schmidt operator and multiplication by $R_b(\theta)+N$, where $N$ is the unique solution of
\begin{equation}\label{eq:neutralstein}
 N=D^*ND+D^*(hQ_2+B)D+\sum_\ell C_{1\ell}^*Y C_{1\ell}.
\end{equation}
\end{enumerate}
In both cases the cross block is represented by a square integrable matrix kernel.
\end{proposition}
\begin{proof}
Let $r(0)=0$. We consider the operators mapping the initial history $\varphi$ to the corresponding trajectories in $L^2$ over the positive real axis. The map to $r_d$ is Hilbert--Schmidt. Indeed, at each $t$ the range has dimension at most $n$ and the squared operator norm is bounded by $M e^{-\alpha t}$ by deterministic exponential stability. Summing the squared images of an orthonormal basis and integrating gives the bound $nM/\alpha$. A product of bounded operators with one Hilbert--Schmidt factor is Hilbert--Schmidt. The assertion on the cross block follows from its finite-dimensional range.

In the retarded case $x_d=r_d$. By~\eqref{eq:measure}, both the observation of the zero-extended future and $L_\ell$ are bounded on their respective time spaces. Hence, the difference between the operator mapping the initial history to $b_\ell$ and $L_\ell$ is Hilbert--Schmidt. Expanding~\eqref{eq:completeconstruct} yields~\eqref{eq:measureblock}. For an $L^2$ density $D_\ell$ the direct kernel is $D_\ell(v-t)\ind_{\{-h<v-t<0\}}$ for $-h<v<0$, $t>0$, with $D_\ell$ extended by zero. Its squared integral is bounded by $h\norm{D_\ell}_{L^2}^2$ using the Frobenius norm. A single point observation gives the asserted multiplier by changing variables. Two distinct points in the same channel may give translations, as shown in~\cref{ex:shift}.

For the neutral equation, identify the interval $[(k-1)h,kh)$ with $[-h,0)$ by writing $t=kh+\theta$, $k\ge1$. Iterating the difference equation gives
\[
 x_d(kh+\theta)=D^k\varphi(\theta)
       +\sum_{j=0}^{k-1}D^j r_d((k-j)h+\theta) .
\]
For each fixed $k$ the sum defines a Hilbert--Schmidt operator. Testing the segment at $kh$ on histories $e_m(\theta)a$, where $(e_m)$ is a scalar orthonormal sequence and $|a|=1$, and letting $m\to\infty$ gives $|D^ka|\le M_1e^{-\alpha_1kh}$ by stability of the deterministic phase semigroup. This proves $r(D)<1$. Hence, the series of right translations weighted by $D^j$ converges in operator norm. Composing the Hilbert--Schmidt operator $\varphi\mapsto r_d$ with this series yields a Hilbert--Schmidt operator on the whole time interval $[0,\infty)$.

It follows that, up to Hilbert--Schmidt terms, the maps to $x_d(t)$ and $x_d(t-h)$ on interval $k$ act by $D^k$ and $D^{k-1}$, respectively. Their contributions in~\eqref{eq:completeconstruct} give
\[
 N=\sum_{j\ge0}(D^j)^*
 \left(D^*(hQ_2+B)D+\sum_\ell C_{1\ell}^*Y C_{1\ell}\right)D^j .
\]
This series converges and solves~\eqref{eq:neutralstein}. Iterating the homogeneous equation proves uniqueness.
\end{proof}

In particular, when the history block is the sum of a multiplier and a Hilbert--Schmidt operator, the functional is given by
\begin{equation}\label{eq:fullquadratic}
 \begin{aligned}
 V(r,\varphi)={}&r^*Yr+2r^*\int_{-h}^0 P_1(\theta)\varphi(\theta)\dd\theta
      +\int_{-h}^0\varphi(\theta)^*R(\theta)\varphi(\theta)\dd\theta\\
 &+\int_{-h}^0\int_{-h}^0\varphi(\theta)^*P_2(\theta,\eta)\varphi(\eta)\dd\eta\dd\theta ,
 \end{aligned}
\end{equation}
where $P_2(\theta,\eta)=P_2(\eta,\theta)^*$ almost everywhere. In this representation, $P_1$ and $P_2$ are square integrable matrix-valued functions whereas $R$ is essentially bounded. No differentiability assumption on these functions is needed at this stage. For general measures one retains the observation term in~\eqref{eq:measureblock} separately.

For comparison, the deterministic single-delay criterion of~\cite[Theorem~5.2.9]{Briat15delay} uses the four terms in~\eqref{eq:fullquadratic} with differentiable kernels on continuous histories. In the notation of that theorem, $(P,Q,R,S)$ correspond to $(Y,P_1,P_2,R)$, respectively. Finite-dimensional conditions based on polynomial approximations of complete functionals for distributed delays are developed in~\cite{SGA15}. For stochastic equations the choice of a kernel parametrization also depends on the way the delayed values enter the diffusion. In particular, the translation in~\cref{ex:shift} cannot be approximated in operator norm by integral operators with square integrable kernels.

For example, consider~\eqref{eq:neutral} with $2a>\sigma^2$, $|d|<1$ and $\mathcal D_h=\{h\}$. With $y(0)=0$, one has $y(t)=0$ and $x(kh+\theta)=d^k\varphi(\theta)$ for $k\ge1$. Hence, the history block is exactly multiplication by
\[
 (h+\theta)Q_2+B_h+\frac{d^2}{1-d^2}(hQ_2+B_h).
\]
In particular, even in the absence of delayed diffusion the neutral difference equation contributes to the multiplier. The last term comes from the propagated initial history in the reconstruction of $x$ from $y$. Changing the variable penalized in the cost also affects the multiplier, as we now show.

\paragraph{Relation with the neutral delay Lyapunov matrix.}
In the neutral case, the cost in~\eqref{eq:completecost} penalizes the difference variable $y(t)$ whereas the one in~\cite[Theorem~6.10]{Kharitonov2013} penalizes $x(t)$. To make the comparison precise, consider~\eqref{eq:neu2} without noise, assume exponential stability, take $\mathcal D_h=\{h\}$ and replace $y(t)^*Q_0y(t)$ by $x(t)^*Q_0x(t)$. Expanding $A_0y(t)+A_1x(t-h)$ gives the matrices $A_0$ and $A_1-A_0D$ in the notation of~\cite[eq.~(6.1)]{Kharitonov2013}. For compatible piecewise $C^1$ histories this gives the cost of~\cite[Section~6.9]{Kharitonov2013} with $W_0=Q_0$, $W_1=B_h$ and $W_2=Q_2$. For the construction of the Lyapunov matrix in the single-delay case, see also~\cite{Kharitonov05N}.

Let $W_x=Q_0+B_h+hQ_2$. Changing the order of integration as in~\eqref{eq:completeconstruct} gives the initial history term with weight $R_b$ and the future integral of $x_d(t)^*W_x x_d(t)$. Hence, the additional multiplier is
\[
\begin{aligned}
 &N_x=\sum_{k\ge1}(D^k)^*W_x D^k=-D^*P_KD,&&
 P_K-D^*P_KD=-W_x .
 \end{aligned}
\]
Indeed, $P_K=-\sum_{k\ge0}(D^k)^*W_xD^k$ since $r(D)<1$. This recovers precisely the term $-D^*P_KD$ in~\cite[eqs.~(6.10) and~(6.34)]{Kharitonov2013}. For the deterministic equation with the difference coordinate in the cost, the $Q_0$ term acts only on $r_d$ and hence contributes a Hilbert--Schmidt operator to the history block. In the stochastic case $Q_0$ also enters $Y$ through~\eqref{eq:smallP}. As a result, the last term of~\eqref{eq:neutralstein} can depend on $Q_0$ whenever the diffusion involves the delayed state.

The two choices of the finite-dimensional cost give equivalent bounds when $B_h\succ0$. Indeed, the change from $(x(t),x(t-h))$ to $(y(t),x(t-h))$ is invertible. This observation concerns quadratic forms integrated in time. Pointwise reconstruction of $x(t)$ from arbitrary initial data in $\ms$ is still subject to the restriction discussed in Section~\ref{sec:neutral}. In particular, in the preceding scalar example with $\sigma=0$, charging $x$ in place of $y$ adds $d^2Q_0/(1-d^2)$ to the multiplier.

\subsection{Quadratic costs for Markovian switching delays}

For~\eqref{eq:switch}, the value of the state at the largest delay $h$ need not coincide with the delayed value used by the active mode. We first consider a penalty on the latter and show why the resulting functional may fail to be coercive in some modes. We then combine both penalties in~\cref{cor:switchcomplete}.

In order to determine the form of the cost operator, we first assume that~\eqref{eq:switch} is uniformly exponentially stable in mean square. In~\cref{th:reverse}, we shall conversely deduce stability from the existence of a solution to a Lyapunov inequality. Let $Q_0,Q_2\succ0$, $Q_1\succeq0$ be fixed symmetric matrices. Along a trajectory, we let
\[
 \ell_u(x,i)=x(u)^*Q_0x(u)+x(u-h_i)^*Q_1x(u-h_i)
      +\int_{-h}^0x(u+\theta)^*Q_2 x(u+\theta)\dd\theta .
\]
The second term is integrated with respect to time. Hence, its definition does not require the evaluation of an arbitrary element of $L^2$ at a prescribed point. Let us define
\begin{equation}\label{eq:cost}
 V^\star(s,z,i)=\E_{s,i,z}\int_s^\infty\ell_u(x,\sigma(u))\dd u .
\end{equation}
For example, the integrated delayed square satisfies
\[
 \E_{s,i,z}\int_s^\infty |x(u-h_{\sigma(u)})|^2\dd u
 \le \sum_{j=1}^N\left(\norm\varphi_2^2+
             \int_s^\infty\E_{s,i,z}|x(u)|^2\dd u\right).
\]
Here we used~\eqref{eq:shift} for each delay separately. Stability bounds the right-hand side and the other two contributions to the cost by a constant times $\norm z^2$, uniformly in $s$ and $i$. Hence, $V^\star$ is a nonnegative quadratic form represented by operators $P_i(s)$ uniformly bounded in $s$ and $i$. For the finite-horizon cost operators $W_{s,t}$, defined by the same pairing with integration up to $t$, conditioning gives
\begin{equation}\label{eq:costid}
 P(s)=\U(t,s)^*P(t)+W_{s,t}.
\end{equation}
For $Q_1=0$ this is~\eqref{eq:integral} with $Q_i=\diag(Q_0,\mathcal M_{Q_2})$. For nonzero $Q_1$ the observation is unbounded on $\ms$, although $W_{s,t}$ is bounded. Decay implies uniqueness among bounded solutions of~\eqref{eq:costid}. In fact, for fixed $z$ and $\delta<\min_j h_j$ the cost over $[s,s+\delta]$ is bounded independently of $s$ by
\[
 c\left(\delta\norm z^2+\sum_j\int_{-h_j}^{-h_j+\delta}|\varphi(\theta)|^2\dd\theta\right).
\]
This follows from~\cref{lem:switch} and the fact that all delayed values on this interval come from the initial history. Pairing~\eqref{eq:costid} at $t=s+\delta$ with $E_i(zz^*)$ and using the uniform-in-$s$ estimate for these fixed data in~\cref{lem:switch} shows that the difference of the two cost pairings at $s$ and $s+\delta$ tends to zero uniformly in $s$. By density and uniform boundedness, $P$ is weak-star continuous. In particular, $J^*P_i(\cdot)J$ is continuous in matrix norm even before imposing right continuity of the rates.

\paragraph{Representation by deterministic switched trajectories.}
For a given realization of the Markov chain, let $d$ denote the solution of the deterministic drift equation with the same initial data as $x$. Let $P_0^j(u)=J^*P_j(u)J$. For $j=\sigma(u)$ set
\[
 b_\ell(u)=C_{0\ell j}(u)d(u)+C_{1\ell j}(u)d(u-h_j).
\]
In particular, $d$ coincides with the prescribed history before $s$. In what follows, $\E_\sigma$ denotes the expectation with respect to the Markov chain starting in mode $i$ at time $s$.

\begin{lemma}\label{lem:earliest}
The infinite-horizon cost obeys
\begin{equation}\label{eq:earliest}
 V^\star(s,z,i)=\E_\sigma\int_s^\infty
 \left(\ell_u(d,\sigma(u))+
      \sum_\ell b_\ell(u)^*P_0^{\sigma(u)}(u)b_\ell(u)\right)\dd u .
\end{equation}
\end{lemma}
\begin{proof}
Let us first consider a finite terminal time $T>s$ and condition on the entire trajectory of the Markov chain. The Wiener processes are still independent standard Wiener processes under this conditioning. Throughout this proof, $\E_W$ denotes the corresponding expectation. Denote by $F(t,v)$ the current component of the deterministic solution from $(I_n,0)$ at time $v$ and set $F(t,v)=0$ for $t<v$. By the method of steps, this is a measurable function of its arguments and the path, bounded on $s\le v\le t\le T$ uniformly in the path. We let
\[
\begin{aligned}
 &B_\ell(u)f=C_{0\ell j}(u)f(u)+C_{1\ell j}(u)f(u-h_j),&& j=\sigma(u).
 \end{aligned}
\]
Here $B_\ell(u)$ acts on a trajectory and all identities involving its delayed value are understood almost everywhere in $u$.

\emph{Step 1. Equation for the second-order moments of the diffusion coefficients.}
Variation of constants gives
\[
 x(t)=d(t)+\sum_k\int_s^t F(t,v)B_k(v)x\dd W_k(v).
\]
Indeed, substitute the integrated deterministic drift equation for $F(t,v)$ into the right-hand side. Interchanging the time integral and the stochastic integral recovers the drift of~\eqref{eq:switch}. This interchange is justified by the bound on $F$,~\eqref{eq:shift} and the finite-time estimate of~\cref{lem:switch}. It is important here that we have conditioned on the entire trajectory of the chain since $F(t,v)$ may depend on the modes visited after $v$.

Let $H_\ell(u,v)=B_\ell(u)F(\cdot,v)$, with the convention just introduced for $F$ before $v$. Applying $B_\ell(u)$ to the above representation gives
\[
 B_\ell(u)x=b_\ell(u)+\sum_k\int_s^u H_\ell(u,v)B_k(v)x\dd W_k(v).
\]
Note that $H_\ell(u,v)$ includes the term $C_{1\ell j}(u)F(u-h_j,v)$ when $v\le u-h_j$. We define the symmetric matrices
\[
\begin{aligned}
 &Y(u)=\sum_\ell\E_W[(B_\ell(u)x)(B_\ell(u)x)^*],
 && Y_d(u)=\sum_\ell b_\ell(u)b_\ell(u)^* .
 \end{aligned}
\]
By the It\^o isometry,
\begin{equation}\label{eq:volty}
 Y(u)=Y_d(u)+\int_s^u\sum_\ell H_\ell(u,v)Y(v)H_\ell(u,v)^*\dd v .
\end{equation}
Both $Y$ and $Y_d$ are integrable. In particular,~\eqref{eq:volty} does not require us to assign a value to the initial history at any prescribed point.

\emph{Step 2. Dual equation.}
Let $L_T(v)$ denote the deterministic cost matrix defined by
\[
\begin{aligned}
 &a^*L_T(v)a=\int_v^T \ell_u(F(\cdot,v)a,\sigma(u))\dd u,&& a\in\R^n .
 \end{aligned}
\]
By the isometry applied to the three terms of the cost and Fubini's theorem,
\begin{equation}\label{eq:voltcost}
 \E_W\int_s^T\ell_u(x,\sigma(u))\dd u
 =\int_s^T\ell_u(d,\sigma(u))\dd u+
  \int_s^T\tr(L_T(v)Y(v))\dd v .
\end{equation}
For instance, the delayed square contributes the matrix
\[
 \int_v^T F(u-h_{\sigma(u)},v)^*Q_1F(u-h_{\sigma(u)},v)\dd u
\]
to $L_T(v)$. The convention $F(t,v)=0$ for $t<v$ accounts for the entire part of the window preceding $v$.

Let us now consider the backward integral equation
\[
 M_T(v)=L_T(v)+\int_v^T\sum_\ell H_\ell(u,v)^* M_T(u) H_\ell(u,v)\dd u .
\]
It has a unique bounded solution. Indeed, the $k$th iterate of the integral operator has norm at most $c_T^k(T-s)^k/k!$ by integration over the ordered simplex. Successive approximations starting at zero also show that $M_T$ is nonnegative and depends only on the part of the path from $v$ to $T$. Pairing the equation with $Y$ and using~\eqref{eq:volty} yields
\[
 \int_s^T\tr(L_T(v)Y(v))\dd v
 =\int_s^T\tr(M_T(v)Y_d(v))\dd v .
\]
All the interchanges are justified by the boundedness of the kernels and the integrability of $Y$.

\emph{Step 3. Identification of the matrix $M_T$.}
We apply the preceding calculation starting at $v$ from $Ja=(a,0)$. The deterministic trajectory is $F(\cdot,v)a$ and the deterministic observations are $H_\ell(u,v)a$. Its conditional stochastic cost is therefore
\[
 a^*L_T(v)a+\int_v^T\sum_\ell
 a^*H_\ell(u,v)^*M_T(u)H_\ell(u,v)a\dd u=a^*M_T(v)a .
\]
In particular, $M_T(v)$ is the current block of the conditional cost for the prescribed future path. This derivation uses the integral representative of the backward equation and applies also when the starting time varies inside the outer integral.

Finally, $b_\ell(v)$ depends only on the path up to $v$. By the Markov property, the conditional expectation of $M_T(v)$ given this past is the current block of the cost operator with initial time and mode $(v,\sigma(v))$ and terminal time $T$. Hence, after applying duality in~\eqref{eq:voltcost}, we can replace $M_T(v)$ by this conditional expectation. The finite-horizon cost matrices increase in the positive semidefinite order to $P_0^j(v)$ by~\eqref{eq:cost}. Monotone convergence on both sides gives~\eqref{eq:earliest}.

\end{proof}

\subsection{The multiplication operator in the history block}

\begin{theorem}[Structure of the history block]\label{th:structure}
Assume that~\eqref{eq:switch} is uniformly exponentially stable in mean square and that $Q_0,Q_2\succ0$, $Q_1\succeq0$. Then, the operator representing~\eqref{eq:cost} has the form
\begin{equation}\label{eq:blocks}
 P_i(s)=\begin{bmatrix}P_0^i(s)&P_1^i(s)\\ P_1^i(s)^*&\mathcal M_{R^i(s,\cdot)}+P_2^i(s)\end{bmatrix},
\end{equation}
where $P_1^i$ and $P_2^i$ have square-integrable matrix kernels. In particular $P_2^i$ is Hilbert--Schmidt. Writing $v_j=s+\theta+h_j$, one has almost everywhere
\begin{align}
 R^i(s,\theta)&=(h+\theta)Q_2+
       \sum_{j: \theta>-h_j}\Pi_{ij}(s,v_j)\Gamma_j(v_j),\label{eq:R}\\
 \Gamma_j(v)&=Q_1+\sum_\ell C_{1\ell j}(v)^*P_0^j(v)C_{1\ell j}(v).\notag
\end{align}
The multiplier is uniquely determined up to null sets. Here an operator between Hilbert spaces is Hilbert--Schmidt if the sum of the squared norms of its images of an orthonormal basis is finite. For the history space this is equivalent to having a square integrable matrix kernel.
\end{theorem}
\begin{proof}
Let $F(t,v)$ be the deterministic response introduced in the proof of~\cref{lem:earliest}. The deterministic trajectory from $z=(r,\varphi)$ for $t\ge s$ satisfies
\begin{equation}\label{eq:driftrep}
 d(t)=F(t,s)r+\sum_j\int_{-h_j}^0
    F(t,v_j)\ind_{\{\sigma(v_j)=j\}} A_{1j}(v_j)\varphi(\theta)\dd\theta .
\end{equation}
Indeed, the above expression is obtained by considering each observation of the initial history as an input to the drift equation and changing the integration variable from the observation time to $\theta$. Conditional expectation over the Wiener processes in the stochastic equation from $Je_k$ at $v$ gives the deterministic response $F(t,v)e_k$. Applying the conditional Jensen inequality, using uniform exponential mean-square stability and summing over the coordinate vectors yields
\[
\begin{aligned}
 &\E_\sigma[\norm{F(t,v)}^2\mid \sigma(v)=j]\le C e^{-\alpha(t-v)},&& t\ge v,
 \end{aligned}
\]
with the conditional expression interpreted using the chain restarted at $(v,j)$. Hence, each integral kernel in~\eqref{eq:driftrep} is square integrable over the chain, $t\ge s$ and the history variable. Let $\mathbb P_\sigma$ be the law of the chain on its path space $\Omega_\sigma$. For $r=0$, the map
\[
 \varphi\mapsto d\in L^2([s,\infty)\times\Omega_\sigma,\dd t\otimes\dd\mathbb P_\sigma;\R^n)
\]
is therefore Hilbert--Schmidt.

Future shifted observations are bounded maps of that output space into itself, by summing the shifted integrals over finitely many delays. Direct observations of the initial history are bounded from the history space into the output space by the same estimate. For the window cost, changing the order of integration gives
\begin{align*}
 &\int_s^\infty\int_{-h}^0 d(u+\theta)^*Q_2d(u+\theta)\dd\theta\dd u\\
 &=h\int_s^\infty d(v)^*Q_2d(v)\dd v+
        \int_{-h}^0(h+\theta)\varphi(\theta)^*Q_2\varphi(\theta)\dd\theta .
\end{align*}
Indeed, each future value belongs to a window for a time interval of length $h$, whereas a value at $s+\theta<s$ remains in the window for a duration $h+\theta$. In every other term of~\eqref{eq:earliest}, a product containing at least one future factor gives a Hilbert--Schmidt operator in the history block, by the ideal property and boundedness of the weights. More explicitly, if $T$ maps the history to the future drift trajectory, $S$ denotes the map to a direct observation of the initial history and $W$ is a bounded weight, then $T^*WT$, $T^*WS$ and $S^*WT$ are Hilbert--Schmidt. No such conclusion follows for $S^*WS$. The only remaining squares involve a single direct observation at each time, since in each mode all delayed coefficients in~\eqref{eq:switch} use the same delay. For each mode $j$ its coefficient is $\Gamma_j(u)$, with probability $\Pi_{ij}(s,u)$. The change $u=s+\theta+h_j$ yields~\eqref{eq:R}. The cross block has finite-dimensional output and hence an $L^2$ kernel. Finally, a nonzero matrix multiplier on a nonatomic interval is never compact. Indeed, choose a coordinate vector on which its norm is bounded below on a set of positive measure and take normalized indicators of disjoint subsets there. This proves uniqueness.
\end{proof}

\subsection{Coercivity of the Lyapunov--Krasovskii functional}

We can now determine when the functional associated with~\eqref{eq:cost} is coercive. As we shall see, the functional is strictly positive for every nonzero phase point, but a uniform lower bound on the unit sphere need not exist. We first fix the initial time and mode.

\begin{corollary}\label{cor:coerc}
Under the assumptions of~\cref{th:structure}, let $s\ge0$ and $i$ be given. Then $P_i(s)$ is coercive if and only if there exists $\epsilon>0$ such that
\begin{equation}\label{eq:coercR}
\begin{aligned}
 &R^i(s,\theta)\ge\epsilon I_n&&\text{for almost all }\theta\in(-h,0).
 \end{aligned}
\end{equation}
If the matrices $\Gamma_j$ are right-continuous at $s$, this is equivalent to
\[
 h_i=h\text{ and }
 Q_1+\sum_\ell C_{1\ell i}(s)^*P_0^i(s)C_{1\ell i}(s)\succ0 .
\]
\end{corollary}
\begin{proof}
First, observe that $P_i(s)$ has trivial kernel. Indeed, by $Q_0,Q_2\succ0$, the cost dominates a positive multiple of the integral of the expected squared norm of the phase point. This integrand is continuous at the initial time by~\cref{lem:switch} and its initial value is $\norm z^2$.

Let $P_i(s)\ge cI_{\ms}$ for some $c>0$. If $R^i(s,\cdot)\ge cI_n$ fails on a set of positive measure, then, by taking a countable dense subset of the unit sphere, one can find a unit vector $a$, a $\delta>0$ and a set of positive measure on which $a^*R^i(s,\cdot)a\le c-\delta$. By choosing pairwise disjoint subsets of positive measure and multiplying their normalized indicator functions by $a$, we obtain an orthonormal sequence of histories. By compactness, their quadratic forms associated with $P_2^i(s)$ tend to zero. Taking the current coordinate equal to zero gives a contradiction.

Conversely, under~\eqref{eq:coercR}, $P_i(s)$ is the sum of the coercive operator $\diag(I_n,\mathcal M_{R^i})$ and a compact operator by~\eqref{eq:blocks}. If there were unit vectors $z_k$ such that $\ip{P_i(s)z_k}{z_k}\to0$, then
\[
 \norm{P_i(s)z_k}^2\le\norm{P_i(s)}\ip{P_i(s)z_k}{z_k}\to0.
\]
Since the sequence $(z_k)$ is bounded, it admits a weakly convergent subsequence. By weak lower semicontinuity of the nonnegative quadratic form, its limit belongs to the kernel of $P_i(s)$ and is therefore zero. The image of this subsequence under the compact part therefore converges to zero in norm. This contradicts the lower bound on the diagonal part.

For the last statement, the first term in~\eqref{eq:R} bounds $R^i$ from below uniformly outside every neighborhood of $-h$. Near $-h$ only modes $j$ satisfying $h_j=h$ contribute to the sum. Since $\Pi_{ij}(s,s)=\ind_{\{i=j\}}$, the right limit at $-h$ is $\ind_{\{h_i=h\}}\Gamma_i(s)$. This proves the equivalence.
\end{proof}

For constant coefficients and rates, time translation leaves the cost unchanged and there are only finitely many operators $P_i$. Hence, coercivity in every mode implies a common lower bound. In the time-varying case the preceding argument alone gives no uniform lower bound with respect to $s$.

\subsection{Converse differential conditions on compatible histories}\label{sec:reverse}

For stochastic functional differential equations with regime switching, Nguyen and Yin~\cite{NguyenYin20} use the functional It\^o formula to obtain conditions for almost sure and $L^p$ stability. See also~\cite{YuanMao04} for robust stability and controllability conditions. For the linear system~\eqref{eq:switch} we shall use the representation of the cost by deterministic switched trajectories. The right derivative will be taken at a fixed compatible history. The resulting equation will then be used in both directions of the stability characterization.

In~\cref{prop:diff}, the time-dependent perturbation of the covariance generator is assumed to be bounded. In~\eqref{eq:switch}, the delay $h_i$ is fixed in each mode. However, the coefficients multiplying the delayed state in the diffusion may vary with time and the corresponding perturbation need not be bounded. For this reason, we use the deterministic trajectories in~\cref{lem:earliest} to derive a differential condition directly on compatible histories. This also avoids differentiating the stochastic segment or the kernels of the cost operator. We denote by $A_i(s)$ the operator~\eqref{eq:retgen} with the drift in~\eqref{eq:switch} at $s$, and put $C_{\ell i}(s)z=C_{0\ell i}(s)r+C_{1\ell i}(s)\varphi(-h_i)$. All these drift operators share the domain in~\eqref{eq:retgen}.

\begin{proposition}\label{prop:weakdelay}
In addition to the hypotheses of~\cref{th:structure}, suppose the coefficients and rates are right-continuous. For every $z=(r,\varphi)\in D(A_i(s))$ the cost operator satisfies
\begin{equation}\label{eq:weakdelay}
 \begin{aligned}
 \frac{\mathrm d^+}{\mathrm d s}\ip{P_i(s)z}z
 &+2\ip{P_i(s)z}{A_i(s)z}
 +\sum_\ell\ip{P_0^i(s)C_{\ell i}(s)z}{C_{\ell i}(s)z}
 +\sum_j\lambda_{ij}(s)\ip{P_j(s)z}z\\
 &=-r^*Q_0r-\varphi(-h_i)^*Q_1\varphi(-h_i)
            -\int_{-h}^0\varphi^* Q_2\varphi\dd\theta .
 \end{aligned}
\end{equation}
\end{proposition}
\begin{proof}
By the argument following~\eqref{eq:costid}, $P$ is weak-star continuous and the current blocks are continuous in norm. We decompose the integral in~\eqref{eq:earliest} at $s+\delta$. By the Markov property of the chain, the contribution of the integral over $[s+\delta,\infty)$ is the expectation of $V^\star$ evaluated at time $s+\delta$ along the solution of the \emph{deterministic switched} drift equation. For compatible $H^1$ data, on the event of no switch this state is $z+\delta A_i(s)z+o(\delta)$ in $\ms$. For the segment this follows by translation of the $H^1$ extension formed by joining the history to the drift solution. On paths with a switch the state converges to $z$ uniformly over those paths by bounded coefficients and continuity of the history. The probability of ending in $j\ne i$ is $\lambda_{ij}(s)\delta+o(\delta)$ and the probability of two or more switches is $O(\delta^2)$. Expanding the terminal pairing gives the drift and switching terms, using weak-star continuity. Dividing the running term by $\delta$ and passing to the limit by right continuity gives the cost and diffusion terms in~\eqref{eq:weakdelay}. Rearranging proves existence of the stated derivative.
\end{proof}

Under the stability assumption of~\cref{prop:weakdelay}, the cost is stationary for constant coefficients and rates by time translation. For periodic data it is periodic. In the stationary case with $Q_1=0$ the equation is exactly the generator test. For $Q_1\ne0$ it is an identity of forms on the state domain. A bounded nonnegative stationary solution of this form equation still implies stability by discarding the nonnegative point cost and applying~\cref{th:dual,lem:core,th:adm} with the switching perturbation.

\begin{theorem}\label{th:reverse}
Without assuming stability, suppose that the coefficients and rates in~\eqref{eq:switch} are bounded and right-continuous, with the piecewise continuity of the state coefficients specified in Section~\ref{sec:switch}. Let $Q_0,Q_2\succ0$ and $Q_1\succeq0$. The following statements are equivalent.
\begin{enumerate}
\item System~\eqref{eq:switch} is uniformly exponentially stable in mean square.
\item There exist uniformly bounded, nonnegative, weak-star continuous operators $P_i(s)$ satisfying~\eqref{eq:weakdelay} for all $s,i$ and compatible $H^1$ data, where $P_0^i(s)=J^*P_i(s)J$.
\item The same statement as in (ii) holds with equality in~\eqref{eq:weakdelay} replaced by $\le$.
\end{enumerate}
In (ii) and (iii) the scalar right derivatives in~\eqref{eq:weakdelay} are required to exist. Neither statement requires a kernel representation.
\end{theorem}
\begin{proof}
The implication (i) $\Rightarrow$ (ii) follows from~\cref{prop:weakdelay} and (ii) $\Rightarrow$ (iii) is immediate. Let us prove that (iii) implies (i). The main difficulty is that the stochastic segment need not belong to the domain of the drift operator at positive times. We therefore fix a realization of the Markov chain and apply the inequality along the deterministic trajectories. The resulting estimate will allow us to bound the stochastic cost on any finite time interval.

\emph{Step 1. Estimate along the switched drift.}
Let $V(s,z,i)=\ip{P_i(s)z}z$ and $z_d(u)=(d(u),d_u)$ for the phase point of the switched drift from $(s,z,i)$. Let us first consider compatible $H^1$ data. On each finite interval the history joined to the current trajectory is $H^1$. Indeed, the delayed values are bounded for such data by continuity and the method of steps, and the derivative of the current trajectory is bounded on that interval. Away from the switches the right derivative of $z_d(u)$ in $\ms$ is $A_{\sigma(u)}(u)z_d(u)$. This follows for the segment by translation of the joined $H^1$ trajectory and for the current component by right continuity of the coefficients.

On an interval in mode $j$ the product rule and (iii) give
\begin{align*}
 \frac{\mathrm d^+}{\mathrm d u}V(u,z_d(u),j)
 &\le -\ell_u(d,j)-\sum_\ell b_\ell(u)^*P_0^j(u)b_\ell(u)
       -\sum_k\lambda_{jk}(u)V(u,z_d(u),k).
\end{align*}
To establish the product rule, we subtract $V(u+\delta,z_d(u),j)$ in the forward difference and use the boundedness and weak-star continuity of $P_j$. The upper bound is right-continuous and integrable up to the end of the interval. We integrate the inequality as in the proof of~\cref{prop:diff}. At a switch from $j$ to $k$ the change is $V(u,z_d(u),k)-V(u,z_d(u),j)$. The expected sum of these changes on $[s,T]$ is
\[
 \E_\sigma\int_s^T \sum_k\lambda_{\sigma(u)k}(u)V(u,z_d(u),k)\dd u .
\]
This follows from the transition intensities and the zero row sums of the rate matrix. The integrands before multiplication by the rates are predictable when evaluated at the left limit of the mode, since $z_d$ is continuous and adapted. They are bounded for the given compatible data and horizon by the estimate for the drift. Hence, the rate terms cancel in expectation.

Dropping the nonnegative terminal cost yields
\begin{equation}\label{eq:detupper}
 V(s,z,i)\ge
 \E_\sigma\int_s^T\left(\ell_u(d,\sigma(u))+
                   \sum_\ell V(u,Jb_\ell(u),\sigma(u))\right)\dd u .
\end{equation}
The compatible data are dense in $\ms$ since one can approximate each history by smooth functions and correct their value at zero on an interval of arbitrarily small length. By the uniform finite-time drift estimate and~\eqref{eq:shift}, the right-hand side is a bounded quadratic form in $z$. Hence,~\eqref{eq:detupper} extends to all phase points. In particular, we can now apply the estimate to $Ja$, which fails to satisfy the compatibility condition whenever $a\ne0$.

\emph{Step 2. Comparison with the stochastic cost.}
Denote the expected stochastic cost up to $T$ by $V_T$. The finite-horizon calculation in~\cref{lem:earliest} uses only boundedness on finite intervals and gives equality in~\eqref{eq:detupper} with $V_T$ in place of $V$ on both sides. Observe that the functional in the integrand of~\eqref{eq:detupper} is only evaluated at phase points of the form $Ja=(a,0)$. Hence, it suffices to first compare $V_T$ and $V$ for initial conditions with zero history. The comparison for arbitrary initial conditions will then follow by substitution into the two integral relations. To this aim, let
\[
\begin{aligned}
 &m(s)=\max_i\sup_{|a|=1}
       \big(V_T(s,Ja,i)-V(s,Ja,i)\big)_+,&& s\le T ,
 \end{aligned}
\]
where $r_+=\max(r,0)$. This function is bounded and measurable. Indeed, the continuity argument following~\eqref{eq:costid} applies to $V_T$ on $[0,T]$ using the finite-time estimate of~\cref{lem:switch} in place of stability. For each fixed $a$ the difference is continuous in $s$, and the supremum can be taken over a countable dense subset of the unit sphere. For data $Ja$ the deterministic trajectory has zero initial history and $\sum_\ell |b_\ell(u)|^2\le c_T|a|^2$ almost everywhere, uniformly in the initial time and path. Subtracting~\eqref{eq:detupper} from the equality for $V_T$ gives
\[
 m(s)\le c_T\int_s^T m(u)\dd u .
\]
Iteration gives $m(s)\le \sup_{0\le v\le T}m(v)c_T^k(T-s)^k/k!$ for every $k$, whence $m=0$. By homogeneity, $V_T(u,Ja,j)\le V(u,Ja,j)$ for every $a,u,j$. Substitution of this bound into the finite-horizon equality for arbitrary initial data and application of~\eqref{eq:detupper} give $V_T(s,z,i)\le V(s,z,i)$. This argument needs only a finite-time bound on the deterministic responses from $Ja$.

Finally, $Q_0,Q_2\succ0$ imply $\ell_u(x,\sigma(u))\ge q\norm{z(u)}_{\ms}^2$ for some $q>0$ almost everywhere. Letting $T$ tend to infinity gives the uniform integral estimate in~\cref{th:hybrid} without resets, first on each positive rank-one tuple and then on $\X$ by~\eqref{eq:base}. This proves (i).
\end{proof}

In particular, a piecewise differentiable solution of the kernel equations below provides a stability test if the operators are nonnegative, uniformly bounded and weak-star continuous, and if the form equation holds with the right derivative also at the time break points. Solving the equations separately on each open interval does not ensure that the solutions agree at the break points.

\begin{corollary}[Complete functionals for Markovian switching delays]\label{cor:switchcomplete}
Under the coefficient assumptions of~\cref{th:reverse}, fix the weights of~\eqref{eq:completecost} and $Q_1\succeq0$. Uniform exponential mean-square stability of~\eqref{eq:switch} is equivalent to the existence of uniformly bounded, uniformly coercive, weak-star continuous $P_i(s)$ satisfying~\eqref{eq:weakdelay} with the additional term
\[
 -\sum_{d\in\mathcal D_h}\varphi(-d)^*B_d\varphi(-d)
\]
on the right-hand side. Equivalently, one can require the corresponding inequality with uniformly bounded nonnegative operators under the same continuity and right derivative assumptions. In the stable case a solution of the equality is the cost with running weight $w(u)+x(u-h_{\sigma(u)})^*Q_1 x(u-h_{\sigma(u)})$. It has the representation~\eqref{eq:blocks} with
\begin{equation}\label{eq:switchcompleteR}
 R^i(s,\theta)=(h+\theta)Q_2+\sum_{d: \theta>-d} B_d
     +\sum_{j: \theta>-h_j}\Pi_{ij}(s,v_j)\Gamma_j(v_j),
\end{equation}
where $\Gamma_j$ in~\eqref{eq:R} uses the current block of this cost.
\end{corollary}
\begin{proof}
We replace $Q_2$ by $Q_2+B/h$ in~\cref{th:structure,prop:weakdelay} and add $F$ from~\eqref{eq:completebalance}. This gives the asserted cost and~\eqref{eq:switchcompleteR}. The correction has zero current block and its contribution to the differential equation is the one computed in~\cref{cor:completeform}. Uniform coercivity follows by comparison with the cost of~\cref{th:complete}. Conversely, discarding the additional point penalties in the inequality gives~\cref{th:reverse}(iii).
\end{proof}

For instance, take two modes with $h_1<h_2=h$. In mode $1$, the weight in~\eqref{eq:R} tends to zero as $\theta\downarrow-h$, even if $Q_1\succ0$, since $\Pi_{12}(s,s)=0$. We can therefore restore coercivity by penalizing the state at the largest delay in both modes, i.e., by taking $\mathcal D_h=\{h\}$ and $B_h\succ0$. The boundary conditions for the multiplier below refer to the original cost~\eqref{eq:cost}. For the additional penalties one adds $B_d$ to the jump at $-d$ in every mode, inserting edges for any new delays. This follows directly by taking the one-sided limits in~\eqref{eq:switchcompleteR}.

\subsection{Equations satisfied by piecewise differentiable kernels}

Let us now derive the equations satisfied by the kernels in the time-varying case. The dependence of the delay on the mode enters both the differential equations and the jump conditions. Suppose on each open time interval under consideration that $P_0^i$ is continuously differentiable and that $P_1^i$, $R^i$ and $P_2^i$ have representatives continuously differentiable in time and their history variables on each region. For the one-variable kernels these regions are the intervals separated by the distinct points $-h_j$. For $P_2^i$ they are the regions of the square separated by the corresponding horizontal and vertical lines and the diagonal. Assume one-sided extensions with bounded first derivatives on compact time intervals up to the edges of each region. We restrict the calculation to intervals of continuity of the data. Note that the regularity assumptions on the kernels are additional assumptions on the solution.

We use the same symbols $P_1^i$ and $P_2^i$ for the matrix kernels of the operators and write $P_2^i(s,\theta,\eta)=P_2^i(s,\eta,\theta)^*$. The quadratic form is given by~\eqref{eq:fullquadratic} with $Y=P_0^i(s)$ and the corresponding time- and mode-dependent kernels.
For an edge at $-d$, $d\in\{h_1,\ldots,h_N\}$, denote the right trace minus the left trace in the first history variable by $[ \cdot ]_{-d}$. The exterior trace at $-h$ is set equal to zero. Suppressing the time argument, the current block satisfies
\begin{equation}\label{eq:swK0}
 \begin{aligned}
 0={}&\dot P_0^i+A_{0i}^*P_0^i+P_0^i A_{0i}+\sum_j\lambda_{ij}P_0^j
       +\sum_\ell C_{0\ell i}^*P_0^i C_{0\ell i}\\
 &+P_1^i(0)+P_1^i(0)^*+R^i(0)+Q_0 .
 \end{aligned}
\end{equation}
In the interior of the regions specified above, the equations are
\begin{align}
 0={}&(\partial_s-\partial_\theta)P_1^i+A_{0i}^*P_1^i+
             P_2^i(0,\theta)+\sum_j\lambda_{ij}P_1^j,\label{eq:swK1}\\
 0={}&(\partial_s-\partial_\theta-\partial_\eta)P_2^i+
             \sum_j\lambda_{ij}P_2^j,\label{eq:swK2}\\
 0={}&(\partial_s-\partial_\theta)R^i+Q_2+\sum_j\lambda_{ij}R^j.\label{eq:swKR}
\end{align}
The boundary and jump conditions are given by
\begin{align}
 [P_1^i]_{-d}&=\ind_{\{d=h_i\}}\left(P_0^i A_{1i}
              +\sum_\ell C_{0\ell i}^*P_0^i C_{1\ell i}\right),\label{eq:swb1}\\
 [P_2^i]_{-d}(\eta)&=\ind_{\{d=h_i\}}A_{1i}^*P_1^i(\eta),\label{eq:swb2}\\
 [R^i]_{-d}&=\ind_{\{d=h_i\}}\Gamma_i .\label{eq:swb3}
\end{align}
The corresponding conditions in the second variable of $P_2^i$ follow by transposition. All edge identities are understood away from intersections of edges.

To prove these identities, let us first consider the terms in~\eqref{eq:weakdelay} involving the derivative of the history. Integration by parts gives
\[
 \int_{-h}^0P_1^i\varphi'\dd\theta
 =P_1^i(0)r-\sum_d[P_1^i]_{-d}\varphi(-d)
              -\int_{-h}^0(\partial_\theta P_1^i)\varphi\dd\theta ,
\]
where the sum is over distinct delays. The corresponding terms for $R^i$ are
\[
 r^*R^i(0)r-\sum_d\varphi(-d)^*[R^i]_{-d}\varphi(-d)
 -\int_{-h}^0\varphi^*(\partial_\theta R^i)\varphi\dd\theta .
\]
For the double integral the boundary terms are
\[
 2r^*\int_{-h}^0 P_2^i(0,\eta)\varphi(\eta)\dd\eta
 -2\sum_d\varphi(-d)^*\int_{-h}^0[P_2^i]_{-d}(\eta)\varphi(\eta)\dd\eta .
\]
The remaining kernel is $-(\partial_\theta+\partial_\eta)P_2^i$. Since $(1,1)$ is tangent to the diagonal, the boundary integral along the diagonal vanishes, irrespective of whether the two traces of the kernel coincide.

Substituting these identities into~\eqref{eq:weakdelay}, the coefficients of $r$, $\varphi(-d)$ and the interior history can be identified independently. Indeed, continuous piecewise linear functions with prescribed values at the finitely many points can be supported on arbitrarily small neighborhoods of those points. Their $L^2$ norm tends to zero as the lengths of those neighborhoods go to zero. Adding such functions to a smooth approximation of the history yields density in the product of the space of point values and the history space. Polarization identifies the mixed terms, and the uniqueness of the decomposition into a multiplier and a Hilbert--Schmidt operator separates~\eqref{eq:swK2} from~\eqref{eq:swKR}. This proves~\eqref{eq:swK0}--\eqref{eq:swb3}. Conversely, the same computation gives~\eqref{eq:weakdelay} from those equations under the stated regularity assumptions.

As a verification of the signs in~\eqref{eq:swKR} and~\eqref{eq:swb3}, consider the characteristic $(s+u,\theta-u)$, $0\le u\le h+\theta$. Multiplying the vector of mode-dependent multipliers along this curve by the transition matrix $\Pi(s,s+u)$ cancels the rate term. Between edges the derivative of its $i$th component is $-Q_2$, since the rows of $\Pi$ sum to one. Passing an edge $-h_j$ in the decreasing direction subtracts $\Pi_{ij}(s,s+\theta+h_j)\Gamma_j(s+\theta+h_j)$, summed over all modes with that delay. If the characteristic stays in the time interval under consideration, continuing to the exterior value zero gives~\eqref{eq:R}. This also explains why transition probabilities evaluated at different times occur in a single multiplier. If the characteristic crosses a time discontinuity, the calculation can be continued across it provided the two traces along the characteristic agree there. Formula~\eqref{eq:R} itself follows from~\cref{th:structure} without this additional assumption.

\subsection{The time-invariant case with one delay}\label{sec:stationarykernels}

Let us now consider~\eqref{eq:switch} with one mode, constant matrices $A_0,A_1,C_{0\ell},C_{1\ell}$ and a single delay $h$. In this case, we can use the fundamental matrix of the deterministic system to prove that the kernels possess the regularity required for the above integration by parts. An important point here is that the two traces of the double integral kernel on the diagonal may differ.

\begin{theorem}\label{th:stationarykernels}
Let $Q_0,Q_2\succ0$ and $Q_1\succeq0$. The following statements are equivalent.
\begin{enumerate}
\item The system is exponentially stable in mean square on $\ms$.
\item There exist a symmetric matrix $P_0$, continuously differentiable matrix functions $P_1,R$ on $[-h,0]$, with $R=R^*$, and a kernel $P_2$ satisfying $P_2(\theta,\eta)=P_2(\eta,\theta)^*$ off the diagonal, such that the functional~\eqref{eq:fullquadratic} with $Y=P_0$ is nonnegative and
\begin{align}
 0={}&A_0^*P_0+P_0A_0+\sum_\ell C_{0\ell}^*P_0 C_{0\ell}
      +P_1(0)+P_1(0)^*+R(0)+Q_0,\label{eq:K0}\\
 P'_1(\theta)={}&A_0^*P_1(\theta)+P_2(0,\theta),\notag\\
 P_1(-h)={}&P_0 A_1+\sum_\ell C_{0\ell}^*P_0 C_{1\ell},\label{eq:K1}\\
 0={}&(\partial_\theta+\partial_\eta)P_2(\theta,\eta),\notag\\
 P_2(-h,\eta)={}&A_1^*P_1(\eta),\label{eq:K2}\\
 R(\theta)={}&Q_1+\sum_\ell C_{1\ell}^*P_0 C_{1\ell}+(h+\theta)Q_2.\label{eq:K3}
\end{align}
Here $P_2$ is required to admit a $C^1$ extension to the closure of each of the two open triangles separately. The differential equations hold in the interiors and the boundary conditions are understood in the sense of one-sided traces away from the corners.
\end{enumerate}
In this case the functional is unique and is given by~\eqref{eq:cost}. The trace of $P_2$ from $\theta<\eta$ minus that from $\theta>\eta$ is
\begin{equation}\label{eq:diagjump}
\begin{aligned}
 &A_1^*B-B^*A_1,&& B=\sum_\ell C_{0\ell}^*P_0C_{1\ell}.
 \end{aligned}
\end{equation}
In particular, $P_2$ admits a continuous representative on the square if and only if $A_1^*B$ is symmetric.
\end{theorem}
\begin{proof}
Assume first that (i) holds. Let $P_0$ be the current block of the operator representing~\eqref{eq:cost}. Denote by $F$ the deterministic fundamental matrix with $F(0)=I_n$ and $F(t)=0$ for $t<0$. By~\cref{prop:ret}, the deterministic semigroup is exponentially stable. Hence, $F$ decays exponentially and so does its derivative on $(0,\infty)$, defined almost everywhere by $F'(t)=A_0F(t)+A_1F(t-h)$.

Let $d$ be the deterministic trajectory from $(r,\varphi)$. Expanding the diffusion term in~\eqref{eq:earliest} and changing the order of integration in the history cost yield
\begin{equation}\label{eq:stationarycost}
\begin{aligned}
 V^\star(r,\varphi)={}&\int_{-h}^0\varphi(\theta)^*R(\theta)\varphi(\theta)\dd\theta\\
 &+\int_0^\infty\left(d(t)^*W d(t)+2d(t)^*B d(t-h)\right)\dd t ,
\end{aligned}
\end{equation}
where $R$ is given by~\eqref{eq:K3}, $B$ is defined in~\eqref{eq:diagjump} and
\[
 W=Q_0+Q_1+hQ_2+\sum_\ell
 \left(C_{0\ell}^*P_0C_{0\ell}+C_{1\ell}^*P_0C_{1\ell}\right).
\]
Indeed, each future square enters the history cost for a duration $h$. The delayed squares contribute to both $R$ and $W$. In the mixed product, $d(t-h)=\varphi(t-h)$ for almost all $t\in(0,h)$.

For any matrix $M$ of order $n$ and $v\in\R$ put
\[
\begin{aligned}
 &U_M(v)=\int_0^\infty F(t)^*M F(t+v)\dd t,&&
 U(v)=U_W(v)+U_B(v-h)+U_{B^*}(v+h).
 \end{aligned}
\]
To see how these matrices arise, extend the future part of $d$ by zero to negative times. For $a,b\ge0$, pairing $F(\cdot-a)$ and $F(\cdot-b)$ in the symmetric bilinear form associated with the second integral in~\eqref{eq:stationarycost}, with this zero extension, gives
\[
\begin{aligned}
 &\int_0^\infty \big[F(t-a)^*W F(t-b)+F(t-a)^*B F(t-h-b)\\
 &{}+F(t-h-a)^*B^*F(t-b)\big]\dd t=U(a-b).
\end{aligned}
\]
The change of variable is $u=t-a$ in the first two terms and $u=t-h-a$ in the third. By~\eqref{eq:driftrep},
\[
\begin{aligned}
 &d(t)=F(t)r+\int_{-h}^0 F(t-h-\theta)A_1\varphi(\theta)\dd\theta,&& t\ge0 .
 \end{aligned}
\]
Hence, the only shifts to be considered are $0$ and $h+\theta$. It remains to add the mixed term omitted by the zero extension, namely
\[
 2\int_{-h}^0 d(h+\eta)^*B\varphi(\eta)\dd\eta .
\]
The kernel mapping $\varphi(\theta)$ to $d(h+\eta)$ is $F(\eta-\theta)A_1$ for $\theta<\eta$ and vanishes for $\theta>\eta$. Substitution gives
\begin{equation}\label{eq:stationarykernels}
\begin{aligned}
 P_0&=U(0),\\
 P_1(\theta)&=U(-h-\theta)A_1+F(h+\theta)^*B,\\
 P_2(\theta,\eta)&=A_1^*U(\theta-\eta)A_1+A_1^*F(\eta-\theta)^*B,&& \theta<\eta .
\end{aligned}
\end{equation}
The expression for the kernel on the other triangle is obtained by transposition. All interchanges are justified by Cauchy--Schwarz since the translates of $F$ have the same $L^2(\R)$ norm and $\varphi$ is integrable on the finite history interval.

For $v>0$, absolute continuity of $F$ on compact subintervals of $[0,\infty)$ gives
\[
 U_M'(v)=\int_0^\infty F(t)^*M F'(t+v)\dd t .
\]
Indeed, we integrate the right-hand side between two nonnegative arguments and apply the Fubini theorem. It is continuous down to $v=0$ by translation continuity in $L^2$ of the zero extension of $F'|_{(0,\infty)}$. Since $U_M(-v)=U_{M^*}(v)^*$, the corresponding left derivative also has a continuous one-sided extension. Hence, $U$ is continuous and is $C^1$ separately on $[-h,0]$ and $[0,h]$ with derivatives taken from within each interval. Moreover, $F(t)=e^{A_0t}$ for $0\le t\le h$. This proves the asserted regularity in~\eqref{eq:stationarykernels}. Taking the difference of the two traces and using $U(0)=U(0)^*$ gives~\eqref{eq:diagjump}.

By~\cref{prop:weakdelay} the stationary functional satisfies~\eqref{eq:weakdelay}. We can now apply the integration by parts of the preceding subsection. The diagonal contributes no boundary term since its normal is perpendicular to $(1,1)$. This gives~\eqref{eq:K0}--\eqref{eq:K3} and proves (ii).

Conversely, the same integration by parts gives~\eqref{eq:weakdelay} from (ii). The kernels define a bounded operator on $\ms$. Hence,~\cref{th:reverse} yields (i). The difference of any two solutions satisfies the homogeneous form equation on $D(A)$. By~\cref{lem:core,th:adm}, its representing operator annihilates the range of the covariance generator. This range is the entire covariance space by~\cref{th:semi}. This proves uniqueness of the functional and hence of its kernels up to null sets. In particular, different diagonal traces cannot be removed by changing the representative.
\end{proof}

As an illustration, take $n=2$, $A_0=-5I_2$, $A_1=C_0=I_2$, $C_1=e_1e_2^*$ and one noise channel. Then $m(t)=\E|x(t)|^2$ satisfies $m'\le-7m+3m(t-h)$ almost everywhere. Indeed, the drift contribution is bounded above by $-9m(t)+m(t-h)$ and the diffusion contribution by $2m(t)+2m(t-h)$. After the first window compare by steps with $Ce^{-\epsilon t}\norm{z(0)}^2$, choosing $\epsilon>0$ with $7-\epsilon>3e^{\epsilon h}$ and $C$ large enough by the finite-horizon estimate. This proves stability. Since $B_{12}=(P_0)_{11}>0$ by $Q_0\succ0$ and continuity at the initial time, whereas $B_{21}=0$, the kernel in~\eqref{eq:stationarykernels} has a nonzero jump across the diagonal.

In the deterministic case $B=0$ and $W=Q_0+Q_1+hQ_2$. We recover
\[
\begin{aligned}
 &P_0=U_W(0),&& P_1(\theta)=U_W(-h-\theta)A_1,&&
 P_2(\theta,\eta)=A_1^*U_W(\theta-\eta)A_1 .
 \end{aligned}
\]
With $(W_1,W_2,W_3)=(Q_0,Q_2,Q_1)$ this gives~\cite[eq.~(5.113)]{GKC03}. The ordering in~\cite[eq.~(3.165)]{Fridman14} is $(Q_0,Q_1,Q_2)$. Theorem~5.19 of~\cite{GKC03} assumes $Q_1\succ0$ in our notation and gives a lower bound in terms of the current value. The point penalty at $h$ also controls the initial history as in~\cref{th:complete}. When $Q_1=0$ the formula remains valid. In the stochastic case, the additional term $\sum_\ell C_{1\ell}^*P_0 C_{1\ell}$ in~\eqref{eq:K3} may then yield coercivity.

\subsection{Effect of the delayed observations on the functional}
\begin{example}[Noise can restore coercivity]
For~\eqref{eq:first} with $0<b^2<2a$, take $Q_0=Q_2=1$ and $Q_1=0$. The integrated moment equation~\eqref{eq:scalarcost} and integration of the window cost give
\begin{equation}\label{eq:coercive}
 V^\star=\frac{1+h}{2a-b^2}(|r|^2+b^2\norm\varphi_2^2)
      +\int_{-h}^0(h+\theta)|\varphi(\theta)|^2\dd\theta.
\end{equation}
The resulting functional is coercive. To see what happens when $b=0$, take $r=0$ and histories of unit norm supported in $(-h,-h+\epsilon)$. Their cost tends to zero with $\epsilon$. More generally, if $Q_1=0$ and no delayed state enters the diffusion of~\eqref{eq:switch}, the same histories converge weakly to zero as $\epsilon\downarrow0$. The compact part in~\cref{th:structure} vanishes on this sequence in norm and the multiplier tends to zero in the pairing. Hence, the Gramian fails to be coercive in this class.
\end{example}

\begin{example}[Continuous coefficients with a nowhere differentiable weight]\label{ex:rough}
Let $g:\R_+\to[1,2]$ be continuous and nowhere differentiable, and set
\[
\begin{aligned}
 &a(t)=\tfrac12(1+h+g(t+h)),&&
 \dd x(t)=-a(t)x(t)\dd t+\sqrt{g(t)}x(t-h)\dd W(t).
 \end{aligned}
\]
For $Q_0=Q_2=1$ and $Q_1=0$ the exact cost is
\[
 V(t,r,\varphi)=r^2+\int_{-h}^0[g(t+\theta+h)+h+\theta]|\varphi(\theta)|^2\dd\theta .
\]
Indeed in the moving variable $u=t+\theta$ the factor $g(u+h)$ is fixed. With $m(t)=\E|x(t)|^2$, the derivative of the expected integral is
$(g(t+h)+h)m(t)-g(t)m(t-h)-\int_{t-h}^tm(u)\dd u$
almost everywhere. Adding $m'=-2am+g(t)m(t-h)$ gives $(\E V)'=-\E\norm z^2$. Uniform upper and lower bounds by multiples of $\norm z^2$ give exponential stability and identify $V$ by integration to infinity. By uniqueness of the multiplier it has no piecewise $C^1$ representative, even modulo Hilbert--Schmidt operators. A step of $g$ at $t_*$ instead produces a moving jump at $\theta=t_*-t-h$ when this point lies inside the window.
\end{example}

\begin{example}[Two delayed observations in a common channel]\label{ex:shift}
Let us consider the stable case of~\eqref{eq:shared} with $bc\ne0$, initial current value zero, $Q_0=Q_2=1$ and $Q_1=0$. The derivation of~\cref{lem:earliest} uses only linearity, the fixed finite number of observations and~\eqref{eq:shift}, so it applies to the sum of the two observations. The deterministic future is zero. Extend $\varphi$ by zero outside $(-h,0)$. In addition to the initial window cost,~\eqref{eq:earliest} gives
\[
 P_0\int_0^h|b\ind_{\{u<h_1\}}\varphi(u-h_1)+c\varphi(u-h)|^2\dd u .
\]
The mixed term is $2bcP_0\int_{-h_1}^0\varphi(v)\varphi(v-(h-h_1))\dd v$ with $P_0>0$. Let us consider an interval $I\subset(-h_1,0)$ shorter than $h-h_1$. We restrict the initial histories to those supported on $I-(h-h_1)$ and the image of the history operator to $I$. Since the two intervals are disjoint, the restriction of a multiplication operator is zero. The restriction of a Hilbert--Schmidt operator is compact. Here the resulting operator is a nonzero multiple of a translation, which maps an orthonormal sequence to orthogonal vectors of fixed nonzero norm. Hence,~\eqref{eq:blocks} fails for this extension of the model, while~\cref{th:adm,th:gain} still apply.
\end{example}

\subsection{Delays described by matrix-valued measures}\label{sec:measmult}

Let us consider again the retarded system of~\cref{prop:measure}. We wish to determine when the history block of its Lyapunov operator can be expressed as the sum of a multiplication operator and a compact operator.

As in Section~\ref{sec:completeblocks}, we assume exponential mean-square stability and consider a single mode. We denote by $m<\infty$ the number of Wiener processes and by $Y=J^*PJ\succeq0$ the current state block of the operator associated with~\eqref{eq:completeconstruct}. By~\cref{prop:completeblocks}, the history block is the sum of a multiplication operator, a Hilbert--Schmidt operator and $\sum_\ell L_\ell^*\mathcal M_Y L_\ell$. The Hilbert--Schmidt term being compact, it suffices to answer the above question for the last term.

Let $\mu_\ell$ be the image of $\nu_\ell$ under the map $\theta\mapsto h+\theta$. By assumption, $\mu_\ell$ has no atom at $h$. Let $\rho$ be the matrix-valued measure obtained by stacking the $Y^{1/2}\mu_\ell$ vertically and write
\[
 \begin{aligned}
 &\rho=\rho_c+\sum_{v\in[0,h)}A_v\delta_v,&& A_v=\rho(\{v\}),
 \end{aligned}
\]
where $\rho_c$ has no atoms. In particular, for two distinct delays, the condition $A_v^*A_w=0$ involves the sum of the mixed terms over all the noise channels.

\Needspace{7\baselineskip}\begin{proposition}\label{prop:measmult}
The following statements are equivalent.
\begin{enumerate}
\item The operator $\sum_\ell L_\ell^*\mathcal M_Y L_\ell$ is the sum of a multiplication operator and a compact operator.
\item One has
\[
 \begin{aligned}
 &A_v^*A_w=0 &&\text{for all distinct }v,w\in[0,h),\\
 &\lim_{|\omega|\to\infty}\int_{[0,h]} e^{-\mathrm i\omega v}\rho_c(\dd v)=0 .
 \end{aligned}
\]
\end{enumerate}
In this case, the multiplication operator is given by the matrix function
\[
 \begin{aligned}
 &R(\theta)=\sum_{v<h+\theta} A_v^*A_v,&& -h<\theta<0 .
 \end{aligned}
\]
It follows from~\eqref{eq:measureblock} that the multiplication operator in the full history block of~\eqref{eq:completeconstruct} is then $\mathcal M_{R_b+R}$, where $R_b$ is defined in~\cref{prop:completeblocks}.
\end{proposition}
\begin{proof}
Let $f(s)=\varphi(-s)$ for $s\in(0,h)$. Changing variables in the expression for $L_\ell$ gives
\[
 (L_\ell\varphi)(h-s)=\int_{[0,s]}\mu_\ell(\dd v)f(s-v).
\]
Hence, after reflection of the history, the operator in (i) is $T_\rho^*T_\rho$ where
\[
 (T_\rho f)(s)=\int_{[0,s]}\rho(\dd v)f(s-v).
\]
This is a truncated convolution operator, see e.g.~\cite[Section~1]{Shkarin12}. Its norm is at most the total variation of $\rho$, by~\eqref{eq:measure}. We use the complexifications of the input and output spaces in the proof.

\emph{Proof that (ii) implies (i).}
Let us extend $f$ by zero to an interval of length greater than $2h$ and then periodically to the real line. On $(0,h)$ the periodic convolution with $\rho_c$ then coincides with $T_{\rho_c}f$. In the Fourier basis, the periodic convolution is block diagonal with blocks tending to zero by (ii). Hence, $T_{\rho_c}$ is compact. Moreover, the ranges of the nonzero $A_v$ are pairwise orthogonal and there can only be finitely many of them. The contribution of the atomic part to the squared norm is therefore
\[
 \sum_v\int_v^h |A_v f(s-v)|^2\dd s
 =\int_{-h}^0\varphi(\theta)^*R(\theta)\varphi(\theta)\dd\theta .
\]
This proves (i) and the expression for $R$.

\emph{Proof that (i) implies (ii).}
Write $T_\rho^*T_\rho=\mathcal M_P+K$ with $K$ compact. Let $(\omega_k)$ be any sequence such that $|\omega_k|\to\infty$. Since $|\rho|$ is finite, by passing to a subsequence we may assume that $q_k(v)=e^{-\mathrm i\omega_k v}$ converges weakly in $L^2(|\rho|)$ to some $q$. Let $\eta=q\rho$ and denote by $M_k$ multiplication by $e^{\mathrm i\omega_k s}$ on both the input and output spaces. We have
\[
 M_k^*T_\rho M_k=T_{q_k\rho}\longrightarrow T_\eta
\]
in the strong operator topology. Indeed, for a continuous $f$ on $[0,h]$ extended by zero to the left, the convergence holds at each $s$ by testing the weak convergence against the entries of $(\dd\rho/\dd|\rho|)(v)f(s-v)$, which are bounded. Dominated convergence gives the result in $L^2(0,h)$. The uniform bound on the total variations and density yield the assertion for all $f$.

By the Riemann--Lebesgue lemma, $M_k f$ converges weakly to zero for each $f$. Hence, $KM_k f\to0$ in norm. Taking limits in
\[
 \ip{T_{q_k\rho} f}{T_{q_k\rho}g}
 =\ip{\mathcal M_P f}g+\ip{KM_k f}{M_k g}
\]
gives $T_\eta^*T_\eta=\mathcal M_P$. Let $f,g$ have disjoint supports. Translating both functions to the right by $a\in[0,h]$, with zero extension to the left, preserves this property. Since $T_\eta$ commutes with these translations, we obtain
\[
 \int_0^{h-a}\ip{(T_\eta f)(s)}{(T_\eta g)(s)}\dd s=0
\]
for all $a$. If $f$ and $g$ are continuous and vanish at zero, their images are continuous on $[0,h]$. Hence, the integrand vanishes at $h$. Replacing $f(h-v)$ and $g(h-v)$ by $p(v)$ and $r(v)$ shows that the vectors
\[
 \begin{aligned}
 &\int_{[0,h]}\eta(\dd v)p(v),&& \int_{[0,h]}\eta(\dd v)r(v)
 \end{aligned}
\]
are orthogonal for any continuous $p,r$ with disjoint supports vanishing at $h$.

Let $b$ be the number of rows of $\rho$. If the support of $\eta$ contained $b+1$ distinct points in $[0,h)$, one could choose pairwise disjoint neighborhoods of those points avoiding $h$. In each neighborhood there exists a continuous vector function supported there with nonzero integral against $\eta$, by regularity of the measure. This would give $b+1$ mutually orthogonal nonzero vectors in $\mathbb C^b$. Since $\eta$ has no atom at $h$, it is therefore a finite sum of point masses. Choosing the test functions about any two distinct atoms shows that the ranges of their matrices are orthogonal.

Finally, at every atom $v$ of $\rho$, testing weak convergence against $\ind_{\{v\}}$ yields $q_k(v)\to q(v)$ and hence $|q(v)|=1$. The atoms of $\eta$ are therefore precisely those of $\rho$, with the same ranges. This proves the first condition in (ii). Since $q\rho_c$ has no atoms, we have $q\rho_c=0$. Testing weak convergence against the entries of $\dd\rho_c/\dd|\rho|$ gives
\[
 \int_{[0,h]}e^{-\mathrm i\omega_k v}\rho_c(\dd v)\to0 .
\]
Every sequence with $|\omega_k|\to\infty$ admits such a subsequence. This proves the second condition in (ii).
\end{proof}

\section[Sampled-data regulation of a FIFO buffer]{Sampled-data regulation of the composition of a FIFO buffer}\label{sec:sampled}

Let us consider a buffer containing $q$ Mbit of data belonging to two classes. The data leave the buffer in the order of arrival at a constant rate $c$ Mbit/s. By allocating the incoming rate $c$ between the two classes, we can vary the composition of the buffer while keeping its total occupancy constant. Denote by $q_1(t)$ the amount of data of the first class. The objective is to regulate $q_1(t)$ to $\bar p q$, for some $\bar p\in(0,1)$, using measurements of $q_1$ taken at the sampling instants. In particular, we wish to determine how the sampling period affects the stability of the closed-loop system.

\subsection{From the admission rates to the measured occupancy}

Let $\alpha(t)$ be the fraction of the incoming rate allocated to the first class. The two incoming rates are $c\alpha(t)$ and $c(1-\alpha(t))$. Since the residence time is $h=q/c$, the first class leaves the buffer at rate $c\alpha(t-h)$ for $t\ge h$ by the FIFO departure rule in~\cite{FIFO12,FIFO15}. Equivalently, all the data in the buffer at time $t\ge h$ have arrived during the preceding $h$ units of time. Hence,
\[
 q_1(t)=c\int_{t-h}^t\alpha(v)\dd v .
\]
This relation explains why the incoming fraction and the measured fraction in the buffer need to be distinguished.

\Needspace{9\baselineskip}In what follows, time is expressed in units of $h$. Let $s$ denote the age of the data divided by $h$, so that $s=0$ corresponds to admission and $s=1$ to departure. Denote by $z(t,s)$ the deviation of the local fraction of class~1 from $\bar p$. Putting $x(t)=\alpha(t)-\bar p$ and $y(t)=q_1(t)/q-\bar p$, we obtain
\begin{equation}\label{eq:transport}
\begin{aligned}
 &z_t(t,s)+z_s(t,s)=0,&& z(t,0)=x(t),&&
 y(t)=\int_0^1z(t,s)\dd s .
 \end{aligned}
\end{equation}
The advantage of~\eqref{eq:transport} is that it also describes the evolution of the buffer during the first residence time for an arbitrary initial composition $z(0,\cdot)=z_0$. At each sampling instant, only the integral of the current profile is measured.

\subsection{Choice of the admission law}

Suppose that the fraction allocated to the first class in the absence of a correction is an unknown constant $\alpha_b$. An additive correction $v$ gives $\alpha=\alpha_b+v$. For a constant allocation, the measured fraction coincides with $\alpha$ after one residence time. A proportional correction $v=-g y$ would therefore result in a steady-state error equal to $(\alpha_b-\bar p)/(1+g)$. Indeed, the proportional correction vanishes when $y=0$, whereas maintaining $y=0$ at equilibrium requires the correction $v=\bar p-\alpha_b$, which is nonzero whenever $\alpha_b\ne\bar p$.

In order to maintain this correction without knowing $\alpha_b$, we propose to integrate the sampled regulation error. In the absence of noise, this yields
\[
\begin{aligned}
 &v(t)=v(kT)-g(t-kT)y(kT),&& kT\le t<(k+1)T ,
 \end{aligned}
\]
where $g>0$ and $T$ is the sampling period. For instance, if the amount of class~1 data exceeds its prescribed value at a sampling instant, the share of the incoming rate allocated to that class decreases linearly until the next measurement. Since $\alpha_b$ is constant, we have $\dot x=\dot v$. The integrator therefore arises from the control law. The dynamics of the buffer are described by~\eqref{eq:transport}.

To account for fluctuations in the implementation of the correction, we assume that the conditional variance of its increment over $[t,t+\delta]$ is $\sigma^2 x(t)^2\delta+o(\delta)$ as $\delta\downarrow0$. This assumption preserves the desired equilibrium. Modeling the fluctuations by a scalar Wiener process $W$ yields the following closed-loop boundary dynamics
\begin{equation}\label{eq:held}
 \begin{aligned}
 \dd x(t)&=u(t)\dd t+\sigma x(t)\dd W(t),&& \dot u(t)=0,&& kT<t<(k+1)T,\\
 u(kT)&=-g y(kT),&& k\ge0 .
 \end{aligned}
\end{equation}
At each sampling instant, the command $u$ is reset whereas $x$ and $z$ are preserved. In particular, the controller uses neither $\alpha_b$ nor the pointwise composition of the buffer. The noise models fluctuations in the actuator. Since saturation is not taken into account, the model does not guarantee that the admission fractions remain in $[0,1]$ for every realization.

We shall first use the spectral condition of~\cref{th:constant} to compare different sampling periods. The generator inequality will then allow us to consider variable sampling intervals shorter than or equal to the residence time.

The state is $(x,u,z)\in H=\R^2\times L^2(0,1)$. The generator of the deterministic flow and its domain are given by
\[
\begin{aligned}
 &A(x,u,z)=(u,0,-z'),&&
 D(A)=\{(x,u,z)\in H:z\in H^1(0,1), z(0)=x\}.
 \end{aligned}
\]
Indeed, starting from $(x_0,u_0,z_0)$ the deterministic solution is $(x_0+tu_0,u_0,z(t,\cdot))$ where
\begin{equation}\label{eq:chars}
 z(t,s)=
 \begin{cases}
 z_0(s-t),&t<s,\\
 x(t-s),&t\ge s .
 \end{cases}
\end{equation}
Translation continuity gives strong continuity. Differentiating on $D(A)$ gives the stated operator. Conversely, convergence of the difference quotient implies the existence of the weak derivative in $L^2$ by testing in the interior, and a mismatch at $s=0$ would make the quotient unbounded on $(0,t)$. Both the diffusion $(x,u,z)\mapsto(\sigma x,0,0)$ and the reset $(x,u,z)\mapsto(x,-g\int_0^1z(s)\dd s,z)$ are bounded. Hence,~\cref{prop:lift,th:constant} apply. Formula~\eqref{eq:chars} still holds for the stochastic solution by variation of constants. In particular, for $t\ge1$ we have $y(t)=\int_{t-1}^t x(v)\dd v$. This also provides a distributed-delay interpretation of the closed-loop system.

\subsection{Effect of the sampling period on regulation}

For $T\ge1$, all the data present in the buffer at a sampling instant have left it by the next one. Since the command is held constant between samples, the new profile is entirely determined by the sampled values of $x$ and $y$ and the subsequent Wiener increments. Hence, it suffices to study the evolution of the second-order moments of the sampled pair $(x,y)$, which is described by a linear map on $\Sym^2$. More specifically, the three quantities of interest are
\[
\begin{aligned}
 &\E[x(kT)^2],&& \E[x(kT)y(kT)],&& \E[y(kT)^2].
\end{aligned}
\]
Multiplying the last quantity by $q^2$ gives the mean-square error in the amount of class~1 data in the buffer. The first two quantities are needed to determine its evolution from one sampling instant to the next.

\begin{proposition}\label{prop:sampled}
Let $T\ge1$ and define
\[
\begin{aligned}
 &A_j=\begin{bmatrix}0&1&0\\0&0&0\\j&0&0\end{bmatrix},&&
 B=\diag(\sigma,0,0),&&
 C=\begin{bmatrix}1&0\\0&-g\\0&0\end{bmatrix},&&
 D=\begin{bmatrix}1&0&0\\0&0&1\end{bmatrix}.
 \end{aligned}
\]
Then, the system~\eqref{eq:transport},~\eqref{eq:held} is exponentially stable in mean square if and only if $r(\K_T)<1$ where
\begin{equation}\label{eq:reduced}
\begin{aligned}
 &\K_T Z=D\left(e^{\mathcal L_1}e^{(T-1)\mathcal L_0}(CZC^*)\right)D^*,&&
 \mathcal L_j U=A_jU+UA_j^*+BUB^* .
 \end{aligned}
\end{equation}
\end{proposition}
\begin{proof}
Let us take the origin of time at a sampling instant. In order to compute the average admission error over the last residence time, we augment $(x,u)$ by a scalar $w$ initialized at zero and satisfying $\dot w=jx$, with $j=0$ on $[0,T-1)$ and $j=1$ on $[T-1,T]$. By~\eqref{eq:chars}, $w(T)=y(T)$. Hence, $(x(0),u(0),w(0))^*=C(x(0),y(0))^*$ and $(x(T),y(T))^*=D(x(T),u(T^-),w(T))^*$. Applying It\^o's formula to their second-order moments yields~\eqref{eq:reduced}.

It remains to show that this reduction preserves the stability of the full system. To this aim, let us consider the state immediately before each reset. Let $L$ be the map on moments induced by $(x,u,z)\mapsto(x,y)$. By~\eqref{eq:chars}, the full state one period later depends only on this pair and the new Wiener increments. This defines a bounded map $N$ on moments from $\Sym^2$ into $\X$ by~\cref{prop:lift}, using, for instance, the bounded initialization $(x,y)\mapsto(x,0,z\equiv y)$ before the reset. Hence, $\T(T)\J=NL$ and $\K_T=LN$. The nonzero spectra of these two products coincide, as do those of $\T(T)\J$ and $\J\T(T)$. The result follows from~\cref{th:constant}. For $T<1$, part of the old profile remains in the buffer and the argument no longer applies.
\end{proof}

\paragraph{Choice of the gain and comparison with stability of the mean.}
Let $x_0$ and $z_0$ denote the value of $x$ and the profile at a sampling instant, respectively, and let $y_0=\int_0^1 z_0(s)\dd s$. Measuring time from that instant, the conditional mean of $x(t)$ is $x_0-gty_0$ for $0\le t\le T$. By~\eqref{eq:chars},
\[
 \E[y(T)\mid x_0,z_0]=
 \begin{cases}
 \displaystyle\int_0^{1-T}z_0(s)\dd s+\int_0^T(x_0-gty_0)\dd t,&0<T<1,\\
 \displaystyle\int_{T-1}^T(x_0-gty_0)\dd t=x_0-g(T-1/2)y_0,&T\ge1.
 \end{cases}
\]
For $T<1$, two initial profiles having the same integral may therefore yield different conditional means at the next sampling instant. For $T\ge1$, the matrix describing the evolution of the mean of the sampled pair is
\[
\begin{aligned}
 &M_T=\begin{bmatrix}1&-gT\\1&-g(T-1/2)\end{bmatrix},
 && \det M_T=\frac{g}{2},&& \tr M_T=1-g(T-1/2).
 \end{aligned}
\]
The three Schur inequalities for its characteristic polynomial are
\[
\begin{aligned}
 1-\det M_T&=1-g/2>0,\\
 1-\tr M_T+\det M_T&=gT>0,\\
 1+\tr M_T+\det M_T&=2-g(T-1)>0 .
\end{aligned}
\]
Hence, for $T\ge1$ and $0<g<2$, the mean is exponentially stable if and only if $T<1+2/g$. Since exponential mean-square stability implies exponential stability of the mean, this gives a necessary condition on the sampling period for any noise intensity.

For illustration, let $g=2/5$. At the nominal sampling period $T=1$, the eigenvalues of $M_1$ are $0.4\pm0.2\mathrm i$. For this gain, $\tr M_T=(6-2T)/5$ and the mean is exponentially stable for $1\le T<6$. To study mean-square stability, let $\sigma=2/5$ and evaluate~\eqref{eq:reduced} on a basis of $\Sym^2$. This gives

\[
\begin{array}{c|rrrr}
 T&1&3&5&11/2\\ \hline
 r(M_T)&0.44721&0.44721&0.44721&0.72361\\
 r(\K_T)&0.43346&0.41168&0.97297&1.33804
\end{array}
\]
where the values have been rounded to five decimal places. We find numerically that $r(\K_T)$ crosses one at $T\simeq5.04396$, whereas $r(M_T)$ remains strictly less than one for $1\le T<6$.

It is interesting to verify directly that the closed-loop system is unstable in mean square for $T=11/2$ even though the mean converges exponentially to zero. To this aim, set
\[
\begin{aligned}
 &Z=\begin{bmatrix}39&32\\32&27\end{bmatrix},&&
 d(v)=\begin{bmatrix}1&-gv\end{bmatrix},&&
 b(v)=\begin{bmatrix}1\\\min\{1,T-v\}\end{bmatrix}.
 \end{aligned}
\]
Let the initial pair be independent of future increments and have second-order moment $Z$. Integrating~\eqref{eq:held} and using stochastic Fubini for the last unit interval gives
\[
 \begin{bmatrix}x(T)\\y(T)\end{bmatrix}
 = M_T\begin{bmatrix}x_0\\y_0\end{bmatrix}
   +\sigma\int_0^T b(v)x(v)\dd W(v).
\]
Since $\E[x(v)^2]\ge d(v)Zd(v)^*$ by conditional Jensen's inequality, the It\^o isometry yields
\begin{align*}
 \K_T Z-\tfrac{101}{100}Z
 &\succeq M_T ZM_T^*-\tfrac{101}{100}Z+
 \sigma^2\int_0^T b(v)b(v)^*d(v)Zd(v)^*\dd v\\
 &=\begin{bmatrix}477/2500&-1/375\\-1/375&5059/37500\end{bmatrix}\succ0 .
\end{align*}
The last equality follows by splitting the integral at $T-1$. Hence, $\K_T^k Z\succeq(101/100)^k Z$ for all $k\ge0$, which proves the claim independently of the numerical computation of the spectral radius.

\subsection{A Lyapunov functional for periodic and aperiodic sampling}

Let us keep $g=\sigma=2/5$ and establish stability for $T=1$ directly on $\R^2\times L^2(0,1)$. This will also allow us to treat shorter sampling intervals of variable length. To this aim, let
\[
\begin{aligned}
 &m=\int_0^1(1-s)z(s)\dd s,&&
 \xi=(x,u,y,m)^*,
 \end{aligned}
\]
and consider the timer-dependent Lyapunov functional
\[
 V(r,x,u,z)=\xi^*P(r)\xi+\int_0^1(1.17+0.01r-s)z(s)^2\dd s ,
\]
where $r\in[0,1]$ is the time elapsed since the last sample and $P(r)=(1-r)P_0+rP_1$. We have chosen $m$ so that its derivative along the deterministic flow is $x-y$. This additional quantity only enters the Lyapunov functional and need not be measured by the controller.

For $(x,u,z)\in D(A)$, let $b=z(1)$ and put $\zeta=(x,u,y,m,b)^*$. The matrices $E,F,G$ and $J$ are defined by
\[
\begin{aligned}
 &E\zeta=\xi,&& F\zeta=(u,0,x-b,x-y)^*,&&
 G\zeta=(\sigma x,0,0,0)^*,&& J\xi=(x,-gy,y,m)^* .
 \end{aligned}
\]
Integrating by parts, we obtain that the left-hand side of the flow inequality in~\eqref{eq:timerineq} evaluated on the rank-one moment associated with $(x,u,z)$ is given by
\begin{align*}
 \zeta^*\big[&E^*(P_1-P_0)E+E^*P(r)F+F^*P(r)E+G^*P(r)G\big]\zeta\\
 &+(1.17+0.01r)x^2-(0.17+0.01r)b^2-0.99\norm z_{L^2}^2 .
\end{align*}
The last coefficient is the sum of the time and space derivatives of the weight. To bound the integral in terms of $y$ and $m$, we use the inverse of the Gram matrix of $1$ and $1-s$ on $(0,1)$. This yields
\[
\begin{aligned}
 &\norm z_{L^2}^2\ge\zeta^*H_m\zeta,&&
 H_m=\diag\left(0,0,\begin{bmatrix}4&-6\\-6&12\end{bmatrix},0\right).
 \end{aligned}
\]
Retaining $0.005\norm z_{L^2}^2$ in the dissipation term, define, for $i=0,1$,
\begin{align*}
 L_i={}&E^*(P_1-P_0)E+E^*P_iF+F^*P_iE+G^*P_iG\\
 &+\diag(1.17+0.01i,0,0,0,-0.17-0.01i)-0.985H_m .
\end{align*}
Since the expression is affine in $r$, a sufficient condition for~\eqref{eq:timerineq} to hold for some $\varepsilon>0$ is the existence of $P_0,P_1$ such that
\begin{equation}\label{eq:fifolmi}
\begin{aligned}
 &P_0\succ0,&& P_1\succ0,&& P_1-J^*P_0J\succ0,&& -L_0\succ0,&& -L_1\succ0.
 \end{aligned}
\end{equation}
Indeed, the decrease of the functional at a sampling instant is $\xi^*(P_1-J^*P_0J)\xi+0.01\norm z_{L^2}^2$. During the flow, the derivative in~\eqref{eq:timerineq} is bounded from above by
\[
 \zeta^*\big((1-r)L_0+rL_1\big)\zeta-\frac{1}{200}\norm z_{L^2}^2.
\]
Hence, one may take for $\varepsilon$ the minimum of $1/200$ and the smallest eigenvalues of $-L_0$, $-L_1$ and $P_1-J^*P_0J$. The flow estimate extends to all positive elements of $D(\G)$ by~\cref{lem:core} and~\eqref{eq:bounded}. In particular, no spatial differentiability of the stochastic trajectories is required.

\Needspace{8\baselineskip}The operator mapping $(x,u,z)$ to $\xi$ and its adjoint were constructed using PIETOOLS~\cite{PIE25}. The matrix inequalities~\eqref{eq:fifolmi} were solved using SOSTOOLS~\cite{SOS02} and SeDuMi~\cite{Sturm99}. One obtains, after rounding,
\[
\begin{aligned}
 10^4P_0&=\begin{bmatrix}
 24204&17678&-764&-14746\\17678&44711&2299&-2365\\
 -764&2299&607&254\\-14746&-2365&254&17439
 \end{bmatrix},\\
 10^4P_1&=\begin{bmatrix}
 29575&-2118&-7289&-25658\\-2118&3347&403&3576\\
 -7289&403&6476&-692\\-25658&3576&-692&42029
 \end{bmatrix}.
\end{aligned}
\]
Using rational arithmetic, we obtain that the first three matrices on the left-hand sides of~\eqref{eq:fifolmi} strictly exceed $I_4/125$ and that the last two strictly exceed $I_5/125$. Hence,~\eqref{eq:timerineq} holds with $\varepsilon=1/200$. This establishes exponential mean-square stability for all initial profiles in $L^2(0,1)$.

\paragraph{Aperiodic sampling.}
Let us now allow the sampling interval to vary and to be shorter than the residence time, in which case~\cref{prop:sampled} no longer applies. Let $t_0=0$ and $4/5\le T_k=t_{k+1}-t_k\le1$ for all $k\ge0$. We let $u(t_k)=-gy(t_k)$ and evaluate $V$ at $r=(t-t_k)/T_k$ on $[t_k,t_{k+1})$. The jump inequality is unchanged. The two matrices entering the flow inequality are now given by
\[
\begin{aligned}
 &L_i(T_k)=L_i+(T_k^{-1}-1)
 \left(E^*(P_1-P_0)E+0.01H_m\right),&& i=0,1 .
 \end{aligned}
\]
Indeed, both the derivative of $P$ and the time derivative of the integral weight are multiplied by $T_k^{-1}$. Direct rational arithmetic gives $-L_i(4/5)\succ I_5/200$ for $i=0,1$. The inequalities are affine in each of $T_k^{-1}$ and $r$ separately. Hence, the same dissipation estimate holds throughout every interval. Since $V$ is bounded above and below by fixed positive multiples of the squared state norm,~\cref{prop:diff} yields exponential mean-square stability uniformly over all such prescribed sampling sequences. The normalization of the timer only enters the proof. The controller does not need to know the next sampling instant.

\subsection{Regulation of the class~1 occupancy}

Let $q=100$ Mbit and $c=100$ Mbit/s. The residence time is then one second. The buffer initially contains $55$ Mbit of class~1 data distributed uniformly over the buffer. We wish to reduce this amount to $50$ Mbit. Let $\alpha_b=0.55$, $v(0)=0$, $\bar p=0.5$, $T=1$ and $g=\sigma=0.4$. Hence, $x(0)=z_0(s)=0.05$ and the first command is $u(0)=-0.02$. In the absence of fluctuations this command would reduce the incoming fraction from $55\%$ to $53\%$ during the first second. The corresponding buffered fraction would only decrease to $54\%$ since the buffer contains all the data admitted during that second.

Let $Z_k$ denote the second-order moment of the pair $(x(k),y(k))$. The error in the measured amount is $q_1(k)-50=100 y(k)$ in Mbit. Hence,
\[
\begin{aligned}
 &Z_0=0.05^2\begin{bmatrix}1&1\\1&1\end{bmatrix},&&
 Z_{k+1}=\K_1 Z_k,&&
 \E[(q_1(k)-50)^2]=100^2(Z_k)_{22}.
 \end{aligned}
\]

\begin{figure}[!htb]
\centering
\includegraphics[width=\linewidth]{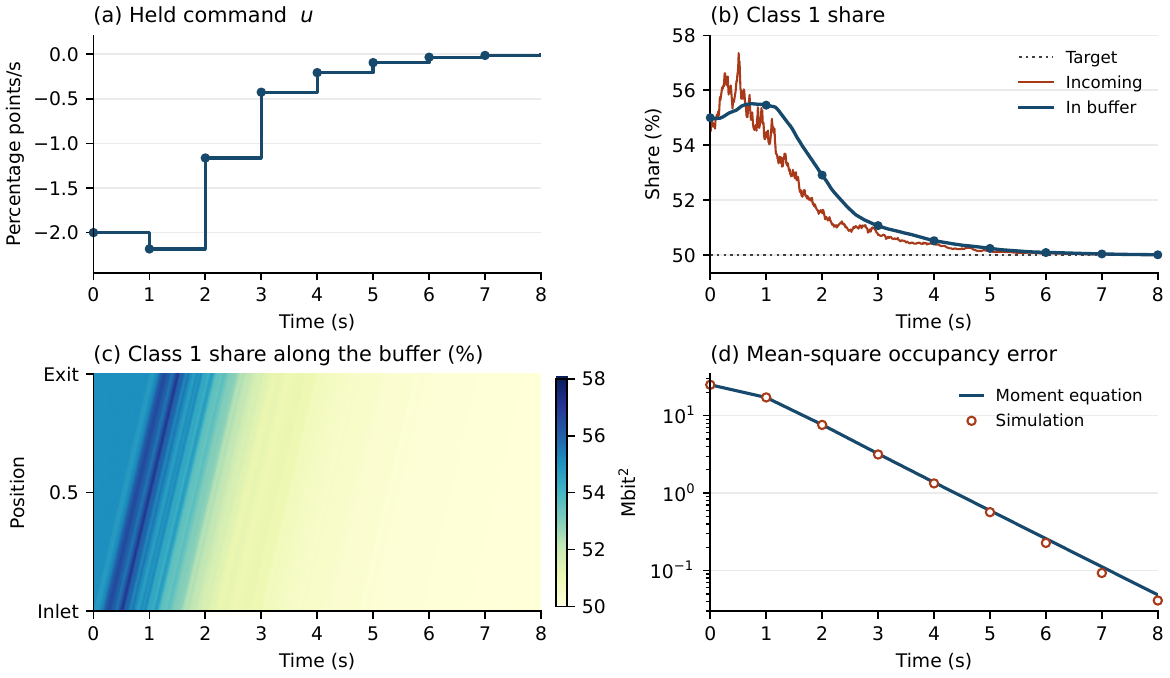}
\caption{Regulation of a two-class FIFO buffer by~\eqref{eq:transport} and~\eqref{eq:held} with $T=1$ and $g=\sigma=0.4$. Panels (a)--(c) show the same realization. The sampled occupancy in (b) determines the command in (a). The incoming fraction in (b) is transported from the inlet to the exit in (c). Panel (d) compares the predicted mean-square error in the class~1 occupancy about $50$ Mbit with the mean over $32768$ realizations. The standard error of this estimate is computed using~\eqref{eq:fifose}.}\label{fig:sampled}
\end{figure}

\newpage
In the realization shown in~\cref{fig:sampled}, the fraction of the incoming rate allocated to class~1 initially increases under the effect of the fluctuations. At the first sample, the buffer contains approximately $55.46$ Mbit of class~1 data. The controller therefore increases the magnitude of the correction to approximately $2.18$ percentage points per second. The reduction of the incoming fraction then propagates through the buffer. By the fourth sample, the amount of class~1 data has decreased to approximately $50.52$ Mbit.

By~\eqref{eq:reduced}, the mean-square regulation error decreases from $25$ to $0.04855$ Mbit$^2$ in eight seconds. For comparison, we have simulated $32768$ independent trajectories using the Euler--Maruyama scheme with step size $\Delta=1/128$ and the PCG64 generator of NumPy with seed $20261225$. The profile is obtained from~\eqref{eq:chars} and the occupancy integral is approximated by a left Riemann sum. In order to distinguish the error due to the discretization from the statistical error, we replace the flow over each time interval of length $\Delta$ in~\eqref{eq:reduced} by the map
\[
 U\mapsto(I_3+\Delta A_j)U(I_3+\Delta A_j)^*+\Delta BUB^*.
\]
For the discretized system, we obtain in this way an exact value of the mean-square error at each sampling instant. At eight seconds, this value is $0.04947$ Mbit$^2$. The maximum relative errors due to time discretization over the first eight samples are $3.85\%$, $1.90\%$ and $0.94\%$ for step sizes $1/64$, $1/128$ and $1/256$, respectively.

\Needspace{6\baselineskip}\paragraph{Accuracy of the Monte Carlo estimate.}
In order to assess the accuracy of the Monte Carlo estimate in~\cref{fig:sampled}(d), let $e_k=q_1(k)-50$ in Mbit and consider the sample mean of $e_k^2$ over $N$ independent realizations. Its standard error is
\begin{equation}\label{eq:fifose}
 \left(\frac{\E[e_k^4]-(\E[e_k^2])^2}{N}\right)^{1/2}.
\end{equation}
The fourth moment can be computed using the same covariance equation as in~\cref{prop:sampled}. Indeed, consider the augmented state $a=(x,u,w)^*$ of the proof of that proposition. Since $T=1$, the drift matrix is $A_1$ throughout the sampling interval. By the It\^o product rule, the tensor square $\zeta=a\otimes a$ satisfies
\[
\begin{aligned}
 &\dd\zeta=\widehat A\zeta\dd t+\widehat B\zeta\dd W,&&
 \widehat A=A_1\otimes I_3+I_3\otimes A_1+B\otimes B,&&
 \widehat B=B\otimes I_3+I_3\otimes B .
 \end{aligned}
\]
The term $B\otimes B$ in the drift is due to the fact that the same Wiener process acts on both factors. Let $\widehat C=C\otimes C$, $\widehat D=D\otimes D$ and let $U_k$ be the second-order moment of $(x(k),y(k))^*\otimes(x(k),y(k))^*$. Applying the covariance equation to $\zeta$ as in~\eqref{eq:reduced} yields
\[
\begin{aligned}
 &U_{k+1}=\widehat D\left(e^{\widehat{\mathcal L}}
       (\widehat C U_k\widehat C^*)\right)\widehat D^*,&&
 \widehat{\mathcal L}(X)=\widehat A X+X\widehat A^*+\widehat B X\widehat B^* .
 \end{aligned}
\]
Here $U_0=Z_0\otimes Z_0$ since the initial pair is deterministic, and $\E[e_k^4]=100^4(U_k)_{44}$.

To compute the standard error associated with the simulations, we apply the tensor product to the Euler--Maruyama recursion. Let $F=I_3+\Delta A_1$, $G=\sqrt{\Delta}B$ and let $\xi$ be a standard normal random variable. The one-step matrix for $\zeta$ is
\[
 (F+\xi G)\otimes(F+\xi G)=H_0+\xi H_1+(\xi^2-1)H_2 ,
\]
where $H_0=F\otimes F+G\otimes G$, $H_1=F\otimes G+G\otimes F$ and $H_2=G\otimes G$. By orthogonality of $1,\xi,\xi^2-1$ and $\E[(\xi^2-1)^2]=2$, the one-step covariance map is
\[
 \mathcal E_\Delta(X)=H_0XH_0^*+H_1XH_1^*+2H_2XH_2^* .
\]
For $\Delta=1/128$, we replace $e^{\widehat{\mathcal L}}$ by $\mathcal E_\Delta^{128}$ in the recursion for $U_k$. This gives the following values at $k=8$ for $N=32768$.
\[
\begin{array}{l|rrr}
 & \E[e_8^2]\text{ (}\mathrm{Mbit}^2)&\E[e_8^4]\text{ (}\mathrm{Mbit}^4)&
 \text{Standard error}\text{ (}\mathrm{Mbit}^2)\\ \hline
 \text{Continuous time}&0.04855&52.29864&0.03995\\
 \text{Euler--Maruyama}&0.04947&51.97672&0.03983
\end{array}
\]
The empirical mean at eight seconds is $0.04106$~Mbit$^2$. Estimating the standard error from the same sample gives $0.00949$~Mbit$^2$, about one fourth of the value obtained from~\eqref{eq:fifose} for the discretized system. Despite the use of $32768$ realizations, the theoretical standard error for the discretized system amounts to approximately $80.5\%$ of the mean-square error to be estimated. Moreover, the ten largest squared errors account for $47.8\%$ of the sum of the squared errors. When the fourth moment is large compared with the square of the second moment, the latter may be difficult to estimate. The apparent agreement in~\cref{fig:sampled}(d) at the last sampling instant therefore gives little indication of the accuracy of the Monte Carlo estimate. An additional advantage of the covariance approach is that the second-order moments can be computed directly even when their accurate estimation by Monte Carlo simulations would require a very large number of realizations.

For comparison, keep the same initial conditions and noise intensity and set $g=0$. Then $\E[x(t)x(v)]=x(0)^2e^{\sigma^2\min(t,v)}$. Integrating over the square $[k-1,k]^2$ yields
\[
\begin{aligned}
 &\E[(q_1(k)-50)^2]
 =25e^{\sigma^2(k-1)}\frac{2(e^{\sigma^2}-1-\sigma^2)}{\sigma^4},
 && k\ge1 .
 \end{aligned}
\]
At eight seconds the mean-square error in the absence of feedback is $80.88$ Mbit$^2$. Both predictions concern the linear model without saturation.

\section{Discussion}\label{sec:discussion}
\subsection{Strengths of the approach}

The mean-square stability estimate can be deduced from the covariance system without any loss in the decay rate or in the multiplicative constant. Indeed, by~\eqref{eq:exactnorm}, the norm of the transition operator of the covariance system is precisely the supremum of $\E\norm{z(t)}^2$ over all unit initial states and all initial modes at the prescribed starting time. As illustrated in~\cref{ex:flow}, this equality holds even when the stochastic system does not admit a realization in terms of bounded sample operators.

By expressing the stability conditions in terms of the transition operators, we obtain the same integral Lyapunov equation for time-varying systems, with or without impulses, and for autonomous systems. In the latter case, one can go further and use the resolvent of the covariance generator to separate the contribution of the deterministic dynamics from that of the noise. Once the exponential stability of the deterministic semigroup has been established, the effect of the diffusion in~\cref{th:gain} can be assessed by means of a positive map on $\Sym^p$. For a fixed input dimension $p$, the dimension $p(p+1)/2$ of this space is independent of the number of spatial modes of a partial differential equation and of the length of the history of a delay system. The adjoint of the same map enters the matrix equation~\eqref{eq:smallP} for the computation of the Lyapunov operator.

The heat equation of~\cref{ex:twoheat} illustrates why it is important to consider the interactions between the noise channels. Each noise channel taken separately can have arbitrarily large intensity without destabilizing the heat equation. When both channels are present, each sensor measures the response due to the other channel and a finite stability threshold is obtained. Similarly, for~\eqref{eq:first}, increasing the delay merely translates the impulse response and, hence, leaves its $L^2$ norm unchanged. The stability condition $b^2<2a$ is therefore independent of $h$. However, for $0<b^2<2a$, the best decay rate decreases with $h$ since the translation introduces the factor $e^{\beta h}$ in the weighted gain of~\cref{cor:rate}.

For time-delay systems, an important feature of the converse results is the possibility of prescribing the decrease of the Lyapunov--Krasovskii functional. Consider, for instance, two modes with delays $h_1<h_2=h$. Suppose that the initial mode is mode~1. The portion of the initial history near $-h$ may then leave the history interval before the first switch to mode~2. Indeed, for $0<\varepsilon<h-h_1$, observing any part of $[-h,-h+\varepsilon]$ through the active delay requires a switch during the first $\varepsilon$ units of time. Since the rates are bounded, the probability of such a switch is $O(\varepsilon)$. This explains why increasing the weight on the active delayed value cannot, in general, restore coercivity in mode~1. On the other hand, penalizing $x(t-h)$ in both modes yields a lower bound on the squared norm of the initial history by integration over the first interval of length $h$. The same choice of the cost also applies to neutral systems since the history balance~\eqref{eq:completebalance} eliminates the current value $x(t)$, which need not be a bounded observation of the neutral phase point.

The form of the history block also depends on whether the equation is retarded or neutral. For a retarded equation, the map from the initial history to the future deterministic current state is Hilbert--Schmidt under exponential stability. For the single-mode neutral equation of~\cref{prop:completeblocks}, the initial history is also propagated directly by successive powers of $D$. This accounts for the term $D^*(hQ_2+\sum_d B_d)D$ in~\eqref{eq:neutralstein}, which persists when the noise is removed. The delayed diffusion contributes the additional term $\sum_\ell C_{1\ell}^*Y C_{1\ell}$.

\subsection{Limitations of the results}

The equivalent stability conditions differ in the information and computations they require. For instance, the solution of the integral Lyapunov equation in~\cref{th:hybrid} may depend on the entire future sequence of impulse times. Even when the stability estimate is uniform over a family of sequences, this construction does not provide a common functional for that family. Moreover, the differential characterization of~\cref{prop:diff} uses a bounded perturbation of a fixed generator. The treatment of the system with Markovian switching delays in~\cref{th:reverse} requires a separate argument exploiting the structure of the drift and the diffusion.

Similarly, the finite-dimensional criterion of~\cref{th:gain} still requires the computation of deterministic impulse responses over an infinite time interval. When the computed spectral radius is close to one, we need bounds on the approximation and truncation errors to determine whether the spectral radius is strictly less than one. The domain identity~\eqref{eq:domain} relies on the assumptions made on the diffusion in~\cref{th:adm}. Exponential mean-square stability alone does not imply this identity. Indeed, at $2\nu=\sigma^2$ in~\eqref{eq:grad}, the covariance semigroup is exponentially stable although its generator and the deterministic covariance generator have different domains.

A further limitation concerns the choice of a parametrization of the Lyapunov--Krasovskii functional. In the single-delay case,~\cref{th:stationarykernels} shows that imposing continuity of the double integral kernel across the diagonal can exclude the unique solution for a prescribed decrease. With two delays in the same noise channel, even the sum of a multiplication operator and an integral operator with a square integrable kernel may fail to represent the solution, as shown in~\cref{ex:shift}. It is important to stress that these restrictions pertain to the solution of the Lyapunov equation for a prescribed decrease. A functional of simpler form may still satisfy a Lyapunov inequality.

The FIFO example illustrates the distinction between an exact stability condition and a sufficient condition obtained by restricting the class of functionals. For $T\ge1$, the entire profile is renewed between two consecutive measurements, which makes the reduction in~\cref{prop:sampled} exact. For $T<1$, part of the previous profile remains in the buffer. The functional of Section~\ref{sec:sampled} certifies stability for all prescribed sampling intervals in $[0.8,1]$ for the selected gain and noise intensity. If the inequalities fail for a shorter sampling interval, no conclusion can be drawn as to the stability of the system for that interval. Moreover, the analysis pertains to the unsaturated admission law. Exponential mean-square stability alone does not ensure that the admission fractions remain in $[0,1]$ along every realization.

\subsection{Possible extensions}

\paragraph{Infinite-dimensional inputs in the diffusion.}
Let us replace $\R^p$ in Section~\ref{sec:obs} by a separable Hilbert space $U$ and assume that $J:U\to H$ is bounded. Two properties used in the proof of~\cref{th:adm} need to be verified when the input space is infinite-dimensional. The first one is the local square integrability of the impulse responses in operator norm. A sufficient condition is that $J$ be Hilbert--Schmidt. Indeed, applying~\eqref{eq:admiss} to the images under $J$ of the elements of an orthonormal basis of $U$ and summing yields
\[
 \int_0^1\sum_\ell\norm{O_\ell(t)J}_{\rm HS}^2\dd t
 \le c\norm J_{\rm HS}^2,
\]
where $\norm{\cdot}_{\rm HS}$ denotes the Hilbert--Schmidt norm. The same argument applies on each subsequent unit interval by replacing $J$ by $S(k)J$ on $[k,k+1]$. See~\cite[Theorem~2.4]{FH} for an estimate of the observation of a stochastic convolution and~\cite{KR12} for a lower bound on the stability radius in the presence of unbounded stochastic perturbations.

The second property is the convergence of $K_\lambda^2$ to zero in operator norm in~\eqref{eq:square}. For this property, compactness of $J$ suffices. To see this, let $\iota(Y)=JYJ^*$ for $Y\in\mathfrak S_1^{\mathrm{sa}}(U)$ and define
\[
 D_\lambda(xx^*)=\int_0^\infty e^{-\lambda t}
 \sum_\ell (O_\ell(t)x)(O_\ell(t)x)^*\dd t .
\]
By the estimate in the proof of~\cref{th:adm} applied before multiplication by $J$ and $J^*$, the operators $D_\lambda$ from $\sone$ to $\mathfrak S_1^{\mathrm{sa}}(U)$ are uniformly bounded for all sufficiently large $\lambda$ and converge strongly to zero. If $J$ is compact, approximating $J$ in operator norm by finite-rank operators shows that $\iota$ is compact. Hence, $\norm{D_\lambda\iota}\to0$ and, since $K_\lambda=\iota D_\lambda$,
\[
 \norm{K_\lambda^2}\le\norm\iota\norm{D_\lambda\iota}\norm{D_\lambda}\to0.
\]
In the case of zero-class admissibility~\cite{JPP09}, the best constant in~\eqref{eq:admiss} on $[0,T]$ tends to zero as $T$ tends to zero. Applying the same estimate on successive intervals of length $T$ and letting first $\lambda$ tend to infinity and then $T$ tend to zero yields $\norm{K_\lambda}\to0$ for any bounded $J$. However, this stronger condition excludes the delayed observation in~\eqref{eq:first}, as shown in~\cref{rem:domain}.

Suppose now that $S$ is exponentially stable and that the covariance semigroup exists with generator satisfying~\eqref{eq:domain}. Then $D_0$ is bounded by~\eqref{eq:admiss} and the exponential stability of $S$. The same argument as for~\eqref{eq:factorD} gives $\B(-\G_0)^{-1}=\iota D_0$. Hence, by~\cite[Theorem~3.5]{Th09} and~\cref{th:semi}, the covariance semigroup is exponentially stable if and only if $r(D_0\iota)<1$.

When the domains differ, exponential stability need no longer imply $r(D_0\iota)<1$. Indeed, consider~\eqref{eq:grad} with $\sigma^2=2\nu$, $U=H$, $J=I_H$ and $C=\sigma\partial_\xi$. For the deterministic semigroup $S$, we have
\[
 \int_0^\infty\norm{CS(t)x}^2\dd t
 =\sum_{k\ge1}\frac{\nu k^2}{a+\nu k^2}\norm{\Pi_k x}^2
 \le\norm x^2 .
\]
Hence, $C$ is admissible and~\eqref{eq:norm} yields $\norm{D_0}\le1$. On each Fourier plane, $C$ is $\sigma k$ times a rotation. Hence,
\[
 D_0(\Pi_k)=\frac{\nu k^2}{a+\nu k^2}\Pi_k .
\]
The eigenvalues tend to one, so $r(D_0\iota)=1$ whereas $\norm{\T(t)}=e^{-2at}$.

The solution obtained by Fourier limits is a damped random translation. Hence, $Cu(t)\notin H$ for $t>0$ whenever $u(0)$ lies outside the periodic Sobolev space $H^1$. It would be interesting to characterize the operators $J$ and $C_\ell$ for which~\eqref{eq:output}--\eqref{eq:state} admit a unique solution with locally square-integrable outputs for every $x\in H$ and~\eqref{eq:domain} holds.

\paragraph{Time-varying delays.}
Let us consider a locally absolutely continuous delay $h(t)$ such that $0<h(t)\le h$. A usual assumption is that $\dot h(t)<1$ almost everywhere, see e.g.~\cite[Chapter~4, p.~130]{Briat15delay}. In this case, the map $t\mapsto t-h(t)$ is strictly increasing and, hence, invertible on its range. In the context of communication networks, $t-h(t)$ is the transmission time of the information received at time $t$. Hence, the information is received in the order in which it was transmitted. This is precisely the relation between the backward and forward delay operators of a FIFO buffer considered in~\cite{FIFO12,FIFO15}. The inverse map also arises in the design of predictors for systems with time-varying input delays~\cite{Krstic10,BK12}.

It is important to distinguish between the preservation of the order of transmission and causality. Indeed, for a prescribed nonnegative delay, $x(t-h(t))$ only depends on the values of $x$ up to time $t$. However, if $t-h(t)$ decreases, a value of $x$ at a time earlier than $t-h(t)$ may be needed again at a later time. The restriction of $x$ to $[t-h(t),t]$ may therefore be insufficient to determine the future evolution of the system. See~\cite{Verriest10} for a discussion of this issue and of the role of the information available on the delay.

Each of the finitely many delays in~\eqref{eq:switch} satisfies~\eqref{eq:shift}. For a time-varying delay, preserving the order of transmission alone does not suffice to obtain such an estimate. Indeed, even when $\dot h(t)<1$ almost everywhere, the time needed to receive the information transmitted over an interval need not be bounded by a fixed multiple of its length. Such a bound is of particular interest here since the initial histories are assumed to be square integrable. The bound $0<h(t)\le h$ alone does not even guarantee that the delayed observation is well defined. For instance, if $h(t)=t+h/2$ on $(0,h/2)$ and $s=0$, then $x(t-h(t))=\varphi(-h/2)$ on that interval, which is not well defined for an arbitrary $\varphi\in L^2$. On the other hand, if $\dot h(t)\le\mu<1$ almost everywhere, the change of variables $v=t-h(t)$ yields
\[
 \int_s^{s+T}|x(t-h(t))|^2\dd t
 \le\frac{1}{1-\mu}\left(\norm\varphi_2^2+\int_s^{s+T}|x(v)|^2\dd v\right),
\]
where $\varphi(\theta)=x(s+\theta)$ for almost all $\theta\in[-h,0]$. Indeed, the derivative of the inverse map is bounded from above by $1/(1-\mu)$ almost everywhere. The assumption that $\dot h(t)<1$ almost everywhere does not, by itself, provide such a bound. For instance, let $h(t)=h/2+t-t^2/h$ for $0\le t\le h/2$ and $h(t)=3h/4$ thereafter. Then $t-h(t)$ is strictly increasing. However, for $0<\varepsilon<h/4$ and $\varphi=\varepsilon^{-1/2}\ind_{[-h/2,-h/2+\varepsilon]}$, one has
\[
 \begin{aligned}
 &\norm\varphi_2=1,&&
 \int_0^{h/2}|\varphi(t-h(t))|^2\dd t
 =\frac{1}{\varepsilon}\int_0^{\sqrt{h\varepsilon}}\dd t
 =\sqrt{\frac{h}{\varepsilon}}.
 \end{aligned}
\]
It remains to determine under which assumptions the converse result of~\cref{th:reverse} extends to time-varying delays. In particular, how does the variation of the delay affect the contribution of the delayed diffusion to coercivity?

\paragraph{Neutral systems with mode-dependent difference operators.}
In~\cref{th:complete}, the difference variable $y$ is preserved at each change of mode. This convention is consistent with the neutral stochastic delay equations considered in~\cite{MSY08} for a discrete delay and in~\cite[eq.~(1)]{HCY19} for a functional of the history. Indeed, both the drift and Wiener integrals in the equation for $y$ are continuous. Suppose instead that $x$ is to be preserved. For a history continuous at $-h$, a transition from $i$ to $j$ requires the update
\[
 y(t^+)=y(t^-)+(D_i-D_j)x(t-h).
\]
When $D_i\ne D_j$, this update does not define a bounded reset on $\ms$, even if it is initially defined on compatible histories. Indeed, fix $v$ such that $(D_i-D_j)v\ne0$ and take $y=0$. Consider piecewise linear histories with values $v$ at $-h$ and $D_iv$ at zero, vanishing on $[-h+\varepsilon,-\varepsilon]$ and affine on each of the two remaining intervals. Their $L^2$ norms tend to zero as $\varepsilon\downarrow0$, whereas the new difference variable is equal to $(D_i-D_j)v$. It would be interesting to determine which phase space allows one to preserve $x$ at the switching instants and to construct a complete Lyapunov--Krasovskii functional in that space.

\paragraph{Delays described by measures.}
The Fourier decay condition in~\cref{prop:measmult} is of interest for singular continuous measures since some of them satisfy this condition whereas the usual Cantor measure does not, see e.g.~\cite{Bremont21}. For the construction of the functional, one is interested in the sum $\sum_\ell L_\ell^*\mathcal M_Y L_\ell$ in~\eqref{eq:measureblock}. In particular, the mixed terms due to two point delays may cancel when summing over the noise channels. For instance, let $0<h_1<h$ and consider the two scalar observations $x(t-h_1)+x(t-h)$ and $x(t-h_1)-x(t-h)$ driven by independent Wiener processes. The contribution of the initial history to the sum is given by
\[
 \sum_{\ell=1}^2\ip{\mathcal M_Y L_\ell\varphi}{L_\ell\varphi}
 =2Y\int_{-h_1}^0|\varphi(\theta)|^2\dd\theta
 +2Y\int_{-h}^0|\varphi(\theta)|^2\dd\theta .
\]
Each channel taken separately gives rise to a translation as in~\cref{ex:shift}. When the two contributions are added, the translation terms cancel and only a multiplication operator remains. For the parametrization in~\eqref{eq:fullquadratic}, one needs a square integrable kernel for the remaining term. It would be interesting to determine under which assumptions on the measures this term is Hilbert--Schmidt. Compactness alone does not ensure this property.

\phantomsection
\addcontentsline{toc}{section}{References}
\small
\apptocmd{\thebibliography}{\setlength{\itemsep}{1pt}\setlength{\parsep}{0pt}\setlength{\parskip}{0pt}}{}{}

\bibliographystyle{abbrv}
\bibliography{main}

\end{document}